\documentclass[11pt]{amsart}
\usepackage[T1]{fontenc}
\usepackage[utf8]{inputenc}
\usepackage{lmodern}
\usepackage{microtype}
\usepackage{amsmath,amssymb,amsthm,mathtools}
\usepackage{enumitem,booktabs,array,needspace}
\usepackage{flafter}
\usepackage[margin=1in]{geometry}
\usepackage{xcolor}
\definecolor{linkink}{HTML}{1D4E70}
\definecolor{citeink}{HTML}{135D55}
\definecolor{redgraph}{HTML}{9F3728}
\definecolor{bluegraph}{HTML}{1F537D}
\usepackage[psdextra,pagebackref=true,hypertexnames=false,bookmarksnumbered=true,bookmarksdepth=3]{hyperref}
\usepackage[figure]{hypcap}
\usepackage{aliascnt}
\usepackage[nameinlink,capitalise,noabbrev]{cleveref}

\usepackage{tikz}
\usetikzlibrary{arrows.meta}
\usetikzlibrary{calc}
\usepackage{float}

\makeatletter
\renewcommand{\fps@figure}{!t}
\makeatother

\hypersetup{
	colorlinks=true,
	linkcolor=red,
	citecolor=red,
	urlcolor=red,
	pdftitle={A Proof of Stanley's P-Partition Conjecture},
	pdfauthor={Teresa Xueshan Li, Yong Liao, Houyi Yu},
	pdfsubject={Recovering a skew diagram from the symmetry of a P-partition generating function},
	pdfkeywords={P-partitions, labeled posets, quasisymmetric functions, skew Schur functions}
}

\setlist[enumerate]{label=\textup{(\roman*)},leftmargin=2.35em}
\newtheorem{theorem}{Theorem}[section]
\newaliascnt{lemma}{theorem}
\newtheorem{lemma}[lemma]{Lemma}
\aliascntresetthe{lemma}
\newaliascnt{conjecture}{theorem}

\aliascntresetthe{conjecture}
\crefname{conjecture}{Conjecture}{Conjectures}
\newaliascnt{proposition}{theorem}
\newtheorem{proposition}[proposition]{Proposition}
\aliascntresetthe{proposition}
\newaliascnt{remark}{theorem}
\newtheorem{remark}[remark]{Remark}
\aliascntresetthe{remark}
\newaliascnt{corollary}{theorem}
\newtheorem{corollary}[corollary]{Corollary}
\aliascntresetthe{corollary}
\theoremstyle{definition}
\newaliascnt{definition}{theorem}
\newtheorem{definition}[definition]{Definition}
\aliascntresetthe{definition}
\newaliascnt{example}{theorem}
\newtheorem{example}[example]{Example}
\aliascntresetthe{example}
\numberwithin{equation}{section}
\allowdisplaybreaks[1]
\newcommand{\hd}[1]{\par\smallskip\noindent\textbf{#1.}\enspace\ignorespaces}
\newcommand{\topic}[2]{\par\Needspace{4\baselineskip}\phantomsection\label{#1}\hd{#2}}

\tikzset{
	covers/.style={every node/.style={inner sep=2pt,font=\small}},
	weak/.style={draw=black,line width=.95pt},
	strict/.style={draw=black,densely dashed,line width=.95pt},
	boxgrid/.style={line width=.55pt,draw=black,every node/.style={font=\small}}}
\colorlet{boxshade}{black!20}

\newcommand{\wtc}{\mathrm w}
\newcommand{\stc}{\mathrm s}
\newcommand{\lw}{\lessdot_{\mathrm w}}
\newcommand{\ls}{\lessdot_{\mathrm s}}
\newcommand{\dn}{\mathord{\downarrow}}
\newcommand{\up}{\mathord{\uparrow}}
\newcommand{\ind}{\mathbf 1}

\newcommand{\Sym}{\mathrm{Sym}}
\newcommand{\QSym}{\mathrm{QSym}}
\newcommand{\J}{\mathcal J}
\newcommand{\Er}{E_{\mathrm r}}
\newcommand{\Eb}{E_{\mathrm b}}
\newcommand{\Gr}{G_{\mathrm r}}
\newcommand{\Gb}{G_{\mathrm b}}
\newcommand{\Gzero}{G_0}
\newcommand{\ws}{\mathrm{ws}}
\newcommand{\sw}{\mathrm{sw}}
\newcommand{\Qcan}{Q^\circ}
\newcommand{\vpairs}{\mathcal P_{\mathrm{out}}}
\newcommand{\ppairs}{\mathcal P_{\mathrm{in}}}

\title[A Proof of Stanley's \(P\)-Partition Conjecture]
{A Proof of Stanley's \(P\)-Partition Conjecture}
\author{Teresa Xueshan Li}
\address[Teresa Xueshan Li]{School of Mathematics and Statistics, Southwest University, Chongqing 400715,
	PR China}
\email{pmgb@swu.edu.cn}

\author{Yong Liao}
\address[Yong Liao]{School of Mathematics and Statistics, Southwest University, Chongqing 400715,
	PR China}
\email{l2694433238y@email.swu.edu.cn}

\author{Houyi Yu}
\address[Houyi Yu]{School of Mathematics and Statistics, Southwest University, Chongqing 400715,
	PR China}
\email{yuhouyi@swu.edu.cn}
\thanks{The corresponding author is Houyi Yu.}
\date{December 30, 2026}

\begin{document}
\raggedbottom
\begin{abstract}
We prove Stanley's 1972 conjecture that every finite
labeled poset $(P,\omega)$ with a symmetric $P$-partition
generating function is isomorphic to a Schur-labeled
skew-shape poset. In particular, the symmetric
$P$-partition generating functions are precisely the
skew Schur functions.

Our proof reconstructs the rows and columns of a skew
diagram from the symmetry of the generating function.
The main difficulty is to rule out three-element intervals
with one weak and one strict cover. We use a four-letter
alphabet whose first and last letters have opposite types.
For each of the two assignments of these types, symmetry
yields an identity upon interchanging the two middle
letters. Taking the quotient of the two identities gives
a product of rational functions equal to $1$, with one
factor for each such interval. If any such interval exists,
we cancel common factors
and specialize the weights so that every factor is regular
at $\delta=0$ and at least one vanishes there.

As consequences, we prove Malvenuto's conjecture that
symmetry passes to convex subposets and answer questions
of McNamara and Ward on the irreducibility of symmetric
$P$-partition generating functions.
\end{abstract}
\pdfbookmark[0]{Title and contents}{title}
\maketitle
\setcounter{tocdepth}{1}
\begingroup
\linespread{.97}\small
\setlength{\parskip}{0pt}
\tableofcontents
\endgroup

\hyphenpenalty=8000

\section{Introduction}\label{sec:main}

\subsection{Stanley's \texorpdfstring{$P$}{P}-partition conjecture}

Skew Schur functions $s_{\lambda/\mu}$ connect the enumeration of Young tableaux
with the representation theory of the symmetric group and the
geometry of Grassmannians. The Littlewood--Richardson coefficients
in the Schur expansion of $s_{\lambda/\mu}$ give both the
multiplicities of irreducible constituents of a skew character
\cite[Exercise~7.64(a)]{StanleyEC2} and the structure constants
for multiplication of Schubert classes~\cite[\S2]{BKT2004}.

The combinatorial definition of $s_{\lambda/\mu}$ involves just
two kinds of inequalities. In English notation, the entries of
a semistandard Young tableau increase weakly along rows and
strictly down columns.
Although these inequalities depend on the order of the entries,
the number of tableaux of shape $\lambda/\mu$ with $a_i$ entries
equal to $i$ is unchanged by permuting the multiplicities $a_i$.
In his 1972 memoir on $P$-partitions, Stanley~\cite[\S21]{Stanley1972}
conjectured that, among the systems of inequalities defined by
finite labeled posets, this symmetry characterizes those arising
from skew diagrams.

The conjecture dates from the beginnings of the theory of
quasisymmetric functions. As Billey and McNamara
\cite[\S\S1--2]{BM2016} recount, the generating function for
$P$-partitions was Gessel's motivating example when he introduced
quasisymmetric functions~\cite{Gessel1984}. Its expansion in the
monomial basis counts fillings with prescribed multiplicities.
Its expansion in the fundamental basis counts linear extensions
with prescribed descent sets. Both expansions record only
aggregate data. Yet symmetry of the generating function forces
a row and column structure on the poset itself.

Let $(P,\omega)$ be a labeled poset with $n$ elements.
A cover $x\lessdot_P y$ is \emph{weak}, written $x\lw y$, if
$\omega(x)<\omega(y)$, and \emph{strict}, written $x\ls y$, if
$\omega(x)>\omega(y)$.
The \emph{$(P,\omega)$-partition generating function} is
\[
K_{P,\omega}(\mathbf{x})
=\sum_{\sigma}\prod_{v\in P}x_{\sigma(v)},
\]
where the sum is over all order-preserving maps $\sigma$ from
$P$ to the positive integers that increase strictly along
strict covers. We write $K_P$ when the labeling is understood.

Ordering the boxes of $\lambda/\mu$ coordinatewise gives the skew-shape poset $P_{\lambda/\mu}$. A
\emph{Schur labeling} $\gamma$ increases from left to right in
each row and from bottom to top in each column. Thus rightward
covers are weak and downward covers are strict, giving
$K_{P_{\lambda/\mu},\gamma}=s_{\lambda/\mu}$.
Stanley~\cite[Proposition~21.1 and the conjecture on p.~81]{Stanley1972}
observed that $K_P$ is symmetric in this case and conjectured
the converse.\footnote{On the finite alphabet $[m]$, the substitution
$i\mapsto m+1-i$ takes Stanley's order-reversing $P$-partitions
to ours and reverses the variables. Symmetry can be tested on all
finite alphabets and is unaffected by this reversal. Interchanging
the coordinates in Stanley's diagrams~\cite[\S21, p.~79]{Stanley1972}
gives our Schur labeling convention on the transposed diagram.}
Our main result establishes this conjecture in the formulation
of Billey and McNamara~\cite[Conjecture~2.2]{BM2016}.

\begin{theorem}[Stanley's \texorpdfstring{$P$}{P}-partition conjecture]\label{thm:stanley}
	Let $(P,\omega)$ be a finite labeled poset.
	If $K_{P,\omega}$ is symmetric, then $(P,\omega)$
	is isomorphic to a Schur-labeled skew-shape poset.
\end{theorem}

Thus the symmetric $P$-partition generating functions are precisely
the skew Schur functions. \Cref{thm:stanley} goes further.
Symmetry alone forces $P$ itself to have the structure of a skew
diagram, with weak and strict covers corresponding to rightward
and downward steps, respectively. This is particularly striking
since the generating function need not determine even the underlying
poset up to isomorphism. For instance,
$s_{(2,1)}=s_{(2,2)/(1)}=h_2h_1-h_3$, although the corresponding
posets have one and two minimal elements, respectively.

\subsection{Descent sets and Schur positivity}

Adin and Roichman~\cite[Proposition~9.3 and Question~9.4]{AR2015}
ask which subsets $A$ of $\mathfrak S_n$ give a symmetric and
Schur positive sum of fundamental quasisymmetric functions
$\sum_{\pi\in A}F_{n,D(\pi)}$, where $D(\pi)$ is the descent
set of $\pi$. Equivalently, they ask when this sum is the
Frobenius characteristic of a complex representation of
$\mathfrak S_n$.

Let $\mathcal L(P,\omega)$ consist of the words obtained by
reading the labels along the linear extensions of $P$.
Gessel's expansion~\cite{Gessel1984} (see \cref{thm:KpomegainQSym})
gives
\[
 K_P=\sum_{\pi\in\mathcal L(P,\omega)}F_{n,D(\pi)}.
\]
Thus \cref{thm:stanley} answers their question for sets of
linear extensions. The sum is symmetric and Schur positive if
and only if $(P,\omega)$ is isomorphic to a Schur-labeled
skew-shape poset. In particular, symmetry alone suffices.

For arbitrary sets of permutations, symmetry need not imply
Schur positivity. The four permutations in
$A=\{2134,1243,3214,1432\}$ have descent sets
$\{1\},\{3\},\{1,2\},\{2,3\}$, respectively. The fundamental
expansions of Schur functions~\cite[Theorem~7.19.7]{StanleyEC2}
give
\[
 \sum_{\pi\in A} F_{4,D(\pi)}
   =s_{(3,1)}+s_{(2,1,1)}-s_{(2,2)}.
\]
Now suppose $K_P$ is symmetric and choose a skew diagram
$\lambda/\mu$ realizing $(P,\omega)$. The linear extensions of
$P$ have the descent set distribution of the standard Young
tableaux of this shape~\cite[Theorem~7.19.7]{StanleyEC2}.
By the Littlewood--Richardson rule~\cite[Ch.~I, \S9]{Macdonald1995},
\[
 K_P=s_{\lambda/\mu}=\sum_{\nu\vdash n}c_{\mu\nu}^{\lambda}s_\nu .
\]
This answers McNamara's question on Schur positivity
\cite{McNamara2004York}. In the language of symmetric
group characters, $K_P$ is the Frobenius characteristic of the
skew character $\chi^{\lambda/\mu}$ of $\mathfrak S_n$, with
irreducible multiplicities $c_{\mu\nu}^{\lambda}$
\cite[Theorem~7.18.5 and Exercise~7.64(a)]{StanleyEC2}.

The interpretation in Schubert calculus extends to the
original counts of $P$-partitions with prescribed multiplicities.
Choose a complex Grassmannian $\mathrm{Gr}(k,N)$ so
that its $k\times(N-k)$ rectangle contains $\lambda$ and every
partition of $n$. Write $\sigma_\rho$ for the Schubert class
indexed by $\rho$ and $[\sigma_\lambda]$ for coefficient
extraction in this basis. For any composition
$\alpha=(\alpha_1,\ldots,\alpha_r)$ of $n$ we have
\[
 [x_1^{\alpha_1}\cdots x_r^{\alpha_r}]K_P
   =[\sigma_\lambda]\bigl(\sigma_\mu
       \sigma_{(\alpha_1)}\cdots\sigma_{(\alpha_r)}\bigr).
\]
Indeed, the successive horizontal strips in Pieri's rule
\cite[\S2]{BKT2004} are the sets of boxes occupied by
$1,\ldots,r$ in a semistandard tableau. Commutativity of the
cohomology ring explains the invariance of the left-hand side
under permutations of the $\alpha_i$. By \cref{thm:stanley},
every symmetric $K_P$ admits this interpretation.

\subsection{Knuth classes and \texorpdfstring{$0$}{0}-Hecke modules}

Malvenuto~\cite[Theorem~1]{Malvenuto1993} showed that if
$\mathcal L(P,\omega)$ is a union of Knuth classes, then
$(P,\omega)$ is isomorphic to a Schur-labeled skew-shape poset.
Kim, Lee and Oh~\cite[Theorem~6.4]{KLO2024} proved that Knuth
closure is equivalent to this condition together with regularity
of the labeling.\footnote{Kim, Lee and Oh transpose our diagrams
and invert our reading words. Inversion interchanges left and
right weak order and takes dual Knuth classes to Knuth classes.}
{Recall that a labeling is \emph{regular} if, whenever $x<_P z$
and $\omega(y)$ lies strictly between $\omega(x)$ and $\omega(z)$,
we have $x<_P y$ or $y<_P z$.}
By \cref{thm:stanley} and Bj\"orner and Wachs~\cite[Theorem~6.8]{BW1991},
when $K_P$ is symmetric, Knuth closure is equivalent to
$\mathcal L(P,\omega)$ being an interval in right weak order.

Symmetry alone does not imply regularity. With the identity labeling on $[3]$ and the single
cover $1\lw3$, we have $K_P=h_2h_1$, yet $\mathcal L(P,\omega)$
contains $132$ and omits the Knuth-equivalent word $312$
\cite[Remark~6.14]{MalvenutoThesis}.

For $n\ge1$, let $\mathsf M_P$ denote the left $0$-Hecke module
of Kim, Lee and Oh~\cite[Definition~2.8]{KLO2024}, where we
identify the elements of $P$ with their labels. For regular labelings these
are the interval modules on the inverses of the linear extensions
\cite[Theorem~2.4 and Definition~2.10]{KLO2024}.
Liao, Yang and Yu~\cite[Theorem~4.11]{LYY2026} proved that two
interval modules are isomorphic exactly when the corresponding
left weak order intervals are isomorphic by a map preserving
left descent sets. Together with \cite[Theorem~4.7]{KLO2024},
this identifies all regular $Q$ with $\mathsf M_Q\cong\mathsf M_P$
for a fixed regular Schur-labeled skew-shape poset $P$, as in the
discussion following \cite[Conjecture~5.6]{KLO2024}. This
classification is independent of Stanley's conjecture.

For arbitrary labeled posets, \cref{thm:stanley} characterizes
the modules $\mathsf M_P$ with symmetric quasisymmetric
characteristic. Indeed, $\mathrm{ch}([\mathsf M_P])=\Omega K_P$
by \cite[Theorem~2.9(1)]{KLO2024}, and the involution $\Omega$
preserves $\Sym$ (\cref{sec:mixed-alphabets}). Hence
\[
 \mathrm{ch}([\mathsf M_P])\in\Sym
 \quad\Longleftrightarrow\quad
 (P,\omega)\text{ is isomorphic to a Schur-labeled skew-shape poset}.
\]
For a realizing diagram $\lambda/\mu$ in our conventions,
$\mathrm{ch}([\mathsf M_P])=s_{\lambda'/\mu'}$. No regularity
is required. The nonregular example above has characteristic
$e_2e_1$. For a character criterion valid for all finite-dimensional
complex $0$-Hecke modules of type $A$, see \cite[Theorem~5.4]{KLO2026}.

\subsection{Convex subposets and cancellation}\label{sec:strategy}

For a naturally labeled poset all covers are weak. Counting
$P$-partitions with given multiplicities then amounts to counting
chains of order ideals from $\varnothing$ to $P$ with given rank
jumps. Stanley proved that $K_P$ is symmetric in this case precisely
when $P$ is a disjoint union of chains~\cite[Exercise~3.166(a) and
its solution]{StanleyEC1}. Equivalently, the finite flag-symmetric
distributive lattices are the products of chains
\cite[Theorem~3.1]{Stanley1996}.
For arbitrary labelings, Stembridge verified the conjecture
through seven elements~\cite[p.~64]{McNamara2003} and McNamara
through eight~\cite[following Conjecture~2.5]{McNamara2006}.

A subposet is \emph{convex} if it contains the interval between
any two of its comparable elements. Malvenuto
\cite{MalvenutoThesis} conjectured that symmetry
of $K_P$ passes to every convex subposet. McNamara
\cite[Remark~5.2.3]{McNamara2003} observed that her conjecture
is equivalent to Stanley's. Indeed, every convex subposet of a
Schur-labeled skew-shape poset is again of this form. For the
converse it suffices to consider just three elements.

As Stanley observed following \cite[Theorem~4.5]{Stanley1996},
Malvenuto's work~\cite{Malvenuto1993,MalvenutoThesis} gives a
local criterion. In McNamara's formulation
(\cref{thm:McNamara-local}), the Schur-labeled skew-shape
posets are characterized up to isomorphism by avoidance of
the six convex triples in \cref{fig:forbidden}.
Four are \emph{monochromatic forks}, consisting of two covers
of the same type with a common lower or upper endpoint.
The other two are three-element intervals, which we call
\emph{convex turns},
\[
 \text{valley}\quad x\ls v\lw z,
 \qquad\qquad
 \text{peak}\quad x\lw v\ls z.
\]
The element $v$ is the center of the turn. All six generating
functions are nonsymmetric~\cite[Table~5.2]{McNamara2003}.

The difficulty is to isolate one convex subposet. The elements
filled from an interval of the alphabet form a convex subposet,
but fixing the multiplicities outside this interval generally
leaves a sum over several such subposets. The sum can be
symmetric even if none of its summands is, as a peak and a
valley illustrate in \cref{fig:turn-cancellation}.

\begin{figure}[!ht]
\centering
\begin{tikzpicture}[x=1cm,y=1cm]
 \draw[thin] (-.54,.05) rectangle (0,.59)
   (0,.05) rectangle (.54,.59) (-.54,-.49) rectangle (0,.05);
 \node at (-.27,.32) {$i$};
 \node at (.27,.32) {$j$};
 \node at (-.27,-.22) {$k$};
 \node at (1.32,.05) {$\longleftrightarrow$};
 \node at (3,.05) {$i\le j<k$};
 \node at (4.58,.05) {or};
 \node at (6.16,.05) {$i<k\le j$};
 \node at (0,-.93) {$s_{(2,1)}$};
 \node at (1.32,-.93) {$=$};
 \node at (3,-.93) {$F_{3,\{2\}}$};
 \node at (4.58,-.93) {$+$};
 \node at (6.16,-.93) {$F_{3,\{1\}}$};
\end{tikzpicture}
\caption{Splitting the tableaux of shape $(2,1)$ according to
whether $j<k$ or $k\le j$ gives the generating functions of a
peak and a valley, respectively.}
\label{fig:turn-cancellation}
\end{figure}

McNamara~\cite[Propositions~5.6.2 and~5.6.3]{McNamara2003}
used greedy fillings to isolate a nonsymmetric contribution
when a unique forbidden triple attains a certain lexicographic
maximum. Ties can occur~\cite[Example~5.6.4]{McNamara2003}.
We first recover the prospective rows and columns, which allows
us to treat all the turns at once.

\subsection{Reconstructing the skew diagram}\label{sec:finish}

The maximum number of $1$'s in a semistandard tableau is
attained by filling the top box of each column with a $1$.
We can identify these boxes before we have a diagram.

For $\tau\in\{\wtc,\stc\}$, write $\bar\tau$ for the other type.
A path is a nonempty saturated chain read in increasing poset
order. Write $x<_\tau y$ if some path from $x$ to $y$ contains a
$\tau$-cover. Let $P_\tau$ be the poset on $P$ with this strict
order. We reserve $\lessdot_\tau$ for covers of type $\tau$ in
$P$ and write $\lessdot_{P_\tau}$ for covers in $P_\tau$.
The first and last $\tau$-layers are
\[
 L_\tau=L_\tau(P)=\min P_\tau,\qquad
 T_\tau=T_\tau(P)=\max P_\tau.
\]
In a skew diagram, $L_{\stc}$ and $T_{\stc}$ give the tops
and bottoms of the columns, while $L_{\wtc}$ and $T_{\wtc}$
give the left and right ends of the rows. Write $P-A$ for the
induced subposet on $P\setminus A$ with the restricted labeling
and $P-a$ for $P-\{a\}$.

McNamara and Ward~\cite[proofs of Propositions~4.5 and~5.1]{MW2014}
recover $K_{P-L_{\stc}}$ from the leading coefficient of $K_P$
in $x_1$. Lesnevich and McNamara~\cite[Proposition~3.9]{LM2022}
recover from the monomial support the maximum size of a union
of a given number of convex subposets with only weak covers.
To treat rows and columns alike we use two types of letters,
allowing a tie on a cover precisely when the letter and the
cover have the same type~\cite[Definition~25]{Grinberg2018}.
If $K_P$ is symmetric, we may permute the letters, moving the
weight and type with each letter (\cref{prop:letter-permutation-rule}).
It follows that the generating functions of all four deletions
are symmetric (\cref{lem:end-layers}).

For nonempty $P$, induction on $|P|$ now gives the
\emph{four-deletion condition}. For both types $\tau$, each
of $P-L_\tau$ and $P-T_\tau$ is isomorphic to a Schur-labeled
skew-shape poset. The main step is the following theorem.

\begin{theorem}\label{thm:exclude-turns}
	If $K_P$ is symmetric and $P$ satisfies the four-deletion condition, then $P$ has no convex turn.
\end{theorem}

The idea of moving a letter of maximum multiplicity goes back
to Stanley's proof for natural labelings. We retain the full
generating functions on both sides of the moving letter. This
gives two sums over order ideals. For each ideal common to the
two sums, the same complementary filter occurs in both terms
(\cref{prop:maximum-cut}). This observation allows us to recover
the prospective rows and columns as two families of canonical
chains (\cref{sec:Fillingrule,sec:canonical-chains}).

Deleting the tops and the bottoms of the columns gives two
skew diagrams. The canonical chains tell us how to superimpose
them. Their vertical edges agree, and the horizontal edges
belonging to just one diagram correspond bijectively to the
convex turns of $P$ (\cref{sec:bridges}). If the diagrams agree,
we can also exclude the monochromatic forks and hence recover
a skew diagram for $P$ (\cref{thm:reconstruction}).

We deal with cancellation by comparing the turns multiplicatively.
{Assuming that a turn exists, we} locate the turns with extreme center labels in
\cref{sec:positions}. In \cref{sec:exchanges} we split the
centers and exchange the two middle letters of a four-letter
alphabet {for each of the two assignments $(\wtc,\stc)$ and
$(\stc,\wtc)$ of types to the first and last letters. Dividing
the resulting identities gives a product equal to $1$, with
one rational factor per turn. After cancelling common factors,
we specialize the weights so that all factors are regular at
$\delta=0$ and the factor corresponding to the valley with
largest center label has zero constant term} (\cref{sec:vanishing}). This proves
\cref{thm:exclude-turns} and completes the
\hyperref[proof:stanley]{proof of \cref*{thm:stanley}}.

In \cref{sec:consequences} we deduce Malvenuto's conjecture and
Schur positivity. For nonempty $P$ with $K_P$ symmetric, we also
show that the connected components of $P$ give the irreducible
factorization of $K_P$ in $\QSym$, in $\QSym_{\mathbb Z}$ and
in the ring of formal power series of bounded total degree over
$\mathbb Z$. This answers
Questions~7.1--7.3 of McNamara and Ward~\cite{MW2014} under the
symmetry hypothesis. For earlier irreducibility results without
this hypothesis, see Liu and Weselcouch~\cite{LW2021} and Aval,
Djenabou and McNamara~\cite{ADM2023}.

\section{Preliminaries}
\label{sec:preliminariesi}

We write $\mathbb Z$, $\mathbb N$, and $\mathbb P$ for the sets of integers,
nonnegative integers, and positive integers, respectively.
Unless otherwise specified, $n\in\mathbb N$.
For $i,j\in\mathbb Z$, set
$[i,j]=\{k\in\mathbb Z\mid i\le k\le j\}$ and $[j]=[1,j]$.
In particular, $[i,j]=\varnothing$ if $i>j$.

\subsection{Posets and \texorpdfstring{$P$}{P}-partitions}\label{subsec:posets}

We use the notation and terminology of Stanley~\cite{StanleyEC1} for finite posets.
Let $P=(P,\le_P)$ be a finite poset with $n$ elements. 
We write $x\parallel_P y$ if $x$ and $y$ are incomparable in $P$.
For $x\le_P y$, the \emph{interval} $[x,y]_P$
consists of all $t\in P$ such that $x\le_P t\le_P y$.
We call $x$ and $y$ the \emph{lower endpoint} and \emph{upper endpoint}
of $[x,y]_P$, respectively. 
We say that $y$ \emph{covers} $x$, written
$x\lessdot_P y$, if $x<_P y$ and $[x,y]_P=\{x,y\}$.
We omit the subscript $P$ when the order is clear.
The \emph{dual poset} $P^*$ of a poset $P$ is the poset with the same underlying set as $P$ such that $x\le_{P^*} y$ if and only if $y\le_P x$.

A subposet $Q$ of $P$ is \emph{convex} if
$[x,y]_P\subseteq Q$ whenever $x,y\in Q$ and $x\le_P y$.
A \emph{chain} is a totally ordered subset of $P$.
It is \emph{saturated} if consecutive elements are related by covers in $P$.
A \emph{path} in $P$ is a nonempty saturated chain read from its
least element to its greatest. Its \emph{length} is the number of covers.

Let $P$ and $Q$ be posets on disjoint sets. Their \emph{disjoint union}
$P\sqcup Q$ retains the order on each summand and makes each element
of $P$ incomparable with every element of $Q$. Their \emph{ordered sum}
$P+Q$ retains the two orders and places every element of $P$ below
every element of $Q$.

An \emph{ideal} of $P$ is a subset $I$ such that $y\in I$ and
$x\le_P y$ imply $x\in I$. A \emph{filter} of $P$ is an ideal of $P^*$.
Write $\J(P)$ for the set of all ideals of $P$ and $\J_k(P)$ for the set
of its $k$-element ideals. The ideal and filter generated by a subset $A\subseteq P$ are
\[
\dn_P A=\{x\in P\mid x\le_P a\text{ for some }a\in A\},\qquad
\up_P A=\{x\in P\mid a\le_P x\text{ for some }a\in A\}.
\]
For a singleton $A=\{a\}$, we simply write $\dn_P a$ and $\up_P a$. It is easy to see that a subset $A$ of $P$ is convex if and only if $A=J\setminus I$ for some
ideals $I\subseteq J$ of $P$. 

A \emph{labeling} of $P$ is an injective map
$\omega:P\to\mathbb Z$.
When convenient, we identify elements of $P$ with their labels.
We \emph{standardize} a labeling by replacing the $i$th smallest
label with $i$.
Unless otherwise specified, we assume that the labeling is
standardized, so that $\omega:P\to[n]$ is a bijection,
where $n=|P|$.
Every subset of a labeled poset is regarded as an induced
subposet with the restricted labeling, standardized as needed.
Standardization preserves all comparisons of labels and hence all
cover types. If the subset is convex, its intervals and covers
are inherited from $P$, with the same types. We use the original
labels as names for elements even after standardization.

Let $(P,\omega)$ be a labeled poset. A cover $x\lessdot_P y$ is \emph{weak}, written $x\lw y$, if
$\omega(x)<\omega(y)$, and \emph{strict}, written $x\ls y$, if
$\omega(x)>\omega(y)$. Denote the two cover types by $\wtc$ and
$\stc$, respectively.
The \emph{type word} of a path
$C\colon v_0\lessdot_P v_1\lessdot_P\cdots\lessdot_P v_\ell$
is the word ${\mathbf b}(C)=b_1\cdots b_\ell$ over $\{\wtc,\stc\}$ given by
\[
 b_k=\begin{cases}
 \wtc,&\text{if }v_{k-1}\lw v_k,\\
 \stc,&\text{if }v_{k-1}\ls v_k.
 \end{cases}
\]
A path of length zero has the empty type word, as does the empty chain.
For a word ${\mathbf b}$ over $\{\wtc,\stc\}$, its \emph{complement}
$\overline {\mathbf b}$ is obtained by interchanging $\wtc$ and $\stc$.
For instance, the path $C\colon 5\ls4\ls3\lw6$ has
${\mathbf b}(C)=\mathrm{ssw}$ and $\overline{{\mathbf b}(C)}=\mathrm{wws}$.

\begin{definition}\label{defn:Pomega-partition}
	A \emph{$(P,\omega)$-partition} is a map
	$\sigma:P\to\mathbb P$ satisfying the following conditions.
	\begin{enumerate}
		\item If $ x\lw y$, then $\sigma(x)\le \sigma(y)$.
		\item If $ x\ls y$, then $\sigma(x)< \sigma(y)$.
	\end{enumerate}
\end{definition}
Equivalently, $\sigma$ is order-preserving and
$\sigma(x)<\sigma(y)$ whenever $x<_P y$ and $\omega(x)>\omega(y)$.
Indeed, every saturated chain between such $x$ and $y$ contains a
strict cover. We write $\mathcal A(P,\omega)$ for the set of all
$(P,\omega)$-partitions.

\par\Needspace{8\baselineskip}
\begin{definition}\label{defn:Pomega-pgeneratingfunction}
	The $(P,\omega)$-\emph{partition generating function} $K_{P,\omega}=K_{P,\omega}(\mathbf{x})$, in the variables $\mathbf{x}=(x_1,x_2,\ldots)$, is defined by  
	\begin{align*}
		K_{P,\omega}(\mathbf{x}):=\sum_{\sigma\in\mathcal{A}(P,\omega)}\prod_{v\in P}x_{\sigma(v)}
		=\sum_{\sigma\in\mathcal{A}(P,\omega)}x_{1}^{|\sigma^{-1}(1)|}x_{2}^{|\sigma^{-1}(2)|}\cdots.
	\end{align*}
	For the empty poset, we set $K_\varnothing=1$. When the labeling $\omega$ is clear from the context, we abbreviate $K_{P,\omega}(\mathbf{x})$ by $K_P(\mathbf{x})$, or simply by $K_P$.
\end{definition}

\subsection{Quasisymmetric functions}\label{subsec:quasisymmetric-functions}

A \emph{composition} $\alpha$ of $n$, often denoted by $\alpha\vDash n$, is a finite sequence $(\alpha_1,\ldots,\alpha_k)$ of positive integers summing to $n$.
Given a composition $\alpha=(\alpha_1,\ldots,\alpha_k)$, we call the integers $\alpha_i$ the \emph{parts} of $\alpha$ and define its \emph{weight} to be $|\alpha|=\alpha_1+\cdots+\alpha_k$ and its \emph{length} to be $\ell(\alpha)=k$. We use $i^m$ in the list of parts of a composition to denote a sequence of $m$ parts of size $i$. For convenience we denote
by $\varnothing$ the unique composition of weight and length $0$, called the
\emph{empty composition}.

For $\alpha=(\alpha_1,\ldots,\alpha_k)\vDash n$, set
\[
 \operatorname{Set}(\alpha)
 =\{\alpha_1+\cdots+\alpha_j\mid j\in[k-1]\}\subseteq[n-1].
\]
This gives a bijection between the compositions of $n$ and the
subsets of $[n-1]$. Its inverse sends a nonempty subset
$S=\{s_1<\cdots<s_k\}$ to
\[
 \operatorname{Comp}_n(S)=(s_1,s_2-s_1,\ldots,s_k-s_{k-1},n-s_k).
\]
Set $\operatorname{Comp}_n(\varnothing)=(n)$ for $n>0$ and
$\operatorname{Comp}_0(\varnothing)=\varnothing$.
We omit the subscript $n$ when the weight is clear. The
\emph{complement} of $\alpha$ is
$\alpha^c=\operatorname{Comp}_n([n-1]\setminus\operatorname{Set}(\alpha))$.

Given compositions $\alpha$ and $\beta$, we say that $\alpha$ is {\em a refinement} of $\beta$, denoted by $\alpha\preceq\beta$,  if $\beta$ can be obtained from
$\alpha$ by adding together adjacent parts of $\alpha$. Thus, $\alpha\preceq \beta$ if and only if $|\alpha|=|\beta|$ and $\operatorname{Set}(\beta)\subseteq\operatorname{Set}(\alpha)$.

\begin{definition}\label{defn:QSym}
	A \emph{quasisymmetric function} is a formal power series
	$f(\mathbf{x})\in\mathbb Q[[\mathbf{x}]]$ of bounded total degree such
	that, for each composition $\alpha=(\alpha_1,\ldots,\alpha_k)$,
	the coefficient
	\[
	[x_{i_1}^{\alpha_1}\cdots x_{i_k}^{\alpha_k}]f(\mathbf{x})
	\]
	is independent of the choice of
	$1\le i_1<\cdots<i_k$. 
\end{definition}

We write $\QSym$ for the algebra of quasisymmetric
functions. It is a connected graded Hopf algebra with grading
$$
\QSym=\bigoplus_{n\geq0}\QSym_n,
$$
where, for each $n\geq0$, the homogeneous component
$\QSym_n$ has the monomial basis
$\{M_\alpha\mid \alpha\vDash n\}$ and the fundamental basis
$\{F_\alpha\mid \alpha\vDash n\}$. Let $\alpha=(\alpha_1,\alpha_2,\ldots,\alpha_k)$ be a composition of $n$. The \emph{monomial quasisymmetric function} $M_{\alpha}$ is defined by
\begin{align*}
	M_{\alpha}:=\sum_{1\le i_1<\cdots< i_k}x_{i_1}^{\alpha_1}\cdots x_{i_k}^{\alpha_k},
\end{align*}
and the \emph{fundamental quasisymmetric function} $F_{\alpha}$ is defined by
\begin{align*}
	F_{\alpha}:=\sum_{\substack{1\le i_1\le\cdots\le i_n \\ i_t<i_{t+1} \text{ if }t\in \operatorname{Set}(\alpha)} }x_{i_1}\cdots x_{i_n},
\end{align*}
or equivalently, 
\begin{align*}
	F_{\alpha}=\sum_{\beta \preceq\alpha}M_{\beta}.
\end{align*}
For $n\ge0$ and $S\subseteq[n-1]$, write
\[
 M_{n,S}=M_{\operatorname{Comp}_n(S)},\qquad
 F_{n,S}=F_{\operatorname{Comp}_n(S)}.
\]
In degree zero we set $M_{0,\varnothing}=M_\varnothing
=F_{0,\varnothing}=F_\varnothing=1$.

A \emph{linear extension} of $P$ is a listing
$v_1,\ldots,v_n$ of its elements such that
$v_i<_P v_j$ implies $i<j$.
Let $\mathcal L(P,\omega)$ denote the set of permutations
$\pi=\omega(v_1)\cdots\omega(v_n)$ obtained by reading
the standardized labels along the linear extensions of $P$.
The unique linear extension of the empty poset
corresponds to the empty permutation.

For each $\pi=\pi_1\cdots\pi_n\in\mathcal L(P,\omega)$,
we also regard $\pi$ as the total order on the underlying
set of $P$ given by
\[
\omega^{-1}(\pi_1)<_\pi\cdots<_\pi\omega^{-1}(\pi_n),
\]
with the same standardized labeling $\omega$. In particular, for
a restriction to a subset we take the inverse of its standardized
labeling in this formula.
The \emph{descent set} of a permutation
$\pi=\pi_1\cdots\pi_n\in\mathfrak S_n$ is
\[
D(\pi)=\{i\in[n-1]\mid \pi_i>\pi_{i+1}\}.
\]

\begin{theorem}[{\cite[Corollary~7.19.5]{StanleyEC2}}]
	\label{thm:KpomegainQSym}
	For every labeled poset $(P,\omega)$ with $n$ elements,
	\[
	K_{P,\omega}
	=\sum_{\pi\in\mathcal L(P,\omega)}
	F_{n,D(\pi)}
	\in\QSym_n.
	\]
\end{theorem}

\begin{corollary}\label{cor:monomial-linear-extensions}
	Let $(P,\omega)$ be a labeled poset with $n$ elements.
	For every composition $\beta\vDash n$, we have
	\begin{equation*}
		[M_\beta]K_{P,\omega}
		=
		\bigl|\{\pi\in\mathcal L(P,\omega)
		\mid D(\pi)\subseteq\operatorname{Set}(\beta)\}\bigr|.
	\end{equation*}
\end{corollary}

\begin{proof}
	For every $S\subseteq[n-1]$, the monomial expansion
	of $F_{n,S}$ gives
	\[
	[M_\beta]F_{n,S}
	=
	\begin{cases}
		1,&\text{if }S\subseteq\operatorname{Set}(\beta),\\
		0,&\text{otherwise}.
	\end{cases}
	\]
	The result follows by extracting the coefficient
	of $M_\beta$ on both sides of the identity in
	\cref{thm:KpomegainQSym}.
\end{proof} 

\subsection{Symmetric functions}

A \emph{partition} of $n$, written $\lambda\vdash n$,
is a composition $(\lambda_1,\ldots,\lambda_k)$
with weakly decreasing parts.
We set $\lambda_i=0$ for $i>k$ and count only positive
parts in $\ell(\lambda)$.
The \emph{conjugate partition} $\lambda'=(\lambda'_1,\lambda'_2,\ldots)$ is defined by $\lambda_i'=|\{j\mid \lambda_j\ge i\}|$.

\begin{figure}[htbp]
	\centering 	
	\begin{tikzpicture}[scale=0.6, baseline=(current bounding box.center)]
		\foreach \r/\len in {1/5,2/4,3/2,4/2}{
			\foreach \c in {1,...,\len}{
				\draw (\c-1,-\r+1) rectangle (\c,-\r);
			}
		}
		\node at (2.5,-4.8) {$\lambda=(5,4,2,2)$};
	\end{tikzpicture}
	\hspace{1.5cm}
	\begin{tikzpicture}[scale=0.6, baseline=(current bounding box.center)]
		\foreach \r/\start/\end in {1/4/5,2/2/4,3/2/2,4/1/2}{
			\foreach \c in {\start,...,\end}{
				\draw (\c-1,-\r+1) rectangle (\c,-\r);
			}
		}
		\node at (2.5,-4.8) {$\lambda/\mu=(5,4,2,2)/(3,1,1)$};
	\end{tikzpicture} 	
	\caption{The Young diagram of $\lambda=(5,4,2,2)$ and the skew diagram $\lambda/\mu$ for $\mu=(3,1,1)$.}\label{figure:lambdaandlambdamu}
\end{figure}
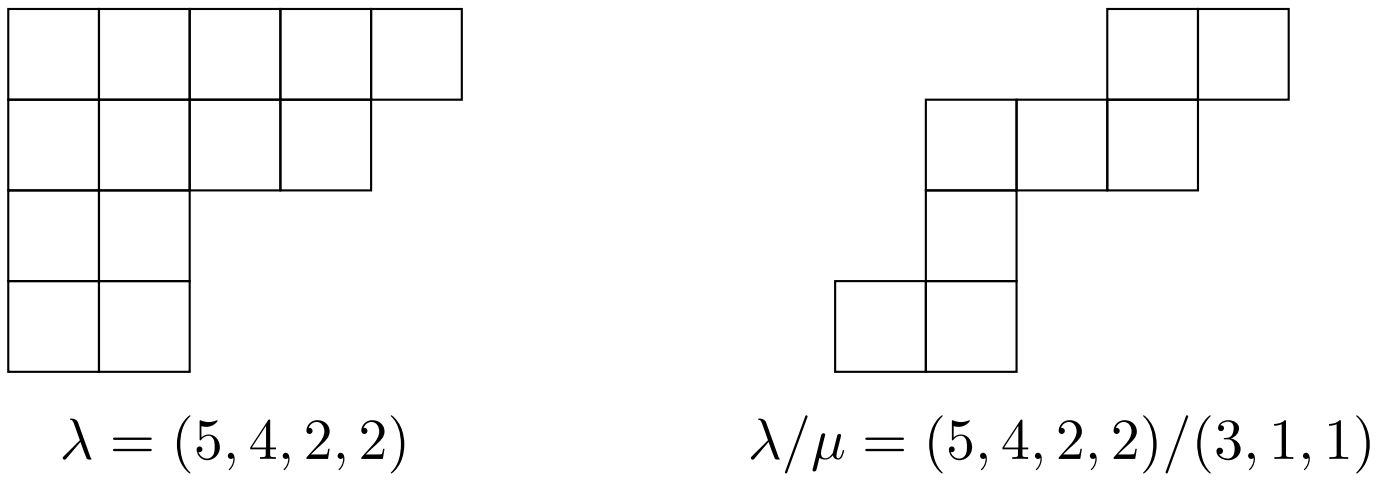

We draw the \emph{Young diagram} of a partition $\lambda$ in English notation, with
$\lambda_i$ left-justified boxes in row $i$, where rows are numbered from top
to bottom and columns from left to right.
For partitions $\lambda$ and $\mu$, write $\mu\subseteq\lambda$ if
$\mu_i\le\lambda_i$ for all $i$. In this case the \emph{skew diagram}
$\lambda/\mu$ is obtained by removing the diagram of $\mu$ from the
upper-left corner of the diagram of $\lambda$. When $\mu=\varnothing$, we simply write $\lambda$ instead of $\lambda/\mu$. We call $|\lambda/\mu|:=|\lambda|-|\mu|$ the \emph{size} of $\lambda/\mu$.
A skew diagram is \emph{connected} if it is nonempty and any two
of its boxes can be joined by a sequence of boxes in the diagram
in which consecutive boxes share a side.
A \emph{ribbon} is a connected skew diagram containing no
$2\times2$ block of boxes.
A ribbon with $n$ boxes is an \emph{$n$-ribbon}.
For example, the skew diagram in \cref{figure:lambdaandlambdamu} is an $8$-ribbon.

A {\em symmetric function} in the variables $\mathbf{x}=(x_1,x_2,\ldots)$ is a formal power series $f(\mathbf{x})\in \mathbb{Q}[[\mathbf{x}]]$ of bounded total degree such that $f(x_1,x_2,\ldots)=f(x_{\pi(1)},x_{\pi(2)},\ldots)$ for each
permutation $\pi$ of the set $\mathbb{P}$. The ring of all symmetric functions, denoted by
$\Sym=\bigoplus_{n\geq 0}\Sym_n$, 
is a graded Hopf subalgebra of $\QSym$, where $\Sym_n$ denotes the space of homogeneous symmetric functions of degree $n$.
Hence
\begin{align*}
	f(\mathbf{x})=\sum_{\alpha\vDash n}c_\alpha M_\alpha\in\Sym_n
	\iff
	c_\alpha=c_\beta
	\quad\text{whenever }\alpha,\beta
	\text{ have the same multiset of parts}.
\end{align*}

For $n\ge1$, the \emph{elementary}, \emph{complete homogeneous}, and \emph{power sum symmetric functions} are defined by
\[
e_n=\sum_{i_1<\cdots<i_n}x_{i_1}\cdots x_{i_n},\qquad
h_n=\sum_{i_1\le\cdots\le i_n}x_{i_1}\cdots x_{i_n},\qquad
p_n=\sum_{i} x_i^n .
\]
We set $e_0=h_0=1$.
For partitions  $\lambda=(\lambda_1,\ldots,\lambda_k)$, define
\begin{align*}
	e_{\lambda}=e_{\lambda_1}\cdots e_{\lambda_k},\qquad h_{\lambda}=h_{\lambda_1}\cdots h_{\lambda_k},\qquad p_{\lambda}=p_{\lambda_1}\cdots p_{\lambda_k},
\end{align*}
and let $m_{\lambda}$ denote the \emph{monomial symmetric function} indexed by $\lambda$.
Each of the families $(e_j)_{j\ge1}$, $(h_j)_{j\ge1}$, and
$(p_j)_{j\ge1}$ freely generates the algebra $\Sym$ over $\mathbb Q$. Moreover,
for every $n\ge 0$, the sets $\{m_{\lambda}\mid \lambda\vdash n\}$,  $\{e_{\lambda}\mid \lambda\vdash n\}$, $\{h_{\lambda}\mid \lambda\vdash n\}$, and $\{p_{\lambda}\mid \lambda\vdash n\}$ are all bases of  the homogeneous component $\Sym_n$.

Let $\lambda/\mu$ be a skew diagram.
A \emph{semistandard Young tableau} (SSYT) of shape
$\lambda/\mu$ is a filling of the boxes of $\lambda/\mu$
with positive integers such that the entries weakly
increase from left to right in each row and strictly
increase from top to bottom in each column.
We write $\mathrm{sh}(T)=\lambda/\mu$ and denote by
$\mathrm{SSYT}(\lambda/\mu)$ the set of all SSYTs
of shape $\lambda/\mu$.
The \emph{type} of $T$ is the sequence
$\alpha=(\alpha_1,\alpha_2,\ldots)$ of nonnegative
integers, where $\alpha_i=\alpha_i(T)$ is the number
of entries of $T$ equal to $i$.
We write $\mathrm{type}(T)=\alpha$.
For any SSYT $T$ of type $\alpha$, write
$\mathbf{x}^T=x_1^{\alpha_1(T)}x_2^{\alpha_2(T)}\cdots$.

\begin{definition}
	Let $\lambda/\mu$ be a skew diagram.
	The \emph{skew Schur function} $s_{\lambda/\mu}=s_{\lambda/\mu}(\mathbf{x})$ of shape $\lambda/\mu$ in the variables $\mathbf{x}=(x_1,x_2,\cdots)$ is the formal power series 
	\begin{align*}
		s_{\lambda/\mu}(\mathbf{x}):=\sum_{T\in\mathrm{SSYT}(\lambda/\mu)}\mathbf{x}^T.
	\end{align*}
	If $\mu=\varnothing$, so $\lambda/\mu=\lambda$, then we call $s_{\lambda}(\mathbf{x})$
	the \emph{Schur function} of shape $\lambda$.
\end{definition}

The set $\{s_{\lambda}\mid \lambda\vdash n\}$ of Schur functions forms a basis of  the homogeneous component $\Sym_n$.
The skew Schur function $s_{\lambda/\mu}$ expands in the 
Schur basis as
$$
s_{\lambda/\mu}
=\sum_{\nu}
c_{\mu\nu}^{\lambda}s_{\nu},
$$
where $c_{\mu\nu}^{\lambda}$ are the 
\emph{Littlewood--Richardson coefficients}.
These coefficients also describe the structure constants in the algebra of symmetric
functions. In particular, they describe the multiplication rule for Schur functions,
$$
s_{\mu}s_{\nu}=\sum_{\lambda}c_{\mu\nu}^{\lambda} s_{\lambda}.
$$
For $n\ge1$, we have
$h_n=s_{(n)}$ and $e_n=s_{(1^n)}$.
With $h_j=0$ for $j<0$, the Jacobi--Trudi identity
\cite[Theorem~7.16.1]{StanleyEC2} gives
\[
s_{\lambda/\mu}=\det\bigl(h_{\lambda_i-\mu_j-i+j}\bigr)_{1\le i,j\le r}
\qquad(r\ge\ell(\lambda)).
\]

\subsection{Schur-labeled skew-shape posets}\label{subsec:Schurlabeledskewshapeposets}

Let $\lambda/\mu$ be a skew diagram of size $n$. Its
\emph{skew-shape poset} $P_{\lambda/\mu}$ consists of its boxes
ordered coordinatewise, so that
\[
 (i,j)\le_{P_{\lambda/\mu}}(i',j')
 \quad\Longleftrightarrow\quad
 i\le i'\text{ and }j\le j'.
\]
Following McNamara~\cite[Example~2.4]{McNamara2006}, with the row
order reversed to conform to English notation, we call a bijection
$\gamma:P_{\lambda/\mu}\to[n]$ a \emph{Schur labeling} if the labels
increase from left to right along rows and from bottom to top along
columns. The diagram is convex in $\mathbb P^2$, being the
difference of the nested order ideals $\mu\subseteq\lambda$.
Thus the covers are exactly the pairs of boxes sharing a side.
Equivalently, a Schur labeling makes rightward covers weak and
downward covers strict.

Following Stanley~\cite[Section~7.19]{StanleyEC2},
we denote by $\omega_{\lambda/\mu}$ the particular Schur
labeling obtained by numbering the boxes consecutively
from $1$ to $n$, reading the nonempty columns from left
to right and each column from bottom to top.

\begin{example}
	For our running example, take $\lambda/\mu=(5,4,4)/(1)$ and
	let $P_{\mathrm{ex}}$ denote $P_{\lambda/\mu}$ with the labeling
	$\omega_{\lambda/\mu}$. \Cref{fig:skew-diagram-schur-poset}
	shows the labeled diagram and the Hasse diagram of $P_{\mathrm{ex}}$.
	We use the original labels as names for its elements throughout.
	
	\begin{figure}[H]
		\centering
		\begin{tikzpicture}[scale=.80,every node/.style={font=\normalsize}]
			
			\begin{scope}
				\foreach \r/\c/\lab in {
					1/2/5,1/3/8,1/4/11,1/5/12,
					2/1/2,2/2/4,2/3/7,2/4/10,
					3/1/1,3/2/3,3/3/6,3/4/9%
				}{
					\draw (\c-1,4-\r) rectangle (\c,5-\r);
					\node at (\c-.5,4.5-\r) {$\lab$};
				}
			\end{scope}
			
			\begin{scope}[shift={(8,1)}]
				
				\coordinate (v1)  at (0,1);
				\coordinate (v2)  at (1,0);
				\coordinate (v3)  at (1,2);
				\coordinate (v4)  at (2,1);
				\coordinate (v5)  at (3,0);
				\coordinate (v6)  at (2,3);
				\coordinate (v7)  at (3,2);
				\coordinate (v8)  at (4,1);
				\coordinate (v9)  at (3,4);
				\coordinate (v10) at (4,3);
				\coordinate (v11) at (5,2);
				\coordinate (v12) at (6,3);
				
				\foreach \a/\b in {
					1/3,3/6,6/9,
					2/4,4/7,7/10,
					5/8,8/11,11/12%
				}{
					\draw[weak] (v\a)--(v\b);
				}
				
				\foreach \a/\b in {
					2/1,
					5/4,4/3,
					8/7,7/6,
					11/10,10/9%
				}{
					\draw[strict] (v\a)--(v\b);
				}
				
				\foreach \v/\anc in {
					1/east,
					2/south,
					3/west,
					4/east,
					5/north,
					6/west,
					7/east,
					8/south,
					9/west,
					10/east,
					11/south,
					12/south%
				}{
					\fill (v\v) circle (2.2pt);
					\node[anchor=\anc,inner sep=5pt] at (v\v) {$\v$};
				}
				
			\end{scope}
		\end{tikzpicture}
		
		\caption{The column reading of $(5,4,4)/(1)$ and the Hasse
			diagram of $P_{\mathrm{ex}}$. Solid edges denote weak covers
			and dashed edges denote strict covers.}
		\label{fig:skew-diagram-schur-poset}
	\end{figure}
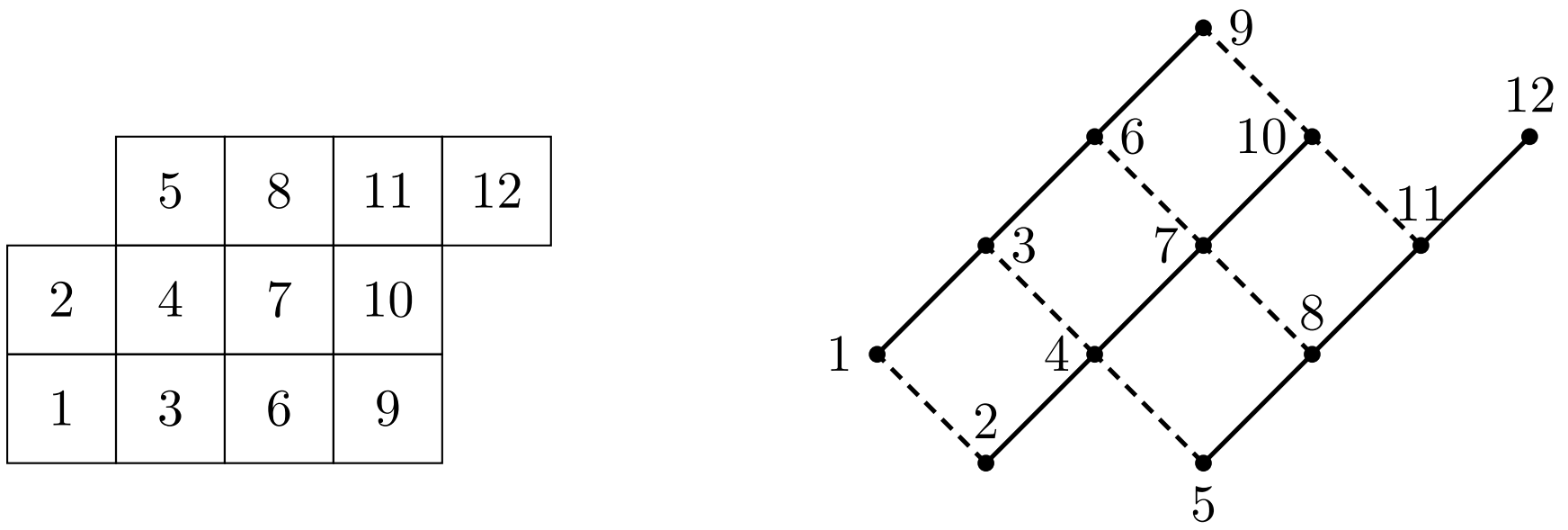
\end{example}

For a labeled poset $(P,\omega)$, the \emph{label orientation}
is the orientation of its Hasse diagram obtained by directing
each edge from the endpoint with the smaller label to the
endpoint with the larger label. For a Schur-labeled skew-shape
poset, every horizontal edge is directed eastward and every
vertical edge is directed northward. In particular, this
orientation is acyclic, since labels strictly increase along
every directed edge.

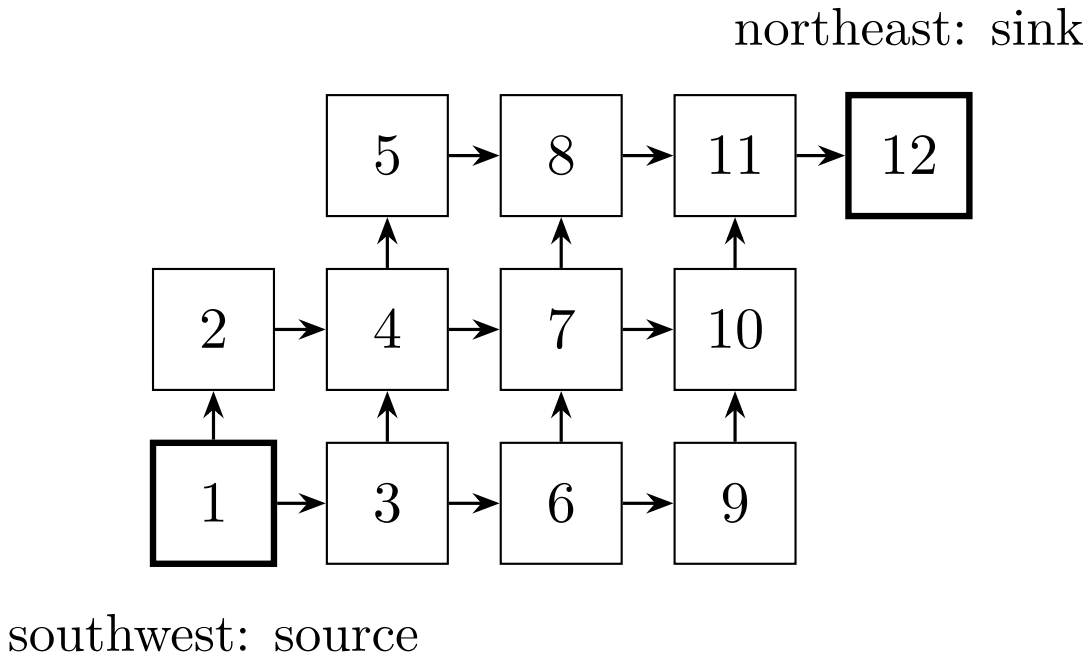
\begin{figure}[H]
	\centering
	\begin{tikzpicture}[
		x=1.15cm,
		y=1.15cm,
		box/.style={
			draw,
			rectangle,
			minimum width=8mm,
			minimum height=8mm,
			inner sep=0pt,
			font=\normalsize
		},
		source/.style={box,line width=1.2pt},
		sink/.style={box,line width=1.2pt},
		arr/.style={-{Stealth[length=1.8mm]},semithick}
		]
		
		
		\node[source] (b1) at (0,0) {1};
		\node[box]    (b3) at (1,0) {3};
		\node[box]    (b6) at (2,0) {6};
		\node[box]    (b9) at (3,0) {9};
		
		\node[box] (b2)  at (0,1) {2};
		\node[box] (b4)  at (1,1) {4};
		\node[box] (b7)  at (2,1) {7};
		\node[box] (b10) at (3,1) {10};
		
		\node[box] (b5)  at (1,2) {5};
		\node[box] (b8)  at (2,2) {8};
		\node[box] (b11) at (3,2) {11};
		\node[sink] (b12) at (4,2) {12};
		
		\draw[arr] (b1.east) -- (b3.west);
		\draw[arr] (b3.east) -- (b6.west);
		\draw[arr] (b6.east) -- (b9.west);
		
		\draw[arr] (b2.east) -- (b4.west);
		\draw[arr] (b4.east) -- (b7.west);
		\draw[arr] (b7.east) -- (b10.west);
		
		\draw[arr] (b5.east) -- (b8.west);
		\draw[arr] (b8.east) -- (b11.west);
		\draw[arr] (b11.east) -- (b12.west);
		
		\draw[arr] (b1.north) -- (b2.south);
		\draw[arr] (b3.north) -- (b4.south);
		\draw[arr] (b4.north) -- (b5.south);
		\draw[arr] (b6.north) -- (b7.south);
		\draw[arr] (b7.north) -- (b8.south);
		\draw[arr] (b9.north) -- (b10.south);
		\draw[arr] (b10.north) -- (b11.south);
		
		\node[font=\small,anchor=north] at (0,-0.52)
		{southwest: source};
		
		\node[font=\small,anchor=south] at (4,2.52)
		{northeast: sink};
		
	\end{tikzpicture}
	
	\caption{The label orientation of the Schur-labeled
		skew-shape poset associated with $(5,4,4)/(1)$.
		Each arrow points toward the larger label. The
		southwest and northeast boxes are the unique source
		and sink, respectively.}
	\label{fig:label-orientation-example}
\end{figure}

In a connected skew diagram we consider only nonempty rows and
columns. Consecutive rows overlap in at least one column, since
otherwise the diagram would be disconnected. Thus the leftmost box of each row except the bottom
row has a neighbor immediately below it. Dually, the rightmost
box of each row except the top row has a neighbor immediately above
it. Hence the southwestern box is the unique source and the
northeastern box is the unique sink. In a finite acyclic digraph
every vertex lies on a directed path from a source to a sink.
It follows that the southwestern and northeastern boxes carry the
smallest and largest labels, respectively. \Cref{fig:label-orientation-example}
illustrates this property for $P_{\mathrm{ex}}$.

For every Schur labeling $\gamma$ of $P_{\lambda/\mu}$, the
$(P_{\lambda/\mu},\gamma)$-partitions are precisely the semistandard
Young tableaux of shape $\lambda/\mu$. In particular,
\[
 K_{P_{\lambda/\mu},\gamma}=s_{\lambda/\mu}.
\]

An \emph{order isomorphism} $\varphi:P\to Q$ is a bijection such that
$x\le_P y$ if and only if $\varphi(x)\le_Q\varphi(y)$. We write
$P\cong Q$ if such a map exists. For labeled posets we write
$(P,\omega)\cong(Q,\gamma)$ if there is an order isomorphism
$\varphi:P\to Q$ satisfying $\omega=\gamma\circ\varphi$.
Such an isomorphism preserves the numerical labels and hence both
cover types.

If $(P,\omega)\cong(P_{\lambda/\mu},\gamma)$ for some
Schur labeling $\gamma$, then the isomorphism induces a
weight-preserving bijection between $(P,\omega)$-partitions
and semistandard Young tableaux of shape $\lambda/\mu$.
Thus $K_{P,\omega}=s_{\lambda/\mu}$, proving the converse
of \cref{thm:stanley}.

To prove \cref{thm:stanley}, it suffices to find a skew
diagram $\lambda/\mu$ and an order isomorphism
$\varphi:P\to P_{\lambda/\mu}$ preserving both cover types.
Indeed, the unique labeling $\gamma$ for which $\varphi$
is a labeled isomorphism is $\gamma=\omega\circ\varphi^{-1}$.
This is a Schur labeling precisely when $\varphi$ preserves
both cover types.

The freedom to choose $\gamma$ is essential. Consider the poset
on $[3]$ with the identity labeling and the single cover $1\lw3$
\cite[Remark~6.14]{MalvenutoThesis}. It has $K_P=h_2h_1$ and is
realized by $(3,2)/(2)$ with $1,3$ in the bottom row and $2$ in
the top row. No choice of skew diagram realizes this labeled poset
with the column reading $\omega_{\lambda/\mu}$. Indeed, the absence
of strict covers forces each column to contain at most one box,
so the two boxes in the same row would have consecutive labels.

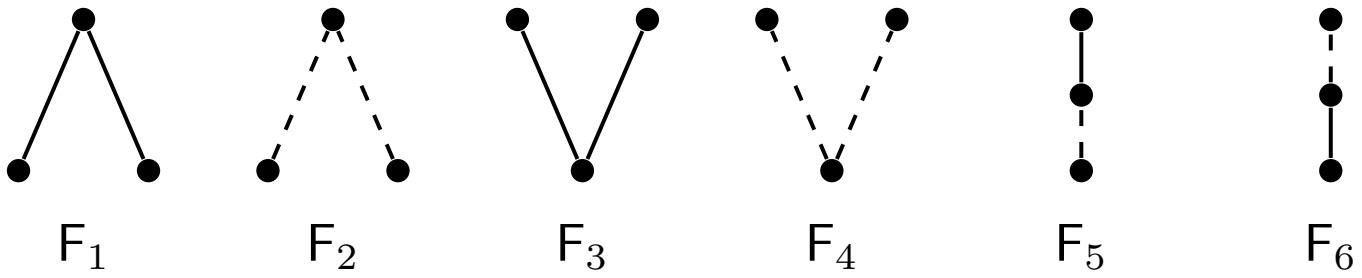
\begin{figure}[ht]
	\centering
	\begin{tikzpicture}[
		x=1cm,y=1cm,
		vertex/.style={circle,fill=black,inner sep=1.55pt},
		weak/.style={draw=black,line width=.75pt},
		strict/.style={draw=black,line width=.75pt,dashed},
		lab/.style={font=\small,inner sep=1pt}
		]
		
		\begin{scope}[xshift=0cm]
			\node[vertex] (fOneL) at (-.43,0) {};
			\node[vertex] (fOneR) at ( .43,0) {};
			\node[vertex] (fOneU) at (0,1.0) {};
			\draw[weak] (fOneL)--(fOneU);
			\draw[weak] (fOneR)--(fOneU);
			\node[lab] at (0,-.5) {$\mathsf F_1$};
		\end{scope}
		
		\begin{scope}[xshift=1.65cm]
			\node[vertex] (fTwoL) at (-.43,0) {};
			\node[vertex] (fTwoR) at ( .43,0) {};
			\node[vertex] (fTwoU) at (0,1.0) {};
			\draw[strict] (fTwoL)--(fTwoU);
			\draw[strict] (fTwoR)--(fTwoU);
			\node[lab] at (0,-.5) {$\mathsf F_2$};
		\end{scope}
		
		\begin{scope}[xshift=3.30cm]
			\node[vertex] (fThreeD) at (0,0) {};
			\node[vertex] (fThreeL) at (-.43,1.0) {};
			\node[vertex] (fThreeR) at ( .43,1.0) {};
			\draw[weak] (fThreeD)--(fThreeL);
			\draw[weak] (fThreeD)--(fThreeR);
			\node[lab] at (0,-.5) {$\mathsf F_3$};
		\end{scope}
		
		\begin{scope}[xshift=4.95cm]
			\node[vertex] (fFourD) at (0,0) {};
			\node[vertex] (fFourL) at (-.43,1.0) {};
			\node[vertex] (fFourR) at ( .43,1.0) {};
			\draw[strict] (fFourD)--(fFourL);
			\draw[strict] (fFourD)--(fFourR);
			\node[lab] at (0,-.5) {$\mathsf F_4$};
		\end{scope}
		
		\begin{scope}[xshift=6.60cm]
			\node[vertex] (fFiveD) at (0,0) {};
			\node[vertex] (fFiveM) at (0,.5) {};
			\node[vertex] (fFiveU) at (0,1.0) {};
			\draw[strict] (fFiveD)--(fFiveM);
			\draw[weak] (fFiveM)--(fFiveU);
			\node[lab] at (0,-.5) {$\mathsf F_5$};
		\end{scope}
		
		\begin{scope}[xshift=8.25cm]
			\node[vertex] (fSixD) at (0,0) {};
			\node[vertex] (fSixM) at (0,.5) {};
			\node[vertex] (fSixU) at (0,1.0) {};
			\draw[weak] (fSixD)--(fSixM);
			\draw[strict] (fSixM)--(fSixU);
			\node[lab] at (0,-.5) {$\mathsf F_6$};
		\end{scope}
	\end{tikzpicture}
	
	\caption{The six forbidden convex configurations, redrawn from
		McNamara~\cite[Figure~7]{McNamara2006}. Solid edges denote weak
		covers and dashed edges denote strict covers.}
	\label{fig:forbidden}
\end{figure}

Malvenuto~\cite{Malvenuto1993,MalvenutoThesis} characterized
Schur-labeled skew-shape posets in terms of the six configurations
$\mathsf F_1,\ldots,\mathsf F_6$ in
\cref{fig:forbidden}. A \emph{convex copy} of a configuration is
a convex subposet order-isomorphic to it by a map preserving
both cover types. The configurations prescribe no other
comparisons between numerical labels.

\begin{theorem}[{\cite[Theorem~3.9]{McNamara2006}}]\label{thm:McNamara-local}
	A finite labeled poset $P$ is isomorphic to a Schur-labeled
	skew-shape poset if and only if it contains no convex copy of
	any of $\mathsf F_1,\ldots,\mathsf F_6$.
\end{theorem}

Two distinct covers with a common lower (resp.\ upper)
endpoint form an \emph{upward fork} (resp.\ a
\emph{downward fork}).
A fork is \emph{monochromatic} if its two covers are
both weak or both strict, and \emph{two-color} otherwise.
The monochromatic downward forks are the convex copies of
$\mathsf F_1$ and $\mathsf F_2$, and the monochromatic upward
forks are those of $\mathsf F_3$ and $\mathsf F_4$.

A \emph{convex turn}, or simply a \emph{turn}, is a three-element
interval with one weak and one strict cover. A turn with type word
$\mathrm{sw}$ is a \emph{valley} ($\mathsf F_5$), and one with type
word $\mathrm{ws}$ is a \emph{peak} ($\mathsf F_6$).

In an arbitrary labeled poset we call an interval a
\emph{rectangle} if it is order-isomorphic to $[h]\times[w]$ for some $h,w\ge1$, with
strict covers corresponding to steps in the first coordinate
and weak covers to steps in the second. A $2\times2$ rectangle
is a \emph{square}. For a turn or a square, \emph{bottom} and
\emph{top} refer to the lower and upper endpoints, respectively.
Thus in a skew diagram the top of a square is its southeast box,
whereas the top of a column is its northernmost box.

\subsection{Hopf algebra structures of \texorpdfstring{$\QSym$}{QSym} and
\texorpdfstring{$\Sym$}{Sym}}\label{subsec:coproduct}

In this subsection letters stand for independent commuting variables.
For disjoint ordered alphabets $X$ and $Y$, the ordered sum $X+Y$
places every letter of $X$ before every letter of $Y$, preserving
the order within each alphabet. We also use a letter to denote the
corresponding one-letter alphabet. For $F\in\QSym$ write
\[
F(X,Y)=F(X+Y)=(\Delta F)(X,Y).
\]
Let $\alpha=(\alpha_1,\ldots,\alpha_k)$. In each term of
$M_\alpha(X+Y)$, the letters from $X$ form an initial segment of
the chosen list. Grouping terms by the length of this segment
gives the coproduct formula~\cite[Proposition~5.1.7]{GR}
\begin{align}\label{eq:monomial-coproduct}
	\Delta(M_{\alpha})=\sum_{i=0}^k M_{(\alpha_1,\cdots,\alpha_i)}\otimes  M_{(\alpha_{i+1},\cdots,\alpha_k)}.
\end{align} 

Since $p_j=M_{(j)}$ for $j\ge1$, \eqref{eq:monomial-coproduct} gives
$\Delta (p_j)=p_j\otimes1+1\otimes p_j$. In particular, the iterated
coproduct of $p_j$ is invariant under every permutation of the tensor
factors. The same holds for every $F\in\Sym$, since the coproduct
respects multiplication and the power sums generate $\Sym$ over
$\mathbb Q$.

For disjoint labeled posets $(P,\omega_P)$ and $(Q,\omega_Q)$,
let $\omega$ be any labeling of $P\sqcup Q$ whose restrictions
standardize to $\omega_P$ and $\omega_Q$, respectively.
Thus the labels of the two summands may be interleaved arbitrarily.
The product and coproduct rules of Aliniaeifard, Wang and
van Willigenburg~\cite[Propositions~3.3 and~3.4]{AWW} with unit
vertex weights give the following identities. For the disjoint union,
\begin{equation}\label{eq:union}
 K_{P\sqcup Q,\omega}=K_{P,\omega_P}K_{Q,\omega_Q}.
\end{equation}
For a single labeled poset $(P,\omega)$ the coproduct is
\begin{equation}\label{eq:KP-coproduct-new}
 \Delta K_{P,\omega}
 =\sum_{I\in\J(P)}K_{I,\omega|_I}\otimes K_{P\setminus I,\omega|_{P\setminus I}}.
\end{equation}
Iterating over $m\ge2$ alphabets gives
\begin{equation}\label{eq:KP-second-coproduct-new}
	\Delta^{(m-1)}K_P=
	\sum_{\substack{\varnothing=I_0\subseteq I_1\subseteq\cdots\subseteq I_m=P\\ I_i\in\J(P)}}
	\quad\bigotimes_{i=1}^m K_{I_i\setminus I_{i-1}} .
\end{equation}

\subsection{Label complementation and order duality}\label{sec:mixed-alphabets}
Let $(P,\omega)$ be a labeled poset with $|P|=n$.
The \emph{dual (or complementary) labeling} of $P$
is the bijection
$\omega^*:P\rightarrow[n]$ defined by
\[
\omega^*(x)=n+1-\omega(x)
\qquad\text{for all }x\in P.
\]

We give the order dual $P^*$ the original labeling $\omega$ and
write $\bar P=(P,\omega^*)$ and $\overline{P^*}=(P^*,\omega^*)$.
For a word $\mathbf b=b_1\cdots b_r$, write
$\mathbf b^{\mathrm{rev}}=b_r\cdots b_1$.

Let $C$ be a path in $P$ with type word $\mathbf b$.
Label complementation interchanges weak and strict covers
without reversing the path, so the type word of $C$ in
$\bar P$ is $\overline{\mathbf b}$.
Passing to the order dual reverses the path and interchanges
the two cover types, giving the type word
$\overline{\mathbf b^{\mathrm{rev}}}$ in $P^*$.
Combining the two operations reverses the path but preserves
the type of each cover, giving the type word
$\mathbf b^{\mathrm{rev}}$ in $\overline{P^*}$.

Thus label complementation, alone or combined with order
duality, interchanges peaks and valleys, whereas order
duality alone preserves both.
\Cref{tab:order-duality-label-complementation} summarizes
the effects of these operations.

\begin{table}[htbp]
	\centering
	\caption{Effects of Order Duality and Label Complementation}
	\label{tab:order-duality-label-complementation}
	\small
	\renewcommand{\arraystretch}{1.25}
	\setlength{\tabcolsep}{5pt}
	\begin{tabular}{r@{\;}c@{\;}lccc}
		\toprule
		\multicolumn{3}{c}{\text{Labeled poset}}
		& \text{Cover types}
		& \text{Peak/valley type}
		& \text{Interval endpoints}
		\\
		\midrule
		$P$ & $=$ & $(P,\omega)$
		& preserved & preserved & preserved\\
		
		$\overline{P}$ & $=$ & $(P,\omega^*)$
		& exchanged & exchanged & preserved\\
		
		$P^*$ & $=$ & $(P^*,\omega)$
		& exchanged & preserved & exchanged\\
		
		$\overline{P^*}$ & $=$ & $(P^*,\omega^*)$
		& preserved & exchanged & exchanged\\
		\bottomrule
	\end{tabular}
\end{table}

Combining the two operations preserves cover types. For partitions
with values in $[m]$, the bijection $i\mapsto m+1-i$ therefore gives
\[
K_{P^*,\omega^*}(x_1,\ldots,x_m)=K_{P,\omega}(x_m,\ldots,x_1).
\]

Define the \emph{linear involution} $\Omega$ of $\QSym$ by $\Omega(1)=1$ and
$\Omega F_{n,S}=F_{n,[n-1]\setminus S}$. Equivalently, $\Omega F_\alpha=F_{\alpha^c}$ for every
composition $\alpha$.
Applying the linear extension formula of
\cref{thm:KpomegainQSym} to $P$ and $\bar P$ gives
\begin{align}\label{OmegaKPomega=KPomega}
	\Omega K_{P,\omega}=K_{P,\omega^*}.
\end{align}
This is the unit-weight case of \cite[Proposition~3.10(1)]{AWW},
where $\Omega$ is denoted by $\psi$. Transposing a skew diagram interchanges horizontal
and vertical covers. Thus the complementary labeling
of a Schur-labeled skew-shape poset induces a Schur
labeling of the transposed diagram. Consequently,
\[
\Omega(s_{\lambda/\mu})=s_{\lambda'/\mu'}.
\]
In particular, $\Omega$ restricts
to the usual involution of $\Sym$, interchanging $e_j$ and $h_j$
\cite[Corollary~5.2.22]{GR}. 

There is also a simple geometric interpretation of
$\overline{P^*}$ when $P$ is a Schur-labeled skew-shape
poset. A half-turn of a skew diagram within a rectangle
containing it gives another skew diagram. Indeed, it takes
the two nested order ideals defining the skew diagram to
nested filters, whose complements are again order ideals.
The half-turn reverses the coordinatewise order and preserves
horizontal and vertical adjacency. Complementing the labels
therefore gives a Schur labeling of the rotated diagram,
which realizes $\overline{P^*}$.

\begin{corollary}\label{cor:four-symmetries}
	If $K_{P,\omega}$ is symmetric, then
	\[
	 \Omega K_{P^*,\omega}=\Omega K_{P,\omega^*}
	 =K_{P^*,\omega^*}=K_{P,\omega}.
	\]
	In particular, the four labeled posets have symmetric
	generating functions simultaneously.
\end{corollary}
\begin{proof}
	Symmetry gives $K_{P^*,\omega^*}=K_{P,\omega}$ by reversal of
	variables. The other equalities follow from \eqref{OmegaKPomega=KPomega}
	for $P^*$ and $\bar P$. Since $\Omega$ preserves $\Sym$, the same
	argument applies starting with any of the four posets.
\end{proof}

\section{Fillings and the letter-permutation rule}
\label{sec:Fillingrule}

In a $(P,\omega)$-partition, the endpoints of a cover may
receive the same entry only if the cover is weak. To treat
weak and strict covers on an equal footing, we consider
fillings with letters of two types, each specifying the
type of cover on which a tie is permitted.

We first give a criterion for the existence of such a
filling in terms of the type words of saturated chains
and describe the pointwise least filling whenever one exists.
We then interpret these fillings as a special case of
Grinberg's $\mathcal Z$-enriched $(P,\omega)$-partitions.
Finally, we use the coproduct of $\QSym$ to show that,
if $K_{P,\omega}$ is symmetric, the generating function
of these fillings is unchanged by any permutation of the
letters, provided that each letter retains its type and
weight.

\subsection{Fillings of a labeled poset on type words}\label{sec:letter-permutations}

\begin{definition}\label{def:filling}
Let $(P,\omega)$ be a labeled poset and let ${\mathbf b}=b_1\cdots b_r$
be a type word over $\{\mathrm w,\mathrm s\}$ with $r\ge1$.
A \emph{filling of $P$ on ${\mathbf b}$} is a map $f:P\to[r]$ satisfying
the following conditions for every cover $x\lessdot_P y$:
\begin{enumerate}
\item\label{def:filling-idealcondition}  $f(x)\le f(y)$.
\item\label{def:filling-tiecondition}  If $f(x)=f(y)=i$, then $x\lessdot_{b_i} y$.
\end{enumerate}
We say that $P$ is \emph{fillable on ${\mathbf b}$} if such a filling exists and denote the set of fillings of $P$ on ${\mathbf b}$ by $\mathcal{F}_{\mathbf b}(P,\omega)$.
We call an equality $f(x)=f(y)=i$ on a cover a \emph{tie at $i$}
and refer to condition \ref{def:filling-tiecondition} as the
\emph{tie rule}.
The positions of $\mathbf b$ represent distinct letters, the $i$th
of type $b_i$. The \emph{$i$th fiber} of $f$ is $f^{-1}(i)$, which
may be empty. Its size is the \emph{multiplicity} of the $i$th
letter in $f$. The vector of these multiplicities, including
zeros, is the \emph{content} of $f$.
These fillings are a special case of Grinberg's $\mathcal Z$-enriched
$P$-partitions (see \cref{pre:mixed}).
\end{definition}

Recall that a \emph{subsequence} of a word $b_1\cdots b_\ell$
is a word of the form $b_{i_1}\cdots b_{i_k}$, where
$1\le i_1<\cdots<i_k\le\ell$.
For a fixed nonempty type word ${\mathbf b}=b_1\cdots b_r$ and $v\in P$, put
\[
 d_{\mathbf b}(v):=\max\left\{
 j\in\{0,1,\ldots,r\}
 \;\middle|\;
 \begin{array}{l}
 	\bar b_1\cdots\bar b_j \text{ is a subsequence of the type}\\
 	\text{word of some saturated chain ending at }v
 \end{array}
 \right\}.
 \]
The empty prefix occurs on the one-vertex path at $v$, so
$0\le d_{\mathbf b}(v)\le r$. Extending a path down to a minimal
element preserves every selected subsequence. In particular, $d_{\wtc^r}(v)=\min\{r,\operatorname{jump}_{P,\omega}(v)\}$,
where the \emph{jump} of $v$ is the maximum number of strict covers
on a path from a minimal element to $v$, as in McNamara and
Ward~\cite[Definition~4.1]{MW2014}.

\begin{lemma}\label{lem:fillinglowerbound}
	Let $(P,\omega)$ be a labeled poset and ${\mathbf b}$
	a nonempty type word over $\{\mathrm w,\mathrm s\}$, and let $f$ be a filling of $P$ on ${\mathbf b}$. Then
$f(v)\ge 1+d_{\mathbf b}(v)$ for all $v\in P$.
\end{lemma}
\begin{proof}
	On a path realizing $j=d_{\mathbf b}(v)$, select steps of types
	$\bar b_1,\ldots,\bar b_j$ in order. Entries start at or above $1$
	and never decrease. If the entry before the $i$th selected step
	is at least $i$, the next entry is at least $i+1$, since that step
	forbids a tie at $i$. Induction gives the bound, including $j=0$.
\end{proof}

The induction in \cref{lem:fillinglowerbound} parallels Barritz's
argument with block indices~\cite[proof of Theorem~1]{Barritz}.
We shall use the following chain criterion in \cref{prop:four-words}
to identify the largest fillable filter.
The direct proof below also gives the pointwise least filling.

\begin{lemma}\label{lem:word}
	Let $(P,\omega)$ be a labeled poset and let
	${\mathbf b}=b_1\cdots b_r$ be a type word over
	$\{\mathrm w,\mathrm s\}$ with $r\ge1$.
	The following conditions are equivalent.
	\begin{enumerate}
		\item\label{lem:word-pfillable}
		$P$ is fillable on ${\mathbf b}$.
		\item\label{lem:word-dB(v)<r}
		$d_{\mathbf b}(v)<r$ for every $v\in P$.
		\item\label{lem:word-nochain}
		No saturated chain in $P$ has a type word
		containing $\overline{\mathbf b}$ as a subsequence.
	\end{enumerate}
	When these conditions hold, the unique pointwise least
	filling is given by
	\[
	f(v)=1+d_{\mathbf b}(v)
	=\min_{g\in\mathcal{F}_{\mathbf b}(P,\omega)}g(v)
	\qquad(v\in P).
	\]
\end{lemma}
\begin{proof}
	Conditions \textup{(ii)} and \textup{(iii)} are equivalent by definition,
	and \cref{lem:fillinglowerbound} gives \textup{(i)}$\Rightarrow$\textup{(ii)}.
	Assume \textup{(ii)} and set $f=1+d_{\mathbf b}$. For a cover $x\lessdot_P y$
	put $i=f(x)\le r$. Appending this cover to a path realizing
	$d_{\mathbf b}(x)=i-1$ gives $d_{\mathbf b}(y)\ge i-1$, and even
	$d_{\mathbf b}(y)\ge i$ if the cover has type $\bar b_i$.
	Thus $f$ preserves order and satisfies the tie rule. The same
	lower bound proves that $f$ is pointwise least.
\end{proof}

\begin{lemma}\label{lem:finF(Pb)}
	Let $(P,\omega)$ be a labeled poset and ${\mathbf b}=b_1\cdots b_r$
	a type word over $\{\mathrm w,\mathrm s\}$ with $r\ge1$.
	If $f:P\to[r]$ is a map, then the following statements are equivalent:
	\begin{enumerate}
		\item\label{lem:finF(Pomegamathb-f} $f\in\mathcal{F}_{\mathbf b}(P,\omega)$,
		\item\label{lem:finF(P,b)fbar} $f\in\mathcal{F}_{\overline{\mathbf{b}}}(P,\omega^*)$,
		\item\label{lem:finF(P,b)r+1-f} $r+1-f\in\mathcal{F}_{{\mathbf b}^{\mathrm{rev}}}(P^*,\omega^*)$.
	\end{enumerate}
\end{lemma}
\begin{proof}
	Complementing both labels and letters switches the cover types and
	the permitted ties together. Reversing the order and complementing
	the labels preserves the type on each reversed edge. Replacing $f$
	by $r+1-f$ reverses the inequalities and takes a tie at $i$ to one
	at $r+1-i$, of the same type in $\mathbf b^{\mathrm{rev}}$.
	Both transformations are involutions. For the second one when
	$r=|P|$ and $\mathbf b=\wtc^r$, compare
	McNamara~\cite[proof of Lemma~5.6.1]{McNamara2003}.
\end{proof}

\subsection{\texorpdfstring{$\mathcal Z$-enriched $(P,\omega)$-partitions}{Z-enriched (P, omega)-partitions}}\label{pre:mixed}

As Grinberg~\cite[Example~27]{Grinberg2018} observes, varying
$\mathcal Z$ recovers, up to conventions,
Stanley's $(P,\omega)$-partitions~\cite{Stanley1972},
Stembridge's enriched $(P,\omega)$-partitions~\cite{Stembridge97},
and Petersen's left enriched $(P,\omega)$-partitions
\cite[Definition~3.4.1]{Petersen2006} (see also~\cite{Petersen2007}).

Let $\mathcal Z\subseteq\mathbb P\times\{\mathrm w,\mathrm s\}$.
We equip $\mathcal Z$ with the lexicographic order
\[
(m,b)<_{\mathcal Z}(m',b')
\quad\Longleftrightarrow\quad
m<m'
\quad\text{or}\quad
(m=m',\ b=\mathrm s,\ b'=\mathrm w),
\]
and write $\le_{\mathcal Z}$ for the associated non-strict order.
An element $z=(m,b)$ of $\mathcal Z$ is called
a \emph{letter of type $b$}, or simply a
\emph{$b$-letter}. We write $|z|=m$.

\begin{definition}[{\cite[Definition~25]{Grinberg2018}}]\label{def:z-enriched-P-partition}
	A \emph{$\mathcal Z$-enriched $(P,\omega)$-partition}
	is a map $f:P\to\mathcal Z$ satisfying the following
	conditions for every cover $x\lessdot_P y$:
	\begin{enumerate}
		\item\label{thm:z-enriched-P-partition:fxlefy} $f(x)\le_{\mathcal Z}f(y)$;
		\item\label{thm:z-enriched-P-partition:fx=fy=mw}  if $f(x)=f(y)=(m,b)$ for some
		$m\in\mathbb P$, then $x\lessdot_b y$.
	\end{enumerate}
\end{definition}

Grinberg formulates these conditions for all pairs
$x<_P y$, requiring $\omega(x)<\omega(y)$ or
$\omega(x)>\omega(y)$ according as the common value
of $f(x)$ and $f(y)$ has type $\wtc$ or $\stc$.
It suffices to impose the conditions on covers,
since an order-preserving map that takes the same
value at two comparable elements is constant on
the interval between them.
Indeed, the labels on any path in that interval
then increase for a $\wtc$-letter and decrease for an $\stc$-letter.
Our letters of types $\wtc$ and $\stc$ correspond to Grinberg's
positive and negative letters, respectively.

Let $\mathcal E_{\mathcal Z}(P,\omega)$ denote the set of all $\mathcal Z$-enriched $(P,\omega)$-partitions.
Following Grinberg~\cite[Definition~31]{Grinberg2018},
define the \emph{$\mathcal Z$-enriched $(P,\omega)$-partition generating
function} $\Gamma_{\mathcal Z}(P,\omega)=\Gamma_{\mathcal Z}(P,\omega;\mathbf x)$ by
\[
\Gamma_{\mathcal Z}(P,\omega;\mathbf x)=
\sum_{\sigma\in\mathcal E_{\mathcal Z}(P,\omega)}
\prod_{v\in P}x_{|\sigma(v)|}.
\]

For a nonempty type word $\mathbf b=b_1\cdots b_r$ over
$\{\mathrm w,\mathrm s\}$, set
\[
\mathcal Z_{\mathbf b}
:=\{(i,b_i)\mid i\in[r]\}
\subseteq [r]\times\{\mathrm w,\mathrm s\}.
\]
We write $\Gamma_{\mathbf b}(P,\omega;\mathbf x)$
for $\Gamma_{\mathcal Z_{\mathbf b}}(P,\omega;\mathbf x)$,
or simply $\Gamma_{\mathbf b}(P,\omega)$ when the
variables are understood. We also omit $\omega$ when the labeling is clear.
For $\mathbf b=\wtc^r$ the tie rule gives the ordinary specialization
$\Gamma_{\wtc^r}(P;\mathbf x)=K_P(x_1,\ldots,x_r)$.

The following identities specialize Grinberg's linear extension
and disjoint union formulas~\cite[Proposition~30, Corollary~32
and Proposition~36]{Grinberg2018} to $\mathcal Z_{\mathbf b}$.

\begin{lemma}\label{lemma:filling-enrichedpp}
	Let ${\mathbf b}=b_1\cdots b_r$
	be a type word over $\{\mathrm w,\mathrm s\}$ with $r\ge1$.
	\begin{enumerate}
		\item\label{lemma:item:filling-enrichedpp} For any labeled poset $(P,\omega)$, we have
		\begin{equation}\label{eq:filledgf}
			\begin{aligned}
				\mathcal F_{\mathbf b}(P,\omega)
				&=\mathop{{\dot{\bigcup}}}\limits_{\pi\in\mathcal L(P,\omega)}\mathcal F_{\mathbf b}(\pi,\omega),\\
				\Gamma_{\mathbf b}(P,\omega)
				&=\sum_{\pi\in\mathcal L(P,\omega)}\Gamma_{\mathbf b}(\pi,\omega)
				=\sum_{f\in\mathcal F_{\mathbf b}(P,\omega)}\prod_{v\in P}x_{f(v)}.
			\end{aligned}
		\end{equation}
		\item\label{lemma:item:filling-enrichedpprod} If $(P\sqcup Q,\omega)$ is a labeled poset such that the restrictions of the
		labeling $\omega$ to $P$ and $Q$ standardize to
		$\omega_P$ and $\omega_Q$, respectively, then
		\[
			\Gamma_{\mathbf b}(P\sqcup Q,\omega)
			=
			\Gamma_{\mathbf b}(P,\omega_P)\Gamma_{\mathbf b}(Q,\omega_Q).
		\]
	\end{enumerate}
\end{lemma}
\begin{proof}
	\textup{(i)}
	The map $i\mapsto(i,b_i)$ gives a weight-preserving bijection
    from fillings to $\mathcal Z_{\mathbf b}$-enriched $(P,\omega)$-partitions.
    Given a filling $f$, list the elements of $P$ in weakly increasing
    order of their entries. Within the $i$th fiber, order them by
    increasing labels if $b_i=\wtc$ and by decreasing labels if $b_i=\stc$.
    The tie rule on covers makes this list a linear extension $\pi$.
    By construction, $f$ is a filling of $\pi$, and the order within
    each fiber is forced. Conversely, every filling of a linear
    extension is a filling of $P$, since the labels in each fiber
    are monotone in the prescribed direction. This proves the disjoint union.
    Summing weights gives \eqref{eq:filledgf}.

    \smallskip
    \noindent
    \textup{(ii)}
    The two restrictions of a filling to $P$ and $Q$ can be
    chosen independently, and their weights multiply. Standardizing
    either labeling preserves all cover types.
\end{proof}

For a nonempty type word $\mathbf b$, the linear extension decomposition in
\cref{lemma:filling-enrichedpp}\textup{(i)}
and the chain case of \cref{lem:word} show that $P$ is fillable on $\mathbf b$
if and only if the type word of some linear extension avoids
$\overline{\mathbf b}$ as a subsequence. Thus the equivalence of
\textup{(i)} and \textup{(iii)} in \cref{lem:word} is a reformulation
of Barritz's chain criterion~\cite[Theorem~3]{Barritz}.
Encoding $\wtc$ and $\stc$ by $0$ and $1$, respectively, we recover
his rank $r(v)$ for the word $\overline{\mathbf b}$ as $d_{\mathbf b}(v)$.

\subsection{Evaluation and permutation of letters}\label{sec:letters}
\phantomsection\label{conv:alphabets}
Let $\mathbb A$ be a commutative $\mathbb Q$-algebra.
A finite \emph{ordered alphabet} over $\mathbb A$ is a sequence
\[
\mathcal B=(a_1^{b_1},\ldots,a_r^{b_r}),
\]
where $a_i\in\mathbb A$ and $b_i\in\{\wtc,\stc\}$.
The $i$th letter has \emph{weight} $a_i$ and \emph{type} $b_i$.
We call a $\wtc$-letter \emph{ordinary}. The superscript on a
weight specifies the type. Letters in different positions are distinct
even if they agree in both weight and type. In an ordered sum the
two sets of positions are taken to be disjoint.
We call $\mathbf b=b_1\cdots b_r$ the \emph{type word} of $\mathcal B$.
As in \cref{def:filling}, $f(v)=i$ specifies position $i$ in
$\mathcal B$, corresponding to $(i,b_i)\in\mathcal Z_{\mathbf b}$.
We use $+$ for ordered sum, $a$ for $a^{\wtc}$, and $u\mathcal B$
to multiply every weight by $u$. In $\Gamma_{\mathbf b}(P;\mathbf x)$
the word $\mathbf b$ specifies the types.

For $F\in\QSym$ put $\operatorname{ev}_a F=F(a,0,0,\ldots)$ and set
\[
	\operatorname{ev}_{a,\wtc}=\operatorname{ev}_a,\qquad
	\operatorname{ev}_{a,\stc}=\operatorname{ev}_a\circ\Omega.
\]
For $\mathcal B=(a_1^{b_1},\ldots,a_r^{b_r})$ with $r\ge1$, define
\begin{equation}\label{eq:typed-evaluation}
	F(\mathcal B)=\operatorname{mult}\!\left[
	\left(\bigotimes_{i=1}^r\operatorname{ev}_{a_i,b_i}\right)
	\Delta^{(r-1)}F\right],
\end{equation}
where $\Delta^{(0)}$ is the identity and $\operatorname{mult}$
multiplies the evaluated factors. For the empty alphabet take
the constant term. On ordinary alphabets this is the usual
evaluation by the ordered-sum formula of \cref{subsec:coproduct}.
For $F=K_P$ and $r\ge1$ we obtain
\[
	K_{P,\omega}(\mathcal B)
	=
	\left.\Gamma_{\mathbf b}(P,\omega)
	\right|_{x_i=a_i\ (i\in[r])}
	=
	\sum_{f\in\mathcal F_{\mathbf b}(P,\omega)}
	\prod_{v\in P}a_{f(v)}.
\]
Indeed, by
\eqref{OmegaKPomega=KPomega}, each factor $K_D$ of the iterated
coproduct in \eqref{eq:KP-second-coproduct-new} contributes
$a_i^{|D|}$ if every cover of $D$ has type $b_i$, and zero
otherwise. For $r=1$ the only factor is $K_P$.
Since each difference $D=I_i\setminus I_{i-1}$ is convex, the
chains satisfying these cover conditions correspond bijectively
to fillings on $\mathbf b=b_1\cdots b_r$. The differences are the
fibers, and the inverse map sends $f$ to the ideals $I_i=f^{-1}([i])$.

In particular, cutting between two consecutive blocks gives
\[
 K_P(X+Z)=\sum_{I\in\J(P)} K_I(X)K_{P-I}(Z)
\]
for arbitrary types. Indeed, the vertices filled from $X$ form an
ideal $I$. Any two fillings of the indicated pieces combine uniquely,
since every cover across the cut has strictly increasing entries.
We write $K_P(\mathcal B)$ when $\omega$ is clear.
An empty alphabet, denoted by $\varnothing$, admits just the empty
filling of the empty poset, so $K_P(\varnothing)=1$ for
$P=\varnothing$ and $0$ otherwise.

If $P$ and $Q$ are disjoint and the restrictions of a
labeling $\omega$ of $P\sqcup Q$ to $P$ and $Q$ standardize to
$\omega_P$ and $\omega_Q$, respectively, then \cref{lemma:filling-enrichedpp}\textup{(ii)}
and the empty-alphabet convention give
\[
K_{P\sqcup Q,\omega}(\mathcal B)
=
K_{P,\omega_P}(\mathcal B)K_{Q,\omega_Q}(\mathcal B).
\]
A letter of weight zero can be omitted. Only empty fibers contribute
for $K_P$, and for general $F$ only the empty composition survives
in that factor of \eqref{eq:monomial-coproduct}. On infinite alphabets
of independent variables we work coefficientwise, retaining only the
letters in the given monomial and any fixed finite blocks.

For $P\ne\varnothing$ and $\pi\in\mathcal L(P,\omega)$, the summand
$\Gamma_{\mathbf b}(\pi,\omega)$ in \eqref{eq:filledgf} is the signed
analogue of $F_{|P|,D(\pi)}$ on $\mathcal Z_{\mathbf b}$.
For symmetric $K_{P,\omega}$, the letter-permutation rule
(\cref{prop:letter-permutation-rule}) follows by specializing the
superization formula of Haglund, Haiman, Loehr, Remmel and
Ulyanov~\cite[Corollary~2.4.3]{HHLRU2005} to this finite alphabet.
As Haglund, Haiman and Loehr~\cite[remark after Proposition~4.2]{HHL2005}
observe, the formula holds for any order on the signed alphabet.
We give a direct proof using the coproduct.

For $\pi\in\mathfrak S_r$ write
$\pi(\mathbf b)=b_{\pi(1)}\cdots b_{\pi(r)}$ and
$\pi(\mathbf x)=(x_{\pi(1)},\ldots,x_{\pi(r)})$.

\begin{proposition}
	\label{prop:letter-permutation-rule}
	Let $(P,\omega)$ be a labeled poset and let
	$\mathbf b=b_1\cdots b_r$ be a type word over
	$\{\wtc,\stc\}$ with $r\ge1$.
	If $K_{P,\omega}$ is symmetric, then
	\begin{equation}\label{eq:letter-permutation}
		\Gamma_{\mathbf b}(P,\omega;\mathbf x)
		=
		\Gamma_{\pi(\mathbf b)}(P,\omega;\pi(\mathbf x))
		\qquad(\pi\in\mathfrak S_r).
	\end{equation}
\end{proposition}
\begin{proof}
	By \cref{subsec:coproduct}, the iterated coproduct of $K_{P,\omega}\in\Sym$
	is invariant under permutations of its tensor factors. Permuting
	the maps $\operatorname{ev}_{x_i,b_i}$ in \eqref{eq:typed-evaluation}
	therefore leaves the product unchanged.
\end{proof}

Thus each letter moves with its type and weight. This is an identity
of generating functions, with no prescribed correspondence between
individual fillings. It persists under specialization, even when
some weights coincide or vanish. Permuting positions of
the same type gives symmetry of $\Gamma_{\mathbf b}(P,\omega;\mathbf x)$
separately in the variables of each type.

\section{End layers, canonical chains and closed intervals}\label{sec:canonical-chains}

Let $(P,\omega)$ be a labeled poset with symmetric $K_P$.
In this section we use the letter-permutation rule to
construct two canonical decompositions of $P$ into
saturated chains, one consisting of strict covers and
the other of weak covers. For a Schur-labeled skew-shape
poset, these chains are precisely the columns and rows
of the diagram, respectively.

The key to the construction is an identity obtained
by moving a letter of maximum multiplicity past an
arbitrary ordered alphabet.
This identity allows us to
construct a matching between the layers. We also show
that deleting any of the four end layers preserves
symmetry. Finally, under the additional four-deletion
condition, we determine the structure of the closed
intervals of $P$.

\subsection{Symmetry under deletion of an end layer}\label{sec:end-layer-deletion}

Fix $\tau\in\{\stc,\wtc\}$ and put $\varepsilon=\bar\tau$.
Recall from \cref{sec:finish} that $x<_\tau y$ if and only if some path
from $x$ to $y$ in $P$ contains a $\tau$-cover. Concatenating
paths proves transitivity, and $x<_\tau y$ implies $x<_P y$.
We write
\[
 P_\tau=(P,\le_\tau),\qquad
 L_\tau=L_\tau(P)=\min P_\tau,\qquad
 T_\tau=T_\tau(P)=\max P_\tau.
\]
All deletions carry the restricted labeling.
We regard $P_\tau$ as unlabeled. Its covers need not be covers of $P$. Extending paths gives
\[
 x'\le_P x<_\tau y\le_P y'\quad\Longrightarrow\quad x'<_\tau y'.
\]
It follows that the first $\tau$-layer $L_\tau$ is an ideal of $P$
and the last $\tau$-layer $T_\tau$ is a filter. We call these the
\emph{end layers}. If $A$ is convex in $P$, then
$A_\tau=(P_\tau)|_A$, since the paths between elements of $A$
are the same in $A$ and in $P$.
 
Suppose that $P$ is a Schur-labeled skew-shape poset.
For two comparable boxes $(i,j)<_P(i',j')$, every path
between them has $i'-i$ strict covers and $j'-j$ weak
covers. Hence
\[
(i,j)<_{\stc}(i',j')\quad\Longleftrightarrow\quad i<i',
\qquad
(i,j)<_{\wtc}(i',j')\quad\Longleftrightarrow\quad j<j'.
\]
It follows that $L_{\stc}(P)$ and $T_{\stc}(P)$ consist
of the topmost and bottommost boxes of the nonempty
columns, respectively. Similarly, $L_{\wtc}(P)$ and
$T_{\wtc}(P)$ consist of the leftmost and rightmost
boxes of the nonempty rows, respectively.

\begin{remark}
Recall from \cref{tab:order-duality-label-complementation}
that both order duality and label complementation interchange
weak and strict covers, whereas only order duality reverses
the direction of a path. Consequently,
\[
 (P^*)_\tau=(P_{\bar\tau})^*,\qquad
 (\bar P)_\tau=P_{\bar\tau},\qquad
 (\overline{P^*})_\tau=(P_\tau)^*.
\]
Taking minimal and maximal elements gives
\begin{equation}\label{eq:end-layer-duality}
 \begin{aligned}
 L_\tau(P)&=T_{\bar\tau}(P^*)=L_{\bar\tau}(\bar P)
             =T_\tau(\overline{P^*}),\\
 T_\tau(P)&=L_{\bar\tau}(P^*)=T_{\bar\tau}(\bar P)
             =L_\tau(\overline{P^*}).
 \end{aligned}
\end{equation}
\end{remark}

\begin{example}
For $P=P_{\mathrm{ex}}$ of shape $(5,4,4)/(1)$ in
\cref{fig:skew-diagram-schur-poset}, the Hasse diagrams of
$P_{\stc}$ and $P_{\wtc}$ in \cref{fig:P-tau-posets} give the four end layers
\[
 \begin{aligned}
 L_{\stc}(P)&=\{2,5,8,11,12\},& T_{\stc}(P)&=\{1,3,6,9,12\},\\
 L_{\wtc}(P)&=\{1,2,5\},      & T_{\wtc}(P)&=\{9,10,12\}.
 \end{aligned}
\]
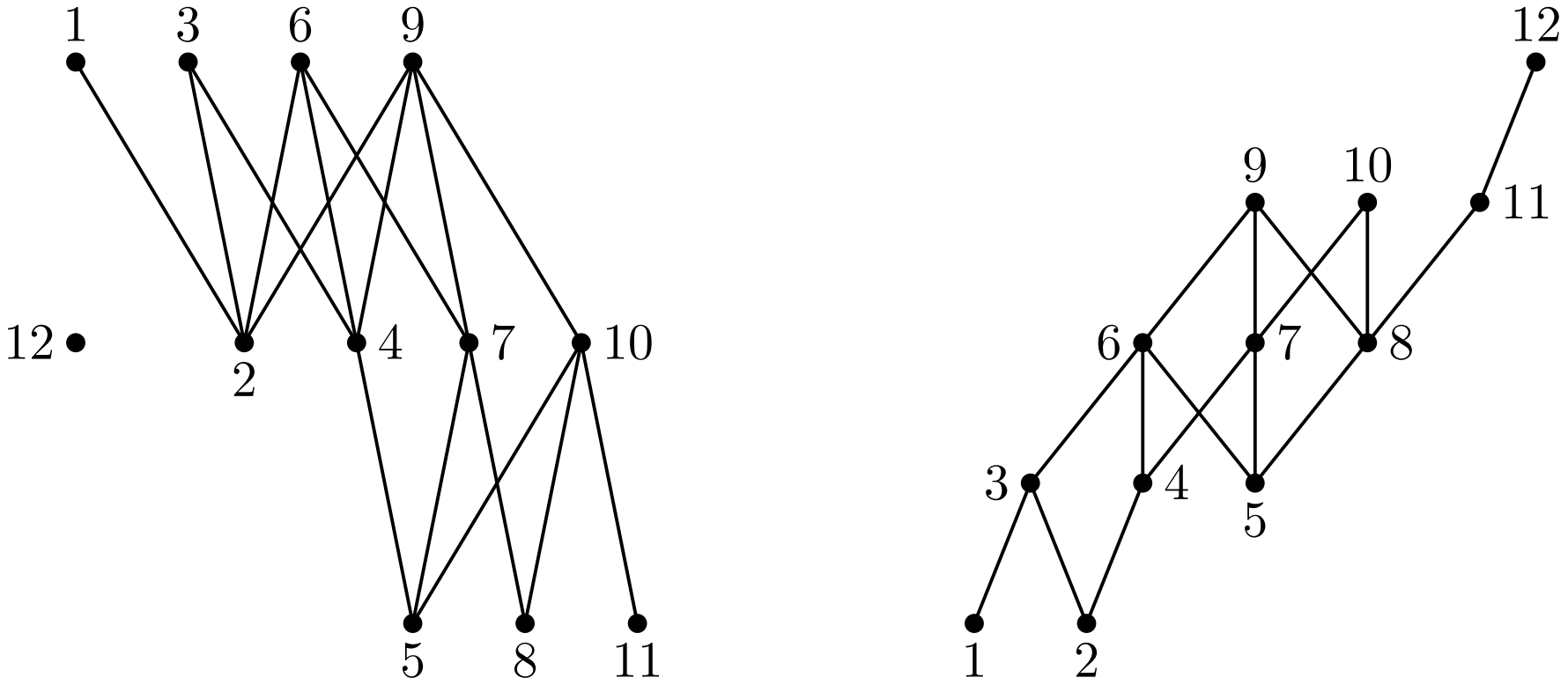
\begin{figure}[H]
			\centering
			\begin{tikzpicture}[
				x=12pt,y=60pt,
				every node/.style={font=\normalsize,inner sep=4.5pt,outer sep=0pt}]
				\foreach \v/\xx/\yy in {
					1/0/2, 3/2/2, 6/4/2, 9/6/2,
					2/3/1, 4/5/1, 7/7/1, 10/9/1,
					5/6/0, 8/8/0, 11/10/0, 12/0/1}{
					\coordinate (s\v) at (\xx,\yy);
				}
				\foreach \a/\b in {
					2/1,2/3,2/6,2/9, 4/3,4/6,4/9, 7/6,7/9, 10/9,
					5/4,5/7,5/10, 8/7,8/10, 11/10}{
					\draw[line width=.72pt] (s\a)--(s\b);
				}
				\foreach \v/\anc in {
					1/south,3/south,6/south,9/south,
					2/north,4/west,7/west,10/west,
					5/north,8/north,11/north,12/east}{
					\fill (s\v) circle (2.05pt);
					\node[anchor=\anc] at (s\v) {$\v$};
				}
			\end{tikzpicture}%
			\hspace{5em}%
			\begin{tikzpicture}[
				x=12pt,y=30pt,
				every node/.style={font=\normalsize,inner sep=4.5pt,outer sep=0pt}]
				\foreach \v/\xx/\yy in {
					1/0/0, 2/2/0, 3/1/1, 4/3/1, 5/5/1,
					6/3/2, 7/5/2, 8/7/2, 9/5/3, 10/7/3, 11/9/3, 12/10/4}{
					\coordinate (w\v) at (\xx,\yy);
				}
				\foreach \a/\b in {
					1/3,2/3,2/4, 3/6,4/6,4/7, 5/6,5/7,5/8,
					6/9,7/9,7/10, 8/9,8/10,8/11, 11/12}{
					\draw[line width=.72pt] (w\a)--(w\b);
				}
				\foreach \v/\anc in {
					1/north,2/north,3/east,4/west,5/north,
					6/east,7/west,8/west,9/south,10/south,11/west,12/south}{
					\fill (w\v) circle (2.05pt);
					\node[anchor=\anc] at (w\v) {$\v$};
				}
			\end{tikzpicture}
			\caption{The Hasse diagrams of $P_{\stc}$ (left)
				and $P_{\wtc}$ (right) for $P=P_{\mathrm{ex}}$.
                Note that $2$ is minimal in $P_{\stc}$ and $5$ is minimal in $P_{\wtc}$.}
			\label{fig:P-tau-posets}
		\end{figure}
\end{example}

Let $f$ be a filling of $P$ on $\mathbf b=b_1\cdots b_k$. Since $f$
is order-preserving, its first fiber is an ideal of $P$ and its last
fiber is a filter. If $b_i=\varepsilon$, the $i$th fiber is an
antichain in $P_\tau$. Indeed, every path joining two elements of this
fiber has constant entry $i$, so the tie rule excludes $\tau$-covers.
Consequently,
\[
 b_1=\varepsilon\ \Longrightarrow\ f^{-1}(1)\subseteq L_\tau,
 \qquad
 b_k=\varepsilon\ \Longrightarrow\ f^{-1}(k)\subseteq T_\tau.
\]

\par\Needspace{12\baselineskip}
We adapt Stanley's maximum-multiplicity argument~\cite[solution to
Exercise~3.166(a)]{StanleyEC1} to both letter types.
For $\tau=\stc$, the first identity in \eqref{eq:end-letter} is the
finite-variable form of the coefficient extraction used by McNamara
and Ward~\cite[proof of Proposition~5.1]{MW2014} to delete the elements
of jump zero.

\begin{lemma}\label{lem:end-layers}
Put $r=|L_\tau|$ and $t=|T_\tau|$.
For $m\ge\max\{1,|P|\}$, let $X=(x_1^{\wtc},\ldots,x_m^{\wtc})$,
where $u,x_1,\ldots,x_m$ are independent indeterminates.
\begin{enumerate}
\item\label{lem:end-layers-degrees}
The degrees in $u$ of $K_P(u^\varepsilon+X)$ and
$K_P(X+u^\varepsilon)$ are $r$ and $t$, respectively, and
\begin{equation}\label{eq:end-letter}
 [u^r]K_P(u^\varepsilon+X)=K_{P-L_\tau}(X),\qquad
 [u^t]K_P(X+u^\varepsilon)=K_{P-T_\tau}(X).
\end{equation}
\item\label{lem:end-layers-symmetry}
Suppose that $K_P$ is symmetric. Then
\[
 r=t,\qquad K_{P-L_\tau}=K_{P-T_\tau}\in\Sym.
\]
Moreover, for any filling $f$ of $P$ on a nonempty type word
$\mathbf b=b_1\cdots b_k$, we have $|f^{-1}(i)|\le r$ whenever
$b_i=\varepsilon$.
\end{enumerate}
\end{lemma}
\begin{proof}
\textup{(i)} Let $\mathcal B$ be any finite ordered alphabet.
As seen above, the first fiber $I$ of a filling on
$u^\varepsilon+\mathcal B$ is an ideal of $P$ contained in $L_\tau$.
Deleting $I$ leaves a filling of $P-I$ on $\mathcal B$.
Conversely, for each such ideal $I$, every filling of $P-I$ on
$\mathcal B$ extends uniquely by assigning $u^\varepsilon$ to $I$.
Indeed, $I$ contains no $\tau$-cover, and entries increase strictly
on covers from $I$ to $P-I$. Grouping fillings by their first fiber gives
\[
 K_P(u^\varepsilon+\mathcal B)
 =\sum_{\substack{I\in\J(P)\\ I\subseteq L_\tau}}
    u^{|I|}K_{P-I}(\mathcal B).
\]
Now take $\mathcal B=X$. Since $L_\tau$ is itself an ideal,
the highest possible power of $u$ is $u^r$, arising only
from $I=L_\tau$. Its coefficient $K_{P-L_\tau}(X)$ is nonzero,
since we may assign distinct letters of $X$ to the remaining
elements in linear extension order. The same argument with
filters contained in $T_\tau$ proves the assertion for
$K_P(X+u^\varepsilon)$.

\smallskip\noindent
\textup{(ii)}
Suppose that $K_P$ is symmetric. By \cref{prop:letter-permutation-rule},
\[
 K_P(u^\varepsilon+X)=K_P(X+u^\varepsilon).
\]
Comparing degrees and leading coefficients in $u$ gives $r=t$
and $K_{P-L_\tau}(X)=K_{P-T_\tau}(X)$. Permuting the letters of $X$
with $u^\varepsilon$ fixed shows that both sides are symmetric.
Since $X$ has only $\wtc$-letters, these are the ordinary
$m$-variable specializations for arbitrarily large $m$. Every
monomial occurs within some such alphabet, giving the asserted
equality and symmetry in infinitely many variables.

Finally, fix $f\in\mathcal F_{\mathbf b}(P,\omega)$ and $i$ with
$b_i=\varepsilon$. Give the letters independent weights $a_1,\ldots,a_k$
and move the $i$th letter to the front. In the new order the first
fiber of every filling lies in $L_\tau$. By the letter-permutation rule,
$\deg_{a_i}\Gamma_{\mathbf b}(P,\omega;a_1,\ldots,a_k)\le r$.
Since $f$ contributes a monomial with exponent $|f^{-1}(i)|$
in $a_i$ and all coefficients are nonnegative, $|f^{-1}(i)|\le r$.
\end{proof}

The first-fiber expansion in the proof and its last-fiber
analogue give \eqref{eq:end-letter} for every finite ordered
alphabet $X$, including mixed and empty alphabets, with $u$
independent. The indicated coefficients may then vanish, but
no higher power of $u$ can occur. Neither coefficient formula
requires symmetry.

Taking $\tau=\stc$ and $\tau=\wtc$ in
\cref{lem:end-layers}\ref{lem:end-layers-symmetry} shows that all
four deletions preserve symmetry under the restricted labeling.
In particular, a counterexample of least cardinality to
\cref{thm:stanley} satisfies the four-deletion condition.

\subsection{Successive layers and the least filling}\label{sec:exchange}

In a skew diagram there is a natural bijection between the boxes
left after deleting the column tops and those left after deleting
the column bottoms. Send each box in the first set to the box
immediately above it. Moving one step to the left gives the
analogous bijection for rows. When $K_P$ is symmetric, we shall
construct a bijection from $P-L_\tau$ to $P-T_\tau$ for each
$\tau$ by matching elements in successive layers.

Fix $\tau\in\{\stc,\wtc\}$ and put $\varepsilon=\bar\tau$. Let $L_1,L_2,\ldots$ be the layers obtained by
successively deleting the first $\tau$-layer of the remaining poset.
Starting again with $P$, define $T_1,T_2,\ldots$ by successively
deleting the last $\tau$-layer. For $v\in L_i\cap T_j$ we call
$i$ and $j$ its \emph{forward} and \emph{reverse layer indices},
respectively. Once all elements have been removed, we take all
subsequent layers to be empty. Thus $L_1=L_\tau$ and $T_1=T_\tau$,
but $T_1$ need not be the last nonempty forward layer. In
\cref{fig:P-tau-posets} with $\tau=\stc$, for example, the last
nonempty forward layer is $L_3=\{3,6,9\}$, whereas
$T_1=\{1,3,6,9,12\}$.

To interpret the forward layers as fibers, let $m\ge\max\{1,|P|\}$
and give each $v\in L_i$ the entry
$f(v)=i$. This is a filling on $\varepsilon^m$, since each
$L_i$ is an ideal of the remaining poset and contains no
$\tau$-cover. Moreover, each $v\in L_i$ with $i>1$ has some
$a\in L_{i-1}$ with $a<_\tau v$. Indeed, $v$ becomes minimal
in the remaining order induced by $P_\tau$ just when $L_{i-1}$
is removed. Every filling $g$ on $\varepsilon^m$ satisfies
$g(a)<g(v)$, so induction gives $g(v)\ge i$. Thus $f$ is the
pointwise least filling, and \cref{lem:word} gives
\[
 L_i=f^{-1}(i)=\{v\in P\mid d_{\varepsilon^m}(v)=i-1\}
 \qquad (i\in[m]).
\]
Since $g^{-1}([k])\subseteq f^{-1}([k])$ for each $k\in[m]$,
$f$ has the lexicographically largest content,
namely $(|L_1|,\ldots,|L_m|)$. For $\tau=\stc$, $f$ is
McNamara's greedy $P$-partition~\cite[\S5.6]{McNamara2003}.
Here $f(v)=1+\operatorname{jump}_{P,\omega}(v)$, so the sizes
of the nonempty $L_i$, in order, form the \emph{jump sequence}
of $(P,\omega)$ in the sense of McNamara and
Ward~\cite[Definition~4.1 and proof of Proposition~4.2]{MW2014}.
For $\tau=\wtc$, \cref{lem:finF(Pb)} identifies the fillings on
$\stc^m$ with those on $\wtc^m$ for $(P,\omega^*)$. Hence $f$ is
the greedy $(P,\omega^*)$-partition and
$f(v)=1+\operatorname{jump}_{P,\omega^*}(v)$.

\par\Needspace{6\baselineskip}
\subsection{A maximum fiber between two alphabets}\label{sec:maximum-fiber}
For $\tau=\stc$, the layer $L_i$ in a Schur-labeled skew diagram
consists of the $i$th box from the top of each column of height at
least $i$. Each box in $L_{i+1}$ is matched by a strict cover to the
box immediately above it in $L_i$. For symmetric $K_P$ we seek such
a matching for each type. By \cref{lem:end-layers}\textup{(ii)}, deleting
the first layer preserves symmetry, so it suffices to treat the
first two $\tau$-layers. Put
\[
 L=L_1,\qquad r=|L|,\qquad R=P-L,\qquad L'=L_2=L_\tau(R).
\]
Here and below the layers and their unions carry the order induced
by $P$ unless a different order is specified. In particular,
$\J(L')$ uses this order, even though $L'$ is an antichain
in $P_\tau$. For any $S\subseteq R$ put
\[
 N_\tau(S)=\{a\in P\mid a<_\tau d\text{ for some }d\in S\}.
\]
By extension of paths, $N_\tau(S)$ is an ideal of $P$.
It may meet $R$. For $S\in\J(R)$ the set $J_S=L\cup S$ is
the largest ideal $J$ of $P$ with $J\cap R=S$. For every such $J$,
\begin{equation*}
 J\setminus T_\tau(J)=N_\tau(S),\qquad
 T_\tau(J_S)=T_\tau(J)\mathbin{{\dot\cup}}(L\setminus J).
\end{equation*}
Indeed, convexity gives $J_\tau=(P_\tau)|_J$. Every relation
$a<_\tau d$ in $J$ ends in $S$, since $L=\min P_\tau$.
Conversely, every $<_\tau$-predecessor of $S$ belongs to $J$
by ideality. This proves the first equality, and applying it also
to $J_S$ gives the second.

McNamara~\cite[proofs of Propositions~5.6.2 and~5.6.3]{McNamara2003}
uses the multiplicities of greedy fillings of ideals to extract
coefficients involving the generating functions of the complementary
filters. Here we extract the coefficient of a single letter of
maximum multiplicity, allowing arbitrary alphabets on either side.

\begin{proposition}\label{prop:maximum-cut}
	Suppose that $K_P$ is symmetric. Then $|N_\tau(S)|\ge |S|$ for
	every $S\in\J(R)$. For ordered alphabets $X,Z$ as in
	\cref{sec:letters}, possibly empty and of either or both types,
	\begin{equation}\label{eq:maximum-cut}
		\sum_{\substack{S\in\J(R)\\ |N_\tau(S)|=|S|}}
		K_{N_\tau(S)}(X)K_{R-S}(Z)
		=K_R(X+Z)
		=\sum_{S\in\J(R)}K_{R|_S}(X)K_{R-S}(Z).
	\end{equation}
\end{proposition}
\begin{proof}
For $P=\varnothing$ both sums are $1$. Otherwise put
$\varepsilon=\bar\tau$ as above. For each $S\in\J(R)$ we have
\[
 r+|S|-|N_\tau(S)|=|T_\tau(J_S)|\le r .
\]
Indeed, this last layer can be a single $\varepsilon$-fiber of
$P$. Use distinct earlier letters on the ideal $N_\tau(S)$
and distinct later letters on $P-J_S$, in linear extension order.
The layer itself contains no $\tau$-cover. Thus the bound follows
from \cref{lem:end-layers}\textup{(ii)}, independently of the given
$X,Z$. This proves $|N_\tau(S)|\ge |S|$.

For finite alphabets, cutting just before $Z$ gives
\[
 K_P(X+u^\varepsilon+Z)
 =\sum_{J\in\J(P)}K_J(X+u^\varepsilon)K_{P-J}(Z).
\]
For $S=J\cap R$, the disjoint union above gives
\[
 |T_\tau(J)|=r
 \quad\Longleftrightarrow\quad
 J=J_S\ \text{ and }\ |N_\tau(S)|=|S|.
\]
In all other cases $|T_\tau(J)|<r$. Apply \eqref{eq:end-letter}
to $J$. In the equality case the coefficient of $u^r$ in its
factor is $K_{N_\tau(S)}(X)$ and $P-J=R-S$. In every other
case it is zero. Thus the coefficient in the displayed sum is
exactly the first sum of \eqref{eq:maximum-cut}.

By \cref{prop:letter-permutation-rule} and \eqref{eq:end-letter},
\[
 [u^r]K_P(X+u^\varepsilon+Z)
 =[u^r]K_P(u^\varepsilon+X+Z)=K_R(X+Z).
\]
Cutting after $X$ in $R$ gives the last sum. The coefficient
formulas include empty alphabets. Arbitrary specializations and
infinite alphabets follow by the alphabet conventions.
\end{proof}

\topic{test:exchange}{Moving past one letter}
Write $N=N_\tau$. For $D\subseteq L'$ we have
\[
 N(D)=\{a\in L\mid a<_\tau d\text{ for some }d\in D\},
\]
since $R_\tau=(P_\tau)|_R$ and $L'=\min R_\tau$.
If $a\in L$, $d\in L'$ and $a<_\tau d$, then $a\lessdot_{P_\tau}d$
by minimality of $d$ in $R_\tau$. We need to determine which
of these pairs are covers in $P$.

For instance, in \cref{fig:P-tau-posets} with $\tau=\stc$,
we have $L'=\{1,4,7,10\}$. Although $5\lessdot_{P_{\stc}}7$,
we have $5\ls4\lw7$ in $P$. Thus $\{7\}$ is not an ideal of $L'$.
The smallest ideal of $L'$ containing $7$ is $\{4,7\}$, and
$N(\{7\})=N(\{4,7\})=\{5,8\}$.

\begin{lemma}\label{lem:second-layer}
For every $D\in\J(L')$, the set $N(D)$ is an ideal of $P$.
If $K_P$ is symmetric, then $|N(D)|=|D|$.
\end{lemma}
\begin{proof}
The ideal assertion follows from the definition of $N$ and
extension of paths. Suppose that $K_P$ is symmetric. In
\eqref{eq:maximum-cut} take $X=x^\varepsilon$ and let $Z$ consist
of at least $|P|$ ordinary letters with independent indeterminates
as weights, all distinct from $x$.

An ideal can carry a single $\varepsilon$-letter precisely when
it lies in the first $\tau$-layer of its ambient poset. Apply
this first to $S$ in $R$ and then to $N(S)$ in $P$. The two
conditions agree, since
\[
 S\subseteq L'=\min R_\tau
 \quad\Longleftrightarrow\quad N(S)\cap R=\varnothing
 \quad\Longleftrightarrow\quad N(S)\subseteq L .
\]
Here $R_\tau=(P_\tau)|_R$ by convexity. Since $L'$ is an ideal
of $R$, the surviving indices on the right are exactly
$D\in\J(L')$. On the left we also require $|N(D)|=|D|$.
Consequently \eqref{eq:maximum-cut} becomes
\begin{equation}\label{eq:second-layer-sum}
		\sum_{\substack{D\in\J(L')\\ |N(D)|=|D|}} x^{|D|}K_{R-D}(Z)
		=\sum_{D\in\J(L')} x^{|D|}K_{R-D}(Z).
	\end{equation}
The left side is a subsum of the right side. Each $K_{R-D}(Z)$
has nonnegative coefficients and is nonzero, since we can use
distinct letters in linear extension order, with the empty filling
when $R=D$. Thus no ideal can be omitted.
\end{proof}

\subsection{From ideals to canonical chains}\label{sec:matching}
If $K_P$ is symmetric and $d$ is maximal in $D\in\J(L')$, then
$N(D)\setminus N(D-d)$ is a singleton by \cref{lem:second-layer}.
We show that its element depends only on $d$ and is covered by
$d$ in $P$.

\begin{theorem}\label{thm:canonical-chains}
Suppose that $K_P$ is symmetric and fix $\tau\in\{\stc,\wtc\}$.
\begin{enumerate}
\item The $\tau$-covers of $P$ from $L_i$ to $L_{i+1}$ form a
matching saturating $L_{i+1}$. For $d\in L_2$, let $\phi(d)$
be its matched predecessor in $L_1$. Then $\phi(D)=N(D)$ for
every $D\in\J(L_2)$.
\item These matchings decompose $P$ into disjoint saturated
chains, called the \emph{canonical $\tau$-chains}, including
singletons. Their first elements form $L_1$ and their last
elements form $T_1$. Each $v\in L_i\cap T_j$ is the $i$th
element of its chain from the beginning and the $j$th from
the end.
\item The $\tau$-covers from $T_{j+1}$ to $T_j$, taken over
all $j$, are precisely the matched covers in \textup{(i)}.
Along every other $\tau$-cover, the forward index increases
by at least two and the reverse index decreases by at least two.
\end{enumerate}
\end{theorem}
\begin{proof}
\textup{(i)} For $d\in L'$ put $D_d=\dn_{L'}d$ and $D_d^-=D_d-d$.
By \cref{lem:second-layer} the difference
$N(D_d)\setminus N(D_d^-)$ consists of a single element $\phi(d)$.
Whenever $d$ is maximal in $D\in\J(L')$,
\[
 N(D)\setminus N(D-d)\ \subseteq\
 N(D_d)\setminus N(D_d^-).
\]
Indeed, a new predecessor must be a predecessor of $d$,
and $D_d^-\subseteq D-d$. Both differences are singletons,
so equality holds. Building $D$ along any linear extension now
gives $N(D)=\phi(D)$, with a distinct new element at each step.
Taking $D=L'$ proves injectivity.

To identify the matching edges, observe that
\[
 N(D_d)=N(D_d^-)\ \cup\
          \bigcup_{a\lessdot_\tau d}\dn_P a .
\]
For a path witnessing membership on the left, the upper endpoint
of any chosen $\tau$-step lies in $R$ and is at most $d$, hence
lies in $D_d$. If it is below $d$, the starting point belongs
to $N(D_d^-)$, and if it is $d$, the starting point lies below
or at an indicated $a$. The reverse inclusion follows by extension
of paths. The nonempty difference therefore requires a cover
$a\lessdot_\tau d$. Every such $a$ lies outside $N(D_d^-)$,
since $a<_\tau w<_P d$ would contradict the cover. Hence $a=\phi(d)$
is the unique such predecessor, and belongs to $L$.

This proves \textup{(i)} for $L_1,L_2$. After $i-1$ first-layer
deletions the remaining filter has symmetric generating function
by \cref{lem:end-layers}, and its first two layers are $L_i,L_{i+1}$.
By the same argument, its $\tau$-covers between these layers form
a matching saturating $L_{i+1}$. By convexity these are precisely
the $\tau$-covers of $P$ from $L_i$ to $L_{i+1}$.

\smallskip\noindent
\textup{(ii)} Every element outside $L_1$ has one matched
predecessor, and every element has at most one matched successor.
The resulting chains start in $L_1$, and the forward index
increases by one at each step.

To locate their last elements, start again with $P$ and delete
successive last layers. Let $A$ be the ideal remaining after any
number of these deletions, including none. Each chain meets $A$
in an initial segment, possibly empty. The first elements of the
nonempty segments form $L_\tau(A)=A\cap L_1$, since every later
element retains its matched predecessor. Similarly, only the last
elements of the segments can belong to $T_\tau(A)$. By repeated
application of \cref{lem:end-layers}, $K_A$ is symmetric and
$|T_\tau(A)|=|L_\tau(A)|$. Thus each deletion removes exactly
the last element of every nonempty segment. In particular, the
original chains end in $T_1$, and the reverse index counts
positions from the end.

\smallskip\noindent
\textup{(iii)} By \textup{(ii)}, each matched cover joins
consecutive reverse layers. For the converse, pass to
$\overline{P^*}$. By \cref{sec:mixed-alphabets} and
\eqref{eq:end-layer-duality}, this poset has symmetric generating
function and forward layers $T_1,T_2,\ldots$, with the directions
of the covers reversed and their types unchanged. By \textup{(i)},
each element of $T_{j+1}$ has exactly one $\tau$-cover in $P$
leading to $T_j$. Its matched successor already gives such a
cover. By definition of the layers, the forward index increases
and the reverse index decreases along every $\tau$-cover. A change
of one in either index characterizes the matched covers, so both
indices change by at least two along every other $\tau$-cover.
\end{proof}

Returning to $P_{\mathrm{ex}}$ with $\tau=\stc$, we have
$N(\{4\})=\{5\}$ and $N(\{4,7\})=\{5,8\}$. Thus $\phi(7)=8$,
the box immediately above $7$ in \cref{fig:skew-diagram-schur-poset}.

\subsection{Chords, turns and closed intervals}

The construction of the canonical chains used only the symmetry
of $K_P$. Throughout this subsection we assume that $K_P$ is
symmetric and that $P$ satisfies the four-deletion condition of \cref{sec:finish}.
Thus, for each $\tau$, both $P-L_\tau$ and $P-T_\tau$ are
isomorphic to Schur-labeled skew-shape posets.

Call a $\tau$-cover \emph{canonical} if it belongs to a canonical
$\tau$-chain. A noncanonical cover is called a \emph{chord}.
Along a chord of type $\tau$, both $\tau$-layer indices change
by at least two. We first show that its lower endpoint is minimal
and its upper endpoint maximal in $P$.

\begin{corollary}\label{cor:extremal-endpoints}
\leavevmode
\begin{enumerate}
\item The common lower endpoint of a monochromatic upward fork
is minimal in $P$, and the common upper endpoint of a
monochromatic downward fork is maximal in $P$. Every turn starts
at a minimal element of $P$ and ends at a maximal element of $P$.
\item If $p\lessdot_\tau q$ is a chord, then $p$ is minimal and
$q$ maximal in $P$. They lie on distinct canonical $\tau$-chains.
At least two steps follow $p$ on its chain and at least two
precede $q$ on its chain.
\item\label{cor:extremal-endpoints-3} Both covers of every two-step path are canonical.
For a prescribed type word of length two, at most one such
path starts at a given element and at most one ends at a
given element.
\end{enumerate}
\end{corollary}
\begin{proof}
\textup{(i)} The four-deletion condition alone forces every convex
copy of a forbidden configuration in \cref{fig:forbidden} to meet
all four end layers.
Indeed, if it missed one of them, it would remain convex with
the same cover types after that layer was deleted, contrary to
\cref{thm:McNamara-local}.

If the copy has a least element, that element belongs to both
$L_{\stc}$ and $L_{\wtc}$, since both are ideals. Their intersection
is $\min P$, as every nonminimal element has a lower cover of one
of the two types. Dually, a greatest element of the copy belongs
to $T_{\stc}\cap T_{\wtc}=\max P$. This proves the assertions
for forks and turns.

\smallskip\noindent
\textup{(ii)} By \cref{thm:canonical-chains}\textup{(iii)}, the
reverse index of $p$ and the forward index of $q$ are both at
least three. This gives the stated bounds on the numbers of
steps. The two endpoints cannot lie on the same canonical
$\tau$-chain, since $p\lessdot_P q$ would make them consecutive
on that chain. The chord and the canonical $\tau$-cover leaving
$p$ form a monochromatic upward fork. Similarly, the chord and
the canonical $\tau$-cover entering $q$ form a monochromatic
downward fork. Now apply \textup{(i)}.

\smallskip\noindent
\textup{(iii)} A chord cannot be extended in either direction
by \textup{(ii)}. Hence both covers of a two-step path are
canonical. For each type, at most one canonical cover leaves
a given element and at most one enters it. This determines
the path step by step from either end.
\end{proof}

Thus every chord belongs to a monochromatic fork in each
direction. Conversely, every monochromatic fork contains a
chord, since at most one of its covers can be canonical.

We call the middle element of a convex turn its \emph{center}.
A center is \emph{shared} if it is the middle element of both a peak and a valley.

\begin{lemma}\label{lem:center-neighbours}
	If $x\lw y\ls z$ is a convex peak, there are covers $d\ls y\lw e$.
	For a convex valley the two types are interchanged. In both cases
	the four covers are canonical and exhaust the covers incident with $y$.
\end{lemma}
\begin{proof}
	Suppose $y\in L_{\stc}$. By \cref{cor:extremal-endpoints}\textup{(iii)}
	the cover $y\ls z$ is canonical, so it puts $z$
	in the second strict layer $L_2$. For $D=\dn_{L_2} z$,
	\cref{lem:second-layer,thm:canonical-chains} give an ideal
	$\phi(D)=N(D)$ of $P$ containing $y$, hence also $x$.
	Thus $x=\phi(w)\ls w$ for some $w\in D$ with $w\le_P z$.
	This is impossible in $[x,z]_P=\{x,y,z\}$, whose only cover
	leaving $x$ is weak. Therefore $y\notin L_{\stc}$ and has a
	canonical strict predecessor.

	Order duality with labels unchanged takes the peak to $z\lw y\ls x$.
	It preserves symmetry by \cref{cor:four-symmetries} and the
	four-deletion condition by \eqref{eq:end-layer-duality} and the
	local criterion, since it permutes the six forbidden configurations.
	The strict predecessor in the dual gives the weak successor in $P$.
	Label complementation interchanges peaks and valleys and likewise
	preserves both hypotheses. Finally, $y$ is neither minimal nor maximal,
	so no chord meets it. Each matching contributes at most one cover
	in each direction.
\end{proof}

To compare the deletion diagrams, we need to know when paths
with type words $\tau\bar\tau$ and $\bar\tau\tau$ can have the
same endpoints. We answer this by describing all closed intervals of $P$.

Recall the definitions of a rectangle and a square from
\cref{subsec:Schurlabeledskewshapeposets}.
Malvenuto~\cite[Lemme~6.9 and Corollaire~6.10]{MalvenutoThesis}
proved that if $\mathcal L(P,\omega)$ is closed under Knuth
equivalence, then any two consecutive covers of different types
lie in a square. McNamara~\cite[Lemma~5.5.2 and Figure~5-8]{McNamara2003}
obtained the same conclusion when none of the six configurations
in \cref{fig:forbidden} occurs as a convex subposet.

\begin{proposition}\label{prop:rectangles}
Every nonempty closed interval of $P$ is either a rectangle or
a convex turn. In particular, if $a\lessdot_\tau v
\lessdot_{\bar\tau}z$ and $[a,z]_P\ne\{a,v,z\}$, then
$[a,z]_P$ is a square. Its two paths from $a$ to $z$ have type
words $\tau\bar\tau$ and $\bar\tau\tau$.
\end{proposition}
\begin{proof}
	Intervals of size at most two are rectangles. In an interval
	$[a,z]_P$ with an interior element, a chord would have to join $a$
	to $z$ by \cref{cor:extremal-endpoints}, which is impossible.
	All covers are therefore canonical, ruling out monochromatic forks.
	A turn in the interval is convex in $P$, so its endpoints must
	again be $a,z$ and the turn fills the interval. Otherwise
	\cref{thm:McNamara-local} gives a Schur-labeled skew diagram.
	Its least and greatest boxes bound a coordinate rectangle containing
	the diagram, and convexity in $\mathbb P^2$ gives the reverse inclusion.
Finally, if $a\lessdot_\tau v\lessdot_{\bar\tau}z$ and the
interval has more than three elements, it is a rectangle.
The given path takes one step in each coordinate. Thus the
rectangle is a square, and the only other path from $a$ to $z$
has type word $\bar\tau\tau$.
\end{proof}

\topic{test:rearrange}{Rearranging a long path}
If a path from $a$ to $z$ has $r$ strict and $s$
weak covers with $r+s\ge3$, then $[a,z]_P$ is a rectangle of
size $(r+1)\times(s+1)$. Every rearrangement of the type word
is therefore realized by a path from $a$ to $z$.

\begin{corollary}\label{cor:no-square}
If $[p,z]_P$ is a turn, then neither $\up_P p$ nor $\dn_P z$
contains a square.
\end{corollary}
\begin{proof}
Suppose that $\up_P p$ contains a square $[a,t]_P$.
Then $[p,t]_P$ contains this square, so by \cref{prop:rectangles}
it is a rectangle with at least two rows and two columns.
Its upper-left $2\times2$ square is an interval $[p,w]_P$.
By \cref{cor:extremal-endpoints}\textup{(iii)}, the path from $p$
to $w$ with the type word of the turn coincides with the path
from $p$ to $z$ in the turn. Hence $w=z$, contradicting
$|[p,z]_P|=3$. The dual argument uses the lower-right $2\times2$ square.
\end{proof}

Every chord loses its lower endpoint on deleting $L_{\stc}$
and its upper endpoint on deleting $T_{\stc}$. For a valley
$p\ls v\lw q$, both $v$ and $q$ lie outside $L_{\stc}$, so
the weak cover survives deletion of $L_{\stc}$. Similarly, for a peak
$p\lw v\ls q$, both $p$ and $v$ lie outside $T_{\stc}$, so the
weak cover survives deletion of $T_{\stc}$.

By the four-deletion condition, $P-L_{\stc}$ and $P-T_{\stc}$
admit Schur-labeled skew-shape realizations. Their generating
functions agree by \cref{lem:end-layers}\textup{(ii)}.
By \cref{thm:canonical-chains}, sending each element of $P-L_{\stc}$
to its immediate predecessor on its canonical strict chain gives a
bijection onto $P-T_{\stc}$. In \cref{sec:bridges} we determine
which weak covers this bijection preserves.

\section{Two deletion diagrams and common tails}\label{sec:bridges}
Deleting the first and last elements of the canonical
strict chains gives two labeled posets on sets of the
same cardinality. The canonical chains provide a natural
bijection between these sets. Under the four-deletion
condition, we may therefore regard the two posets as
skew diagrams on a common index set.

We show that the two diagrams have the same strict
covers and that the weak covers belonging to just one
of them correspond bijectively to the convex turns of
$P$. By comparing the order ideals of the two diagrams,
we deduce that, in the absence of convex turns, $P$
is isomorphic to a Schur-labeled skew-shape poset.
We then study the structure of the two diagrams and
derive a further identity that will be used in
\cref{sec:positions}.

Whenever a labeled poset $D$ is isomorphic to a Schur-labeled
skew-shape poset, we fix a diagram realizing it and write
$s_D=K_D$. This function is independent of the realization.
Every convex subposet $A$ of $D=\lambda/\mu$ is again a
skew diagram with the inherited cover types. Indeed, write
$A=J\setminus I$ for ideals $I\subseteq J$ of $D$. Then
$\mu\cup I$ and $\mu\cup J$ are ideals of $\lambda$, and
$A=(\mu\cup J)/(\mu\cup I)$.

\topic{test:bottoms}{Removing column bottoms}
For a skew diagram $D$ with $\nu$ nonempty columns, let $D^-$
be the diagram obtained by removing the bottom box of each
nonempty column. These boxes form $T_{\stc}(D)$.
Indeed, the column bottoms move weakly upward from left to right,
so a rightward step from a bottom stays at a bottom, whereas every
other box admits a downward step. For an alphabet $Z$ of
$\wtc$-letters with independent weights and a new last
$\wtc$-letter $u$, \cref{lem:end-layers}\ref{lem:end-layers-degrees} gives
\[
\deg_u s_D(Z+u)=\nu,\qquad
[u^\nu]s_D(Z+u)=s_{D^-}(Z),
\]
provided that $Z$ is infinite or has at least $|D|$ letters.
This includes $D=\varnothing$.

Applying the same degree formula to the transpose
$D^{\mathsf t}$ and using $\Omega s_D=s_{D^{\mathsf t}}$,
we obtain
\[
\deg_u (\Omega s_D)(Z+u)
=\#\{\text{nonempty rows of }D\}.
\]

\subsection{Bridges and convex turns}\label{sec:common}
Unless stated otherwise, assume that $K_P$ is symmetric and $P$
satisfies the four-deletion condition. These assumptions persist
under label complementation and passage to $\overline{P^*}$ by
\cref{sec:mixed-alphabets} and \eqref{eq:end-layer-duality}.
The two operations act on skew diagrams by transposition and
a half-turn, respectively. Together they give order duality.
A $\tau$-predecessor or $\tau$-successor means an immediate
predecessor or successor joined by a $\tau$-cover in the poset under consideration.

\hd{A common index set}
By \cref{thm:canonical-chains}, the upper endpoints $y_i$ of
the canonical strict covers $x_i\ls y_i$ run once through $P-L_{\stc}$,
and the lower endpoints $x_i$ once through $P-T_{\stc}$. Identify
$i$ with $y_i$ and extend the second-layer matching to
\[
U=P-L_{\stc},\qquad P_{\mathrm{lo}}=P-T_{\stc},\qquad
\phi:U\longrightarrow P_{\mathrm{lo}},\quad y_i\longmapsto x_i .
\]
On this index set compare the \emph{upper diagram} $U$ (red) and
the \emph{lower diagram} $L=\phi^*P_{\mathrm{lo}}$ (blue).
Before standardization their orders and labels are
\[
\begin{array}{c|cc}
	\text{diagram}&\text{order on indices}&\text{label at }i\\ \hline
	U\ \text{(red)} & y_i\le_P y_j & \omega(y_i)\\
	L\ \text{(blue)}& x_i\le_P x_j & \omega(x_i).
\end{array}
\]
We call ideals in $U$ and $L$ \emph{red} and \emph{blue}, respectively,
and ideals in both \emph{common}. Agreement here means equality
of orders and cover types, allowing different numerical labels.
A canonical strict chain $v_0\ls\cdots\ls v_d$ leaves the
\emph{residual column} $v_1,\ldots,v_d$ of height $d$,
with $\phi(v_j)=v_{j-1}$. A singleton leaves no index.

A weak cover occurring only in $U$ is a \emph{red bridge}.
A weak cover occurring only in $L$ is a \emph{blue bridge}.
A \emph{common cover} has the same ordered endpoints and type in both
diagrams. Let $C$ be the poset generated by these covers, with the red
labeling. They are precisely its covers, since a longer path between
the endpoints of any one of them would also lie in $U$.
Its connected components (in the undirected cover graph) are the
\emph{common components}.

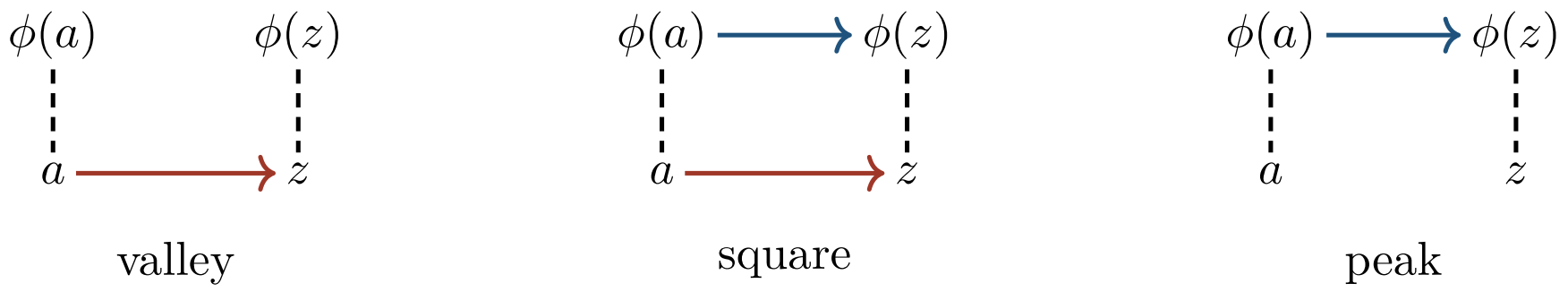
\begin{figure}[!t]
	\centering
	\begin{tikzpicture}[covers,x=1.25cm,y=1.02cm]
		\foreach \d/\name in {0/{valley},3.6/{square},7.2/{peak}}{
			\begin{scope}[shift={(\d,0)}]
				\node (a) at (0,0) {$\phi(a)$};
				\node (z) at (1.45,0) {$\phi(z)$};
				\node (c) at (0,-1) {$a$};
				\node (d) at (1.45,-1) {$z$};
				\draw[strict] (a)--(c) (z)--(d);
				\ifdim\d pt<7pt \draw[weak,redgraph,->] (c)--(d); \fi
				\ifdim\d pt>0pt \draw[weak,bluegraph,->] (a)--(z); \fi
				\node at (.725,-1.65) {\name};
			\end{scope}
		}
	\end{tikzpicture}
	\caption{The vertical edges are canonical strict covers in $P$.
		The lower and upper horizontal edges represent weak covers in
		$U$ and $L$, respectively. The missing horizontal edge in each
		outer panel distinguishes a convex turn from a square.}
	\label{fig:bridges}
\end{figure}

\topic{test:shift}{Reversing the two diagrams}
Passing to $\overline{P^*}$ reverses each canonical strict chain
by \cref{thm:canonical-chains}. The new matching is $\phi^{-1}$.
Identifying the two index sets by $\phi$ therefore interchanges
red and blue and reverses both orders, preserving residual heights.

\Needspace{8\baselineskip}
\begin{proposition}\label{same strict}
Suppose that $K_P$ is symmetric and that $P$ satisfies the
four-deletion condition. Then $U$ and $L$ have the same strict covers.
\end{proposition}
\begin{proof}
The filter $U$ and the ideal $P_{\mathrm{lo}}$ inherit their covers
from $P$. By \cref{cor:extremal-endpoints}, each chord joins a
minimal element of $P$ to a maximal one. Thus neither deletion
retains a chord. On a canonical strict chain
$v_0\ls v_1\ls\cdots\ls v_d$, the shift $v_j\mapsto v_{j-1}$
identifies the consecutive pairs in $v_1,\ldots,v_d$ with those in
$v_0,\ldots,v_{d-1}$. As the chain varies, these pairs exhaust
the strict covers of $U$ and $P_{\mathrm{lo}}$, respectively.
The assertion follows on pulling back the second order along $\phi$.
\end{proof}

\begin{proposition}[The two deletion diagrams]\label{prop:red-blue-skew}
Under the four-deletion condition and the assumption that $K_P$
is symmetric, both $U$ and $L$ are isomorphic to Schur-labeled
skew-shape posets.
\end{proposition}
\begin{proof}
The four-deletion condition applies directly to $U=P-L_{\stc}$
and $P_{\mathrm{lo}}=P-T_{\stc}$. By construction, $\phi$ identifies
$L$ with $P_{\mathrm{lo}}$, including their labels.
\end{proof}

\begin{theorem}[Bridges and convex turns]\label{thm:bridges}
	Suppose that $K_P$ is symmetric and that $P$ satisfies the four-deletion condition.	
	\begin{enumerate}[label=\textup{(\roman*)}]
		\item Bridges correspond bijectively to the convex turns of $P$ as follows. 
		\[
		\begin{array}{lll}
			\text{red bridge} & a\lw z\text{ only in }U
			&\text{valley }\phi(a)\ls a\lw z,\\
			\text{blue bridge} & a\lw z\text{ only in }L
			&\text{peak }\phi(a)\lw\phi(z)\ls z.
		\end{array}
		\] \label{Red and Blue bridges}
		\item Each bridge goes from a minimal element to a maximal element of
		its own diagram. Its endpoints are incomparable in the other diagram. \label{minimal to maximal}	
		\item The source column of each red bridge and the target
		column of each blue bridge have at least two residual boxes. \label{at least two}
	\end{enumerate}
\end{theorem}
\begin{proof}
\textup{(i)} Let $a\lw z$ be a weak cover in $U$. Consider the path
\[
 \phi(a)\ls a\lw z
\]
in $P$ (\cref{fig:bridges}). If it is not a convex turn,
\cref{prop:rectangles} completes it to a square. By
\cref{cor:extremal-endpoints}\textup{(iii)}, the other path
enters $z$ by a canonical strict cover. Its middle element
must therefore be $\phi(z)$. Thus $\phi(a)\lw\phi(z)$ in
$P_{\mathrm{lo}}$, and the cover is common.

If the path is a convex valley, then $\phi(a)$ is minimal and $z$
is maximal in $P$ by \cref{cor:extremal-endpoints}. We have
$\phi(z)\ne a$, since $a\lw z$ is weak, and $\phi(z)\ne\phi(a)$
by injectivity. A comparison $\phi(a)<_P\phi(z)$ would put a
second element strictly between $\phi(a)$ and $z$. The reverse
comparison is excluded by minimality. Thus $a\parallel_L z$, and
$a\lw z$ is a red bridge.

Conversely, for any convex valley $p\ls a\lw z$ we have
$p<_{\stc}a$ and $p<_{\stc}z$, so $a,z\in U$. The first cover
is canonical by \cref{cor:extremal-endpoints}\textup{(iii)}, whence
$p=\phi(a)$. This proves the red correspondence in both directions.
The \hyperref[test:shift]{reversal} interchanges the diagrams and
takes valleys to peaks, giving the blue correspondence and
incomparability in the other diagram.

\smallskip\noindent
\textup{(ii)} Let $a\lw z$ be a red bridge. We have seen that
$z$ is maximal in $P$, hence in $U$. A cover entering $a$ in $U$
cannot be a red bridge, since $a<_P z$. It would therefore be
common by \cref{same strict} and the definition of a bridge.
This would give a predecessor of $\phi(a)$ in $P_{\mathrm{lo}}$,
contrary to the minimality of $\phi(a)$ in $P$. Thus $a$ is
minimal in $U$. Reversal gives the assertion in $L$.

\smallskip\noindent
\textup{(iii)} By \cref{lem:center-neighbours}, the valley center
$a$ has a canonical strict successor $a'$. Both $a$ and $a'$ lie
in $U$, so their residual column has at least two boxes.
Reversal gives the height bound at a blue target.
\end{proof}

In particular, no path of length at least two in the poset order
of either diagram uses a bridge. For $v\in U$, let $V(v)$ be its
residual column and let $d(v)=|V(v)|$. By \cref{same strict}, the
residual columns are the same in $U,L$ and $C$.

\Needspace{5\baselineskip}

\subsection{The full tail and reconstruction without turns}\label{sec:reconstruct}
The next identity requires only symmetry. Even without the
four-deletion condition, \cref{thm:canonical-chains} defines $U,L$
and $\phi$. Take $\tau=\stc$ in \cref{prop:maximum-cut}, so that
the first layer is $L_{\stc}$ and its complement is $U$.
In this application $N_{\stc}(S)$ is still computed in $P$.
The symbols $L,R$ of \cref{prop:maximum-cut} correspond to
$L_{\stc}(P),U$, respectively. We continue to write $L$ for the
blue diagram.
For $S\in\J(U)$ put
\[
J_S=L_{\stc}\cup S,\qquad M_S=J_S\setminus\phi(S).
\]
The ideal $J_S$ of $P$ meets every canonical strict chain in a
nonempty initial segment. Shifting the elements of $S$ back one
step gives every element of these segments except the last on
each chain. Thus $M_S$ consists of the last elements, one per
chain, including every singleton chain.
Set
\[
W_S(X)=
\begin{cases}
	K_{L|_S}(X),& S\in\J(L)\text{ and }M_S\text{ contains no strict cover of }P,\\
	0,&\text{otherwise}.
\end{cases}
\]
We call $S$ \emph{valid} if it passes both tests in the definition of $W_S$
and \emph{invalid} otherwise. Write $\mathcal V$ for the family of
valid red ideals. The red prefix is $U|_S$ and the red tail
is $U-S$. For valid $S$ the blue prefix is $L|_S$. An invalid $S$
is counted once even if it fails both tests.

\begin{lemma}[Valid ideals]\label{lem:valid-ideals}
	Assume $K_P$ is symmetric. For every $S\in\J(U)$,
	\begin{equation}\label{eq:valid-cut-test}
		S\in\mathcal V
		\quad\Longleftrightarrow\quad
		|N_{\stc}(S)|=|S|
		\quad\Longleftrightarrow\quad
		N_{\stc}(S)=\phi(S).
	\end{equation}
\end{lemma}

\begin{proof}
For every $d\in S$, we have $\phi(d)\ls d$. Hence
$\phi(S)\subseteq N_{\stc}(S)$, and the last two conditions are
equivalent by injectivity of $\phi$. Recall from
\cref{sec:maximum-fiber} that
\[
 J_S\setminus T_{\stc}(J_S)=N_{\stc}(S).
\]
If $S$ is valid, then $\phi(S)$ is an ideal of $P_{\mathrm{lo}}$
and hence of $P$. Thus $M_S$ is a filter of $J_S$. A path in
$J_S$ starting in $M_S$ stays in $M_S$ and contains no strict
cover. It follows that $M_S\subseteq T_{\stc}(J_S)$, so
$N_{\stc}(S)\subseteq\phi(S)$.

Conversely, if $N_{\stc}(S)=\phi(S)$, then $\phi(S)$ is an
ideal of $P$ and hence of $P_{\mathrm{lo}}$. Thus $S$ is a blue
ideal. Moreover, $M_S=T_{\stc}(J_S)$ contains no strict cover,
so $S$ is valid.
\end{proof}

\begin{lemma}[Alphabets on either side of a maximum fiber]\label{lem:valid-prefix}
Assume that $K_P$ is symmetric. For disjoint ordered alphabets
$X,Z$ and $0\le k\le |U|$,
	\begin{equation}\label{eq:prefix-identity}
		\sum_{S\in\J_k(U)}
		\bigl(W_S(X)-K_{U|_S}(X)\bigr)K_{U-S}(Z)=0 .
	\end{equation}
\end{lemma}
\begin{proof}
By \cref{lem:valid-ideals}, the first sum in \eqref{eq:maximum-cut}
for $\tau=\stc$ runs over the valid red ideals $S$, and
$N_{\stc}(S)=\phi(S)$ for each of them. Since $\phi$ identifies
$L|_S$ with the induced labeled poset on $\phi(S)$,
the first factor in that sum equals $W_S(X)$. Extending by zero
to all red ideals and subtracting the last sum in
\eqref{eq:maximum-cut} gives
\[
 \sum_{S\in\J(U)}\bigl(W_S(X)-K_{U|_S}(X)\bigr)K_{U-S}(Z)=0.
\]
Replace $X$ by $tX$ and take the coefficient of $t^k$. Both
prefix terms scale by $t^{|S|}$, proving \eqref{eq:prefix-identity}.
\end{proof}

Restore the four-deletion condition. Each blue prefix of a valid
ideal and each red tail is a skew diagram. Keeping the entire
tail in \cref{eq:maximum-cut} gives, for any ordered alphabets $X,Y$,
\begin{equation}\label{eq:typed-full-tail}
	\sum_{I\in\mathcal V}s_{L|_I}(X)\,s_{U-I}(Y)=s_U(X+Y).
\end{equation}

\begin{lemma}[The chord test]\label{lem:chord-test}\label{test:chord}
Suppose that $K_P$ is symmetric and that $P$ satisfies the
four-deletion condition. A common ideal $S$ is valid if and only
if it meets the source column of every strict chord whose target
column it contains in full.
\end{lemma}
\begin{proof}
On a canonical strict chain $v_0\ls\cdots\ls v_d$, write
$S\cap\{v_1,\ldots,v_d\}=\{v_1,\ldots,v_{{h}}\}$ with $0\le {h}\le d$.
The only element of this chain in $M_S$ is $v_{{h}}$. Thus no
canonical strict cover can have both endpoints in $M_S$.

By \cref{cor:extremal-endpoints}, a strict chord $x_i\ls y_j$
joins the first element of one canonical strict chain to the last
element of another. Here $i$ is the first index of its residual
source column and $j$ is the last index of its residual target
column. Hence $x_i\in M_S$ precisely when $i\notin S$, and
$y_j\in M_S$ precisely when $j\in S$. Since $S$ is already
a blue ideal, validity is equivalent to
\[
 j\in S\ \Longrightarrow\ i\in S
 \qquad\text{for every strict chord }x_i\ls y_j.
\]
This is the required condition.
\end{proof}

We use the same implication as a test on any red ideal, whether
or not it is a blue ideal. In particular, a strict chord
$x_i\ls y_j$ makes $\dn_U y_j$ invalid. Indeed, if $i$ belonged
to this ideal, then $x_i<_P y_i<_P y_j$, since the two columns
are distinct. This contradicts the cover $x_i\ls y_j$. Thus the
ideal fails the chord test if it is blue, and otherwise it already
fails the first condition for validity.

\topic{test:sign}{Invalid ideals}
Put $\Delta_S=W_S-K_{U|_S}$, with the blue term zero for an
invalid red ideal. Every invalid ideal contains an entire column
of height at least two. Indeed, failure of blue ideality requires
a blue cover entering from outside, necessarily a blue bridge.
Its target is the bottom of a column of height at least two by
\cref{thm:bridges}. Failure of a chord test has the same consequence.

\begin{theorem}[Skew diagram realization in the absence of convex turns]\label{thm:reconstruction}
	Suppose that $K_P$ is symmetric and that $P$ satisfies the four-deletion condition.
If $P$ contains no convex turn, then $P$ is isomorphic to a
Schur-labeled skew-shape poset.
\end{theorem}

\begin{proof}
By \cref{thm:bridges}, neither diagram has a bridge. Thus their
weak covers coincide, as do their strict covers by \cref{same strict}.
Consequently $U$ and $L$ have the same order and cover types.
In particular, every $S\in\J(U)$ is a blue ideal. Since an ideal
is convex, its covers are inherited in both diagrams, and hence
\[
 K_{L|_S}(X)=K_{U|_S}(X)\qquad(S\in\J(U)).
\]
In \eqref{eq:prefix-identity} the terms indexed by valid ideals
therefore vanish. For each $0\le k\le |U|$ we obtain
\[
 \sum_{S\in\J_k(U)\setminus\mathcal V}
 K_{U|_S}(X)K_{U-S}(Z)=0.
\]
Give $X$ and $Z$ each at least $|P|$ ordinary letters of weight
one. Each factor is positive, since we can assign distinct
letters in linear extension order. This includes the empty
poset. Hence every red ideal is valid.

A strict chord would give an invalid principal ideal by the
argument following \cref{lem:chord-test}. Thus $P$ has no strict
chord. Label complementation preserves the hypotheses and
interchanges the two types of canonical chains, so the same
argument excludes weak chords. Now every cover is canonical.
By \cref{thm:canonical-chains}, there is no monochromatic fork.
Together with the absence of convex turns, this excludes all six
configurations in \cref{thm:McNamara-local}, as required.
\end{proof}

\subsection{Cutting the bridges and counting turns}\label{sec:cut-bridges}

\begin{proposition}[Common components and balance]\label{prop:bridge-components}
	Assume symmetry and the four-deletion condition.
	\begin{enumerate}
		\item Each common component is a skew diagram. Each bridge
		runs from the sole box in the top row of one common component
		to the sole box in the bottom row of another. Contracting
		each common component to a vertex gives, in each diagram,
		a disjoint union of directed paths and isolated vertices.\label{common component}
		\item The number of red bridges equals the number of blue
		bridges. Equivalently, there are equally many convex peaks
		and convex valleys.\label{red equals blue}
	\end{enumerate}
\end{proposition}

\begin{proof}
\textup{(i)} Fix a connected component of either deletion diagram,
using \cref{prop:red-blue-skew}. Write $[u_i,v_i]$ for the rows of
its $i$th column, numbering rows from top to bottom. Both $u_i$
and $v_i$ are weakly decreasing from left to right. A bridge in
row $r$ joins $a=(r,j)$ to $z=(r,j+1)$. By \cref{thm:bridges},
$a$ is minimal and $z$ maximal in this diagram. In particular,
\[
 u_j=r=v_{j+1}.
\]
The two columns overlap only in row $r${, so the bridge is the
only edge of the cover graph across the seam between them.}

Cutting at this seam leaves two connected pieces, since all
other overlaps between consecutive columns persist. Each piece
is convex, being the restriction to an interval of columns.
By monotonicity of the column endpoints, row $r$ is the top row
of the left piece and the bottom row of the right piece. The box
$a$ has no left neighbor and $z$ has no right neighbor. Since
each row is an interval, $a$ and $z$ are the sole boxes in these
respective rows.

Cutting all the bridges in this way leaves exactly the common
covers by \cref{same strict}. The pieces are connected convex
skew diagrams, ordered from left to right, with one bridge from
each piece to the next. The two realizations of each common
component agree up to translation, since the direction and type
of each cover determine the coordinate difference along that
edge. This proves \textup{(i)}.

\smallskip\noindent
\textup{(ii)} By \cref{lem:end-layers}\textup{(ii)},
$s_U=s_{P_{\mathrm{lo}}}=s_L$. The
\hyperref[test:bottoms]{row count} gives equal numbers of
nonempty rows in $U$ and $L$. The number of weak covers in a
skew diagram is the number of boxes minus the number of nonempty
rows. Subtracting the number of common weak covers from each
count gives equal numbers of red and blue bridges. The last
assertion follows from \cref{thm:bridges}.
\end{proof}

\topic{test:target}{Principal ideals at bridge targets}
A target $z$ of either color is alone in the bottom row of its
common component, at the foot of its leftmost column. Hence
$\dn_C z=V(z)$. Since no saturated chain of length at least two in $U$
uses a bridge,
\[
\dn_U z=
\begin{cases}
	V(z)\cup\{a\},&\text{if a red bridge }a\to z\text{ enters }z,\\
	V(z),&\text{otherwise}.
\end{cases}
\]
The extra box $a$ lies in a different common component.
The same formula holds in $L$ with blue in place of red.
If both colors enter $z$, their sources are distinct since
the cover would otherwise be common.

\subsection{The identity for a single exhausted column}\label{sec:onefull}
A red ideal \emph{exhausts} a column if it contains it in full.
Let $\nu$ count the nonempty columns of $U$. Removing all their
bottoms gives a common ideal $R=U^-=L^-$.
Indeed, the strict covers coincide and every bridge ends at a
column bottom. From here through \cref{sec:positions}, $R$ denotes this
smaller ideal. As before, equality refers to orders and cover types.
We use the red labeling on $R$.

\begin{lemma}[Exactly one exhausted column]\label{lem:one-full}
	Assume symmetry and the four-deletion condition, with $\nu\ge1$.
	For every $0\le k\le|U|$ and disjoint ordered alphabets $X,Z$,
	\begin{equation}\label{eq:one-full}
		\sum_{\substack{I\in\J_k(U)\\ |I\setminus R|=1}}
		\Delta_I(X)\,s_{R-I}(Z)=0,\qquad
		R-I=R-(I\cap R).
	\end{equation}
	Here $\Delta_I\in\Sym_k$ for every $I\in\J_k(U)$, including
	invalid ideals. A nonzero difference requires a bridge or a strict
	chord with target in $I$.
\end{lemma}

\begin{proof}
Take $X,Z$ to be infinite alphabets of ordinary letters with
independent weights. The red prefix and, for valid $I$, the blue
prefix are skew diagrams by convexity. Thus $\Delta_I\in\Sym_k$,
including the case $W_I=0$.

Suppose that $I$ contains no target of a bridge or of a strict
chord. A blue cover entering $I$ from outside would have to be a
blue bridge, since $I$ is a red ideal. Hence $I$ is a blue ideal
as well. It passes every chord test and is therefore valid.
No bridge occurs in either prefix, so the prefixes have the same
covers and cover types. This proves $\Delta_I=0$ whenever $I$
contains no such target.

Put $q(I)=|I\setminus R|$. This counts the columns exhausted
by $I$. All other columns retain their bottoms in $U-I$, so
$(U-I)^-=R-(I\cap R)$. For a new last ordinary letter $u$,
the \hyperref[test:bottoms]{column-bottom rule} gives
\[
 \deg_u s_{U-I}(Z+u)=\nu-q(I),\qquad
 [u^{\nu-q(I)}]s_{U-I}(Z+u)=s_{R-I}(Z).
\]
Substitute $Z+u$ for $Z$ in \eqref{eq:prefix-identity} and take
$[u^{\nu-1}]$. If $q(I)=0$, then $\Delta_I=0$, since every
bridge target and every strict chord target is a column bottom
by \cref{thm:bridges,cor:extremal-endpoints}. If $q(I)\ge2$,
the degree in $u$ is too small. For $q(I)=1$ the coefficient is
the leading coefficient displayed above. This proves
\eqref{eq:one-full} in $\Sym(X)\otimes\Sym(Z)$.

When $\nu=1$, an ideal with $q(I)=1$ must be $U$ itself.
Here $M_U=T_{\stc}(P)$, so $U$ is valid. The empty tail
contributes $1$, while $\Delta_U=s_L-s_U=0$ by
\cref{lem:end-layers}\textup{(ii)}. For $k<|U|$ the sum is empty.
Finally, applying \eqref{eq:typed-evaluation} to the two tensor
factors gives the result for arbitrary ordered alphabets.
\end{proof}

For $k\ge1$, the ideals in \eqref{eq:one-full} are indexed by pairs
\begin{equation}\label{eq:one-pair}
	I=J\cup\{p\},\qquad
	J\in\J_{k-1}(R),\quad p\in U\setminus R,\quad
	(\dn_U p)\setminus\{p\}\subseteq J .
\end{equation}
Indeed $R$ is a red ideal, so the last condition is the sole test
for adjoining $p$ to $J$. The tail depends only on $J=I\cap R$.
For fixed $J$ we count each admissible column bottom $p$ separately,
even when the resulting summands agree.

\Needspace{9\baselineskip}

\section{Paths at chords and the extreme centers}\label{sec:positions}

We now assume that the hypotheses of \cref{thm:exclude-turns} hold
and that there is a convex turn. We retain these assumptions through
the proof in \cref{sec:zero}. In particular, $K_P$ is symmetric and
$P$ satisfies the four-deletion condition.

Throughout this section, $Z$ denotes an infinite alphabet of ordinary
letters with independent weights. Recall that $R=U^-=L^-$, while
$d(v)$ counts the boxes in $V(v)$ before we remove the bottom box of
each column. We use \emph{globally} to refer to the order on $P$.
By \cref{cor:extremal-endpoints}\ref{cor:extremal-endpoints-3}, a turn is determined
by its type and either of its endpoints. Let $N>0$ be the number of
peaks, or equivalently the number of valleys, by
\cref{prop:bridge-components}.

We will need two facts for the comparison on four letters. The first
restricts the entries that may appear at the endpoints of a chord.
The second gives us a valley from whose center no path of increasing
labels can reach another center.

\subsection{One box short of a maximum}\label{sec:short}
Let $\Er$ and $\Eb$ be the sets of boxes with a weak predecessor in
the red and blue diagrams, respectively. Set
\[
 \Gr=\Er\setminus\Eb,\qquad \Gb=\Eb\setminus\Er .
\]
We say that the upper endpoint of a turn is \emph{shared} if it is
the upper endpoint of both a peak and a valley, and \emph{exclusive}
otherwise. We use the same terminology for lower endpoints.
Whether two turns share a center is a separate issue.

In either diagram, each box has at most one weak predecessor and
at most one weak successor. Thus, if the target of a red bridge
belongs to $\Eb$, the blue weak cover entering this box must also
be a bridge. It follows that $\Gr$ and $\Gb$ consist of the exclusive
upper endpoints of valleys and peaks, respectively. Similarly, a
lower endpoint $\phi(a)$ is shared precisely when $a$ is the source
of a bridge in each diagram. Let $h_+$ and $h_-$ denote the numbers
of shared upper and lower endpoints, respectively. In particular,
\begin{equation}\label{eq:exclusive-global}
 |\Gr|=|\Gb|=N-h_+ .
\end{equation}

The leftmost boxes of the rows of the blue diagram form an ideal
$W=U\setminus\Eb$. To see this, transpose the description of the
first strict layer in terms of column tops. Put $T=\Eb$ and
$m=|W|$. A blue ideal is fillable on a single $\stc$-letter if and
only if it is contained in $W$. Hence $W$ is the unique such ideal
of size $m$. We claim that it is valid. Indeed, take $k=m$ and
$X=z^{\stc}$ in \eqref{eq:prefix-identity}. Since the two diagrams
have the same number of rows, the row beginnings in red give a
nonzero contribution. On the blue side only $W$ can contribute,
proving the claim. In particular, $T$ is a red filter.

For $t\in\max_L W$ write $S_t=W\setminus\{t\}$. These sets are precisely
the blue ideals of size $m-1$ fillable on a single $\stc$-letter.
In testing membership in $\mathcal V$, we include the possibility
that $S_t$ fails to be a red ideal. For $S_t\in\mathcal V$ put
\[
 B_t=\{p\in\min_U(U-S_t)\mid S_t\cup\{p\}\notin\mathcal V\}.
\]

\begin{lemma}\label{lem:one-box}
With $t$ ranging over $\max_L W$, we have
\begin{equation}\label{eq:adjacent-tail}
 \#\{t\mid S_t\notin\mathcal V\}\,s_T(Z)
 =
 \sum_{t:\,S_t\in\mathcal V}\ \sum_{p\in B_t}
 s_{(T-\{p\})\cup\{t\}}(Z),
\end{equation}
where each tail carries the red order.
\end{lemma}
\begin{proof}
We apply \eqref{eq:typed-full-tail} to $z^{\stc}+x^{\wtc}+Z$,
cutting first just after $x^{\wtc}$ and then just before it.
In the two resulting expansions of $s_U(z^{\stc}+x^{\wtc}+Z)$ we
compare the coefficients $[z^{m-1}x]$, where $z,x$ are independent
indeterminates. In either expansion the $z$-fiber in the blue prefix
must be one of the sets $S_t$, each of which admits a unique
constant filling. This holds also when $m=1$.

Suppose first that $x^{\wtc}$ belongs to the blue prefix. Its
unique box $p$ lies outside $S_t$, and $S_t\cup\{p\}$ must
belong to $\mathcal V$. Conversely, every such $p$ gives exactly
one prefix filling, since $S_t$ is a blue ideal. If $S_t$ is not
a red ideal, some red cover enters it from outside. The source
of this cover must be
$t$, since $W$ is a red ideal. If $S_t$ is a red ideal but fails
a \hyperref[test:chord]{chord
test}, the missing source index must again be $t$, since $W$ is
valid. In either case, every enlargement of $S_t$ still contains
the target. Hence the only possible choice is $p=t$, leaving
the tail $T$.

Suppose now that $x^{\wtc}$ belongs to the red tail. Then $S_t$
itself must belong to $\mathcal V$, and $p$ may be any element of
$\min_U(U-S_t)$. For $S_t\in\mathcal V$, every choice in the first
expansion also occurs in the second, with the same tail
$U-(S_t\cup\{p\})$. Cancelling these terms leaves precisely the
choices $p\in B_t$ in the second expansion, giving
\eqref{eq:adjacent-tail}. We count distinct pairs $(t,p)$ separately,
even when their tails are isomorphic.
\end{proof}

\begin{proposition}\label{prop:exclusive}
We have $h_+=h_-$. No turn has two shared endpoints.
For each $p\in\Gr$, $d(p)=1$, $p$ forms a singleton common
component, and $\phi(p)$ is globally minimal.
\end{proposition}
\begin{proof}
\hd{Comparing columns}
Fix $p\in B_t$. Since $S_t\cup\{t\}=W$ is valid, we have $p\in T$.
Adjoining $p$ gives a red ideal. Since $S_t$ is valid, any new
violation must have target $p$. If the enlarged set is not a blue
ideal, it omits the source of a blue bridge entering $p$, since
all common predecessors are present. If it fails a chord test,
it omits the source index of a strict chord ending at $p$.
In either case the missing index is minimal in blue (in the chord
case its image under $\phi$ is globally minimal). It therefore
belongs to $W$ and must be $t$. In particular, $t$ is the top box
of its column. By \cref{thm:bridges}, a blue bridge entering $p$
makes $p$ the upper endpoint of a peak. Thus in both cases $p$
is maximal in $P$ by \cref{cor:extremal-endpoints}. As $p$ is
minimal in $U-S_t$, it is isolated in $T$.

Suppose first that $d(t)>1$. The strict successor of $t$ lies in
$T$ by the maximality of $t$ in $W$ in the blue order. It cannot
be $p$, since $p$ is minimal in $U-S_t$. Thus removing $p$ and
adjoining $t$ leaves one fewer column than in $T$.

If $d(t)=1$, the missing index cannot be the source index of a
strict chord. It must therefore be the source of a blue bridge to $p$,
which determines $p$ uniquely. Such a $t$ cannot be the
source of a red bridge by \cref{thm:bridges}, and the uniqueness
of its blue weak successor precludes a common weak successor.
All red predecessors of $t$ belong to $S_t$ since $W$ is a red
ideal. Thus $t$ is isolated in the new tail, which consequently
has generating function $s_T$. Distinct pairs of this kind give
distinct blue bridges. The corresponding peaks have exclusive
lower endpoints, since a shared lower endpoint would give a red
bridge with the same source index.

\hd{Counting endpoints}
We claim that every red bridge $a\to p$ has $a\in\max_L W$.
Indeed, $\phi(a)$ is minimal in $P$, so $a$ is minimal in blue.
Its strict successor in the residual column exists and corresponds
under $\phi$ to the center $a$ in $P$. By \cref{lem:center-neighbours},
this center has a weak predecessor, which belongs to the ideal
$P_{\mathrm{lo}}$. Thus the strict successor belongs to $\Eb$.
Since no blue weak cover ends in $W$, the claim follows.
If $p\in\Gr$, then $p\in W$ and $S_a$ omits its red predecessor $a$.
Distinct red bridges have distinct sources, since a box has at most
one weak successor in red.

Adjoin a new last ordinary letter and compare coefficients of its
weight in degree equal to the number of columns of $T$. By the
\hyperref[test:bottoms]{column-bottom rule}, the only terms on the
right attaining this degree are those with $d(t)=1$, each with
the same nonzero leading coefficient as $s_T$. We thus obtain
from \eqref{eq:adjacent-tail}
\[
 N-h_+\ \le\ \#\{t\mid S_t\notin\mathcal V\}
 =\#\{(t,p)\mid S_t\in\mathcal V,\ p\in B_t,\ d(t)=1\}\ \le\ N-h_- .
\]
Reversing the order and complementing the labels interchanges $h_+$
and $h_-$. Thus $h_+=h_-$ and equality holds throughout.
For $p\in\Gr$, write $a_p\to p$ for the red bridge ending there.
The distinct sources $a_p$ already account for $N-h_+$ indices with
$S_{a_p}\notin\mathcal V$. Equality in the first inequality gives
\[
 \{t\in\max_L W\mid S_t\notin\mathcal V\}=\{a_p\mid p\in\Gr\}.
\]
The terms with $d(t)=1$ now account for the entire left-hand side
of \eqref{eq:adjacent-tail}. Since all other summands are nonzero
and have nonnegative coefficients, no pair with $d(t)>1$ can
occur. Equality in the second inequality shows that our injection
from the remaining pairs to peaks with an exclusive lower endpoint
is a bijection. Thus the source of the blue bridge corresponding
to each such peak is in a singleton column.

Applying the \hyperref[test:shift]{reversal} gives $d(p)=1$ for
$p\in\Gr$. Such a $p$ is the only box in the bottom row of its common
component and has no vertical neighbor. Hence the component is a
singleton. In the blue diagram, $d(p)=1$ rules out a strict predecessor
and $p\notin\Eb$ rules out a weak predecessor. Thus $\phi(p)$ is
minimal in $P_{\mathrm{lo}}$. Since the latter is an ideal of $P$,
$\phi(p)$ is globally minimal.

\hd{A turn cannot share both endpoints}
Suppose that both endpoints of a valley $\phi(a)\ls a\lw p$ are
shared. Then there is a blue bridge $a\to q$. Since $p\notin\Gr$
and the red bridge leaving $a$ is unique, $a$ is not among the
sources in the displayed set above. Thus $S_a$ is valid.
Every box strictly above $q$ in its column belongs to $W$. Indeed,
this is the leftmost column of its common component, and a blue
bridge enters the column only at the bottom. None of these boxes
is $a$, which belongs to a different common component. Any red
bridge entering $q$ has a source in $W$ distinct from $a$. By
the \hyperref[test:target]{principal ideal description}, we can
therefore adjoin $q$ to $S_a$ to obtain a red ideal. The resulting
set omits the blue predecessor $a$. Thus $q\in B_a$ with $d(a)\ge2$,
a contradiction. Complementing the labels rules out a peak with
two shared endpoints.
\end{proof}

\subsection{Virtual alphabets and connected prefixes}\label{sec:virtual-rule}

To eliminate the contributions of disconnected prefixes in all
positive degrees, we will use the following observation. We take
the Hall inner product on $\Sym$, for which the Schur functions
are orthonormal~\cite[Ch.~I, \S4]{Macdonald1995}.

\begin{lemma}\label{lem:virtual-alphabet}
For $F\in\Sym$ and an indeterminate $z$,
\begin{equation}\label{eq:virtual}
 F(z^{\stc}+(-z)^{\wtc}+Z)=F(Z).
\end{equation}
Adjoining these two letters separately gives mutually inverse
substitutions on $\Sym(Z)[z]$ fixing $z$. If $F\in\Sym_k$ with
$k\ge1$ and $\delta$ is independent of $z$, then
\begin{equation}\label{eq:virtual-linear}
 [\delta]F(z^{\stc}+(-z+\delta)^{\wtc})
 =(-z)^{k-1}\langle p_k,F\rangle .
\end{equation}
\end{lemma}
\begin{proof}
Put $A=z^{\stc}+w^{\wtc}$. A row of $j\ge1$ boxes can use the
first letter at most once, and then only in the first box. Hence
\[
 h_j(A)=w^j+zw^{j-1}=(z+w)w^{j-1}.
\]
Evaluation on $\Sym$ is multiplicative by
\eqref{eq:typed-evaluation}, since $\Delta$ and $\Omega|_{\Sym}$ are algebra maps. The
$h_j$ generate $\Sym$, so on setting $w=-z$, evaluation on $A$
returns the constant term. Applying this evaluation to the first
tensor factor of $\Delta F$ gives \eqref{eq:virtual}. By symmetry
of the iterated coproduct, we may take the two letters in either
order. Hence the two substitutions are mutually inverse.

For $w=-z+\delta$ and $\lambda\vdash k$, the same row calculation gives
\[
 h_\lambda(A)=\delta^{\ell(\lambda)}(-z+\delta)^{k-\ell(\lambda)}.
\]
The only basis element with a linear term is $h_k$. We claim that
its coefficient in $F$ is $\langle p_k,F\rangle$. Indeed, cutting
a tableau of shape $\nu$ between two alphabets gives
$\Delta s_\nu=\sum_{\mu\subseteq\nu}s_\mu\otimes s_{\nu/\mu}$.
The two Littlewood--Richardson expansions in
\cref{sec:preliminariesi} then show that the coproduct is adjoint
to multiplication in the Schur basis. Since $p_k$ is primitive,
it is orthogonal to every product of two homogeneous functions
of positive degree. Finally, $\langle p_k,h_k\rangle=1$, since
evaluation in one variable annihilates all other Schur functions
of degree $k$ and sends $p_k$ and $h_k$ to the same monomial.
This proves \eqref{eq:virtual-linear}.
\end{proof}

For example, in degree three the coefficient we obtain is
$z^2\langle p_3,F\rangle$. In any degree, \eqref{eq:virtual} with empty $Z$ shows that each nonempty
connected component of a skew diagram contributes a factor divisible
by $\delta$ under the perturbed evaluation. Hence the linear term
vanishes for a disconnected diagram. It also vanishes for a diagram
containing a square, since such a diagram admits no filling on
$\stc\wtc$ by \cref{lem:word}. A column of $k$ boxes contributes
$z^{k-1}$ to the linear term, since its evaluation is
$z^k+(-z+\delta)z^{k-1}$.

\subsection{Two small principal ideals}\label{sec:small}
We now turn to the contributions of $\Gr$ and $\Gb$ in
\eqref{eq:one-full}. To cancel these contributions we need more
than equality of cardinalities, since we must also compare the
tails. We shall see that the deletions in $R$ arising from the
two kinds of principal ideals give the same skew Schur function.

Let $\Gzero$ be the set of boxes outside $\Er\cup\Eb$ that are
targets of strict chords. Recall that $a_p\to p$ denotes the
red bridge at $p\in\Gr$. For a column bottom $p$ with $d(p)\ge2$,
let $q_p$ denote the box immediately above it, so that $q_p=\phi(p)$.
If $p\in\Gb\cup\Gzero$, no weak cover enters $p$ in red. Thus no
box in its column has a left neighbor, since the left ends of
the rows move weakly to the left as we go down. It follows that
\begin{equation}\label{eq:bad-column}
 \dn_U p=V(p)\quad\text{is invalid for }p\in\Gb\cup\Gzero .
\end{equation}
Indeed, for $p\in\Gb$ the column omits the source of the blue
bridge. For $p\in\Gzero$, choose a strict chord $x_i\ls p$. Its
source $x_i=\phi(i)$ belongs to $L_{\stc}(P)$, while its source
index $i=y_i$ belongs to $U$. By
\cref{cor:extremal-endpoints}\textup{(ii)}, the chord joins distinct
canonical strict chains, so $i\notin V(p)$. Hence $V(p)$ fails
the \hyperref[test:chord]{chord test}. In both cases the column
has height at least two.

\begin{lemma}\label{lem:red-two}
If $p\in\Gr$, then $d(a_p)=2$, and $a_p$ is isolated in $R$.
\end{lemma}
\begin{proof}
Take $k=2$ in \eqref{eq:one-full}, with $X$ a second infinite
alphabet of ordinary letters with independent weights. Let $p$ be
the unique column bottom in $I$. If $\Delta_I\ne0$, then $p$ is
the target of a bridge or a strict chord. For $d(p)=1$, the
height bounds give $p\in\Gr$. In this case $I=\{a_p,p\}$, which
is valid. Indeed, $a_p$ is minimal in blue, as is $p$, and no
strict chord ends in a singleton column. The red prefix is a row,
so $\Delta_I=h_1^2-h_2=e_2$.

For $d(p)=2$, the full column is the only possibility. It is a
red ideal only if $p$ has no weak predecessor in red. The difference
is nonzero precisely for $p\in\Gb\cup\Gzero$, in which case it
equals $-e_2$ by \eqref{eq:bad-column}. Cancelling $e_2(X)$ gives
\begin{equation}\label{eq:short-tails}
 \sum_{p\in\Gr}s_{R-a_p}
  =\sum_{\substack{p\in\Gb\cup\Gzero\\d(p)=2}} s_{R-q_p}.
\end{equation}
For each term on the right, $q_p$ is isolated in $R$. Indeed,
its only possible neighbor would be to its right. Such a neighbor
in $R$ would have a box below it, giving $p$ a right neighbor in
$U$ and contradicting maximality in $P$. Thus each tail on the
right has one fewer column than $R$. If $d(a_p)>2$, the tail
$R-a_p$ would retain every column of $R$. By the
\hyperref[test:bottoms]{column-bottom rule}, the degree in a single
ordinary letter would then be higher on the left than on the
right, since all coefficients are nonnegative. We conclude that
$d(a_p)=2$. Since $a_p$ is minimal in red and both its successors
are column bottoms, it is isolated in $R$.
\end{proof}

\begin{lemma}\label{lem:blue-two}
If $p\in\Gb$, then $d(p)=2$ and $q_p$ is isolated in $R$.
\end{lemma}
\begin{proof}
Suppose that $\Gb\ne\varnothing$, so that $R$ has $\rho\ge1$ nonempty
rows. Take $X$ and $Z$ in \eqref{eq:one-full} to be infinite
alphabets of ordinary letters with mutually independent weights.
We may then read the identity in ${\Sym_k(X)\otimes\Sym(Z)}$.
For $3\le k\le |U|$ we apply $\mathcal D_k\otimes\mathcal T_\rho$
to this identity, where the {linear maps
$\mathcal D_k\colon\Sym_k(X)\to\mathbb Q[z]$ and
$\mathcal T_\rho\colon\Sym(Z)\to\Sym(Z)$} are given by
\begin{equation}\label{eq:derivative}
 F\longmapsto [\delta]F(z^{\stc}+(-z+\delta)^{\wtc}),\qquad
 G\longmapsto [v^{\rho-1}](\Omega G)(Z+v).
\end{equation}
Here $v$ is an ordinary letter adjoined at the end of the alphabet.
By \eqref{eq:virtual-linear} and the discussion following
\cref{lem:virtual-alphabet}, the first {map} vanishes on
disconnected prefixes and on prefixes containing a square. It
takes the value $z^{k-1}$ on a column of size $k$. To understand
the second {map}, apply the \hyperref[test:bottoms]{column-bottom rule}
after transposition. The result is zero if the tail has lost
at least two rows of $R$, and is a nonzero series with nonnegative
coefficients if it has lost exactly one row.

The rows of $R$ are the maximal chains of weak covers in $R$,
including singletons. These chains agree as sets of indices in the
two diagrams, since $R$ is a common ideal with the same covers
and cover types in both. For $J\in\J(R)$ the intersection of $J$
with each row is an initial segment. Hence the rows lost in
$R-J$ are exactly those contained in $J$. We can count them in
either diagram, even when the full rows of $U$ and $L$ differ.

\hd{Surviving summands}
For $I=J\cup\{p\}$ as in \eqref{eq:one-pair}, we say that the
summand indexed by $I$ \emph{survives} if
\[
 \mathcal D_k(\Delta_I)\,\mathcal T_\rho(s_{R-J})\ne0.
\]
We need only consider $I$ for which $\Delta_I\ne0$. By
\cref{lem:one-full}, such an $I$ contains the target of a bridge or
a strict chord. Its unique column bottom $p$ must be this target,
so $p$ is maximal in $P$. If $d(p)=1$, then $p\in\Gr$.
In the red prefix, $\{a_p,p\}$ is a connected component, since
including the strict successor of $a_p$ would exhaust a second
column by \cref{lem:red-two}. In the blue prefix, when present,
$p$ is isolated. Indeed, it has no common neighbor, and any blue
bridge leaving it would end at a second column bottom. Since
$k\ge3$, each of these prefixes is disconnected.

Suppose now that $d(p)\ge2$. In this case $p$ is maximal in blue
as well. A common successor would contradict maximality in red,
and a blue bridge cannot start at a box with a strict predecessor.
In either diagram, $q_p$ is the last box of its row in $R$.
Indeed, a right neighbor in $R$ would have a box below it, giving
$p$ a right neighbor. Since $q_p\in J$, we lose the entire row of
$q_p$. If $p$ has a weak predecessor $b$ in red, then $b\in I$
since the latter is a red ideal. As $p$ is the only column bottom
in $I$, we have $b\in J$. The red row ends at $p$, so $b$ is the
last box of a second row in $R$. The loss of these two rows
forces the tail factor, and hence the entire summand, to vanish.

The same argument applies in blue whenever $I$ is valid.
In particular, for $p\in\Gb$ the principal ideal $V(p)$ is
invalid by \eqref{eq:bad-column}. If a larger red ideal $I$ in
\eqref{eq:one-pair} is valid, it must contain the blue weak
predecessor of $p$. That predecessor belongs to $J$, so the
tail again loses two rows. Thus for $p\in\Gb$ only an invalid
ideal, with its red contribution alone, can survive.

A weak predecessor only in red would imply
$p\in\Gr$, a case already excluded. If $p$ has no weak predecessor
in either diagram, the two prefixes agree whenever the ideal is
valid, since they agree on $J$ and have the same strict cover
entering $p$. In this case only a chord can make the ideal
invalid. Thus in all remaining cases the red principal ideal is
the invalid column $V(p)$ by \eqref{eq:bad-column}. If $d(p)=2$,
the isolation of $q_p$ in the proof of \eqref{eq:short-tails}
makes this column a separate component. Since $k\ge3$, the
prefix is then disconnected.

\hd{Passing to the principal ideal}
Suppose that some summand survives for some $k\ge3$, and choose
the least such $k$. For each surviving summand, $p\in\Gb\cup\Gzero$,
$d(p)\ge3$ and the deletion of $J$ removes exactly one row. The
row of $q_p$ in $R$ is a singleton, since no box of $V(p)$ has a
left neighbor and $q_p$ ends its row. Replacing $I$ by $V(p)$
replaces $J$ by $V(p)\setminus\{p\}\subseteq J$. This deletion
still removes the row of $q_p$ and cannot remove any other row.
Since $V(p)=\dn_U p$ contains just one column bottom, the pair
$(V(p)\setminus\{p\},p)$ occurs in \eqref{eq:one-pair} for
$k'=d(p)\ge3$. The ideal $V(p)$ is invalid, so its prefix
difference contributes $-z^{d(p)-1}$ under $\mathcal D_{d(p)}$.
The tail factor is nonzero since exactly one row is lost.
Thus this summand survives in degree $d(p)$. Minimality and
inclusion give
\[
 k\le d(p)=|V(p)|\le |I|=k.
\]
It follows that $I=V(p)$. Thus every surviving summand in this
degree is $-z^{k-1}$ times a nonzero series with nonnegative
coefficients, contradicting \eqref{eq:one-full}. Consequently
no summand survives in any degree $k\ge3$.

Finally, suppose that the column of some $p\in\Gb$ has height at
least three. Then $q_p=\phi(p)$ is a peak center. Its weak
successor in $P$, whose existence follows from
\cref{lem:center-neighbours}, belongs to the filter $U$.
Every box strictly above $q_p$ in this column also has a right
neighbor, since the right ends of the rows move weakly to the
left as we go down the diagram. For each box strictly above $q_p$,
the box immediately below it has a right neighbor as well, even
when that lower box is $q_p$ itself. The two right neighbors are
vertically adjacent, so the upper one remains in $R$ after we
remove the column bottoms. Since $q_p$ is alone in its row of
$R$, deleting $V(p)\setminus\{p\}$ from $R$ removes just the
row of $q_p$. The summand for the invalid column $V(p)$ would
therefore survive in degree $d(p)$, a contradiction. This proves
the assertion about the height, and isolation follows as above.
\end{proof}

\begin{corollary}\label{prop:chain-lengths}
The source column of every red bridge and the target column of
every blue bridge have height two. Each exclusive valley top forms
a singleton common component, as does the source of the blue bridge
at each exclusive peak bottom. At a shared top the two bridges
enter the same two-box column, and at a shared bottom they leave
the same two-box column.
\end{corollary}
\begin{proof}
For a red bridge $a\to p$ with $p\in\Gr$, \cref{lem:red-two}
gives $d(a)=2$. If $p$ is shared, the valley bottom $\phi(a)$ is
exclusive by \cref{prop:exclusive}. Under \hyperref[test:shift]{reversal}
it becomes an exclusive peak top, so \cref{lem:blue-two} again
gives $d(a)=2$. Reversal gives the blue target assertion.
The singleton assertions follow from \cref{prop:exclusive} and
reversal, and the remaining claims follow from the description
of shared endpoints.
\end{proof}

\begin{corollary}[Principal ideals at exclusive tops]\label{lem:exclusive-two-ideals}
\leavevmode
\begin{enumerate}
 \item If $p\in\Gr$, then $\dn_U p=\{a_p,p\}$ avoids $\Eb$
 and $a_p$ is isolated in $R$.
 \item If $p\in\Gb$, then $\dn_U p=\{q_p,p\}$ avoids $\Er$
 and $q_p$ is isolated in $R$.
\end{enumerate}
\end{corollary}
\begin{proof}
The descriptions of the ideals follow from
\cref{lem:red-two,lem:blue-two} and the
\hyperref[test:target]{principal ideal formula}. In either case
the first box is isolated in $R$, a common ideal. Hence it has
no weak predecessor in either diagram, giving the asserted
avoidance properties.
\end{proof}

\subsection{Two-step paths at the ends of chords}\label{sec:paths}
We now use the identity for a single exhausted column to locate the
targets of strict chords. This will allow us to dispense with the
chord tests when we return to the full tail to find the extreme
centers.

For a red ideal $I$, let $\eta(I)$ be the indicator that $I$ passes
all \hyperref[test:chord]{chord tests}. A red ideal avoiding $\Eb$
is a blue ideal as well, since the strict covers are common and
there are no blue weak predecessors to check. If $I$ meets $\Eb$,
then it is either invalid or contains a blue weak cover. The
red prefix is fillable on a single $\stc$-letter precisely when
$I$ avoids $\Er$. Thus
\begin{equation}\label{eq:single-strict}
 \theta(I):=\Delta_I(1^{\stc})=
 \eta(I)\ind_{\{I\cap\Eb=\varnothing\}}-\ind_{\{I\cap\Er=\varnothing\}} .
\end{equation}

\begin{proposition}\label{prop:short-paths}
We have $\Gzero=\varnothing$, and the target of every strict chord
belongs to $\Eb$. For each chord from $u$ to $v$ there exist
two-step paths with the type words indicated below. All the covers
on these paths are canonical. The paths of mixed type need not be
convex.
\[
\begin{array}{c|cc}
 \text{chord type}&\text{starting at }u&\text{ending at }v\\\hline
 \stc&\mathrm{ss},\ \sw&\mathrm{ss},\ \ws\\
 \wtc&\mathrm{ww},\ \ws&\mathrm{ww},\ \sw
\end{array}
\]
\end{proposition}
\begin{proof}
Set $X=1^{\stc}$ in \eqref{eq:one-full}, a single letter of weight
one. Write $I=J\cup\{p\}$ as above. If $J$ has a weak cover, both
prefix terms vanish. Otherwise
\[
 \theta(I)=
 \begin{cases}
  1 & p\in\Gr,\\
 -1 & p\in\Gb,\\
 -1 & p\in\Gzero\text{ and }I\text{ fails a chord test},\\
  0 & \text{otherwise}.
 \end{cases}
\]
Indeed, if a box of $J$ belonged to $\Er\cup\Eb$, the weak
cover entering it would lie in $R$, an ideal in both diagrams.
This cover would be common, and its lower endpoint would belong
to $J$ by ideality, contrary to our assumption. Thus only the
added box $p$ can belong to either set of weak targets, and only
a chord ending at $p$ can cause a chord test to fail. No strict
chord ends in $\Gr$, since its target column has height at least
two. The displayed values now follow from \eqref{eq:single-strict}.

Choose any bijection between $\Gr$ and $\Gb$, as we may by
\eqref{eq:exclusive-global}. For corresponding boxes $p,p'$ the
principal red ideals are $\{a_p,p\}$ and $\{q_{p'},p'\}$.
In each case, to adjoin the column bottom we need only have
the corresponding first box in $J$. Both first boxes are isolated
in $R$ by \cref{lem:exclusive-two-ideals}. Interchanging them in
$J$, or doing nothing if they coincide, preserves the ideal
condition, the size of $J$ and the absence of weak covers. Since
the boxes are isolated, this bijection also preserves the generating
function of the tail. The two contributions therefore cancel in
each degree.

All remaining summands have nonpositive coefficients. If
$p\in\Gzero$, the ideal $V(p)$ itself contributes a negative term
by \eqref{eq:bad-column} in degree $k=d(p)$. Here the tail has a
nonzero generating function with nonnegative coefficients even
when it is empty. It follows that $\Gzero$ is empty.

If a strict chord ended outside $\Eb$, its target would now belong
to $\Gr=\Er\setminus\Eb$, a possibility already excluded. Hence
every strict chord ends in $\Eb$. A blue weak cover entering $v$
gives a weak cover entering $\phi(v)$ in $P$, followed by
$\phi(v)\ls v$. The \hyperref[test:shift]{reversal} gives the
path at the other end. The paths with two covers of the same type
exist by \cref{cor:extremal-endpoints}, and complementing the
labels gives the second row of the table.
\end{proof}

\subsection{The full tail and the extreme centers}\label{sec:centers}
We are now ready to return to the full tail in \eqref{eq:typed-full-tail}.
For each red connected component $D$ put
\[
 A_D(E)=\sum_{\substack{I\in\J(D)\\I\cap E=\varnothing}}
         z^{|I|}s_{D-I}(Z).
\]
\begin{lemma}\label{lem:component-tail}
For each connected component $D$ of $U$,
\begin{equation}\label{eq:pairing-single}
 A_D(\Eb)=A_D(\Er).
\end{equation}
\end{lemma}
\begin{proof}
By \cref{prop:short-paths}, a red ideal avoiding $\Eb$ contains
no strict chord target and thus passes every chord test. Taking $X=z^{\stc}$
in \eqref{eq:typed-full-tail} gives
\[
 \prod_D A_D(\Eb)=\prod_D A_D(\Er)=\prod_D s_D(z^{\stc}+Z).
\]
For the second product, observe that the possible first fibers
in each $D$ are precisely the red ideals avoiding $\Er$. Thus
$A_D(\Er)=s_D(z^{\stc}+Z)$. To see why the first product is valid
even when a blue bridge joins two red components, note that the
only restriction imposed by such a bridge is to exclude its
target. We may therefore choose the red ideals independently in
the different components.

Substitute $(-z)^{\wtc}+Z$ for $Z$. By \eqref{eq:virtual}, the
right-hand side becomes $\prod_D s_D(Z)\ne0$. Since degrees in
$z$ add over the integral domain $\Sym(Z)$, every factor on the
left is constant in $z$. Its value at zero is $s_D(Z)$. Applying
the inverse substitution to each factor gives
\eqref{eq:pairing-single}.
\end{proof}

\begin{proposition}\label{prop:extreme}
The center with the smallest label is a peak center, and the
center with the largest label is a valley center. These conclusions
hold even if a peak and a valley share the center in question.
\end{proposition}
\begin{proof}
Let $a$ be the center with the smallest label. We need only consider
the case in which it is a valley center. By \cref{prop:exclusive},
at least one endpoint of this valley is exclusive. Passing to
$P^*$ if necessary, we may assume that the upper endpoint is
exclusive. This operation preserves all labels and reverses the
order while interchanging the cover types. In particular, it
takes peaks to peaks and valleys to valleys. It also preserves
our hypotheses by \cref{cor:four-symmetries}, \eqref{eq:end-layer-duality}
and the local criterion. If we have passed to the dual, we now
use the two diagrams of the dual poset.

Let $a\to p$ be the corresponding red bridge, where $p\in\Gr$,
and let $D_0$ be the common component containing $a$. Suppose
that no blue bridge enters $D_0$. Any red bridge entering it
would have an exclusive target, so $D_0$ would be a singleton
by \cref{prop:exclusive}. This is impossible since $d(a)\ge2$.
Exactly one red bridge leaves $D_0$, and its target $p$ is maximal
and alone in its common component. Hence $D=D_0\cup\{p\}$ is a red
component with $D\cap\Gb=\varnothing$. Every ideal counted in
$A_D(\Er)$ is also counted in $A_D(\Eb)$, while $\{a,p\}$ occurs
only in the latter sum by \cref{lem:exclusive-two-ideals}\textup{(i)}.
Since all coefficients are nonnegative, this contradicts
\eqref{eq:pairing-single}.

Hence a blue bridge enters $D_0$, say at $v$. Its column has
height at least two, so the peak center $\phi(v)$ is also a box
of $D_0$, immediately above $v$ in red. The sole box $a$ of the
top row has the largest label in $D_0$ by the
\hyperref[subsec:Schurlabeledskewshapeposets]{corner property}.
Minimality of the label of $a$ among centers forces $\phi(v)=a$.
Label complementation proves the assertion about the largest label.
\end{proof}

\section{The two middle exchanges}\label{sec:exchanges}

We continue to assume symmetry, the four-deletion condition and
the existence of a convex turn. Recall from \cref{lem:center-neighbours}
that each center has a predecessor and a successor of each cover
type. A center cannot receive the first letter, since this would
force ties on both incoming covers in the poset order. Similarly,
it cannot receive the last letter. Thus on an alphabet of four
letters each center must receive one of the two middle letters.
We will compare the two possible orders of these letters, keeping
the outer letters fixed.

For $\tau\in\{\wtc,\stc\}$ put
\[
 \mathcal B_{\tau,\ws}=(a^\tau,x^{\wtc},y^{\stc},b^{\bar\tau}),
 \qquad
 \mathcal B_{\tau,\sw}=(a^\tau,y^{\stc},x^{\wtc},b^{\bar\tau}).
\]
We take the four weights to be independent indeterminates. For
each fixed $\tau$, we will use the equality of the generating
functions for the two orders. Their common value may depend on $\tau$.

\subsection{A filter on which the exchanges are nontrivial}

It may happen that $P$ admits no filling on four letters. We
therefore begin by identifying the part of $P$ on which the
comparison is nontrivial. Let
\[
 I_0=\{u\in P:\text{some path starting at }u
          \text{ has at least two steps of each type}\},
 \qquad Q=P-I_0 .
\]
Recall that we read a path in the poset from its lower to its
upper endpoint. By extending such a path downward, we see that
$I_0$ is an ideal.

\begin{proposition}\label{prop:four-words}
For each type word
\[
 \mathbf b\in\{\mathrm{wwss},\mathrm{wsws},\mathrm{swsw},\mathrm{ssww}\},
\]
$Q$ is the largest filter of $P$ fillable on $\mathbf b$.
For each $\tau\in\{\wtc,\stc\}$ we have the polynomial identity
\begin{equation}\label{eq:two-orders}
 K_Q(\mathcal B_{\tau,\ws})=K_Q(\mathcal B_{\tau,\sw})\ne0 .
\end{equation}
\end{proposition}
\begin{proof}
Let $\mathbf b$ be any word with two letters of each type. We
claim that a vertex belongs to $I_0$ if and only if some path
starting there has $\overline{\mathbf b}$ as a subsequence of
its type word. One implication follows by counting steps. For
the converse, the endpoints of a path with at least two steps of
each type span a rectangle by \cref{prop:rectangles}. We may
therefore choose a path between these endpoints whose first four
steps have type word $\overline{\mathbf b}$. Now a filter contains
every path starting in it. Thus, by \cref{lem:word}, a filter is
fillable on the given word if and only if it is contained in $Q$.

Prepend $m=|I_0|$ ordinary letters of independent weights
$u_1,\ldots,u_m$ to either alphabet $\mathcal B$. The vertices
receiving the last four letters form a filter contained in $Q$.
When each $u_i$ occurs once, this filter has size $|Q|$ and hence
equals $Q$. The first letters then list the elements of $I_0$
in the order of any linear extension, independently of the filling
of $Q$. It follows that
\[
 [u_1\cdots u_m]K_P(u_1+\cdots+u_m+\mathcal B)
       =|\mathcal L(I_0,\omega|_{I_0})|\,K_Q(\mathcal B).
\]
The number of linear extensions is positive, even for $m=0$.
Applying \cref{prop:letter-permutation-rule} to $P$ now gives
\eqref{eq:two-orders}. Notice that we have used no assumption
about the symmetry of $K_Q$.
\end{proof}

{Canonical covers and chords in $Q$ are inherited from $P$.}

\begin{lemma}\label{lem:survive}
All turns remain in $Q$, together with the four covers at each
center and both canonical covers at each endpoint. On each of the
four alphabets a map on $Q$ satisfying the filling rules on the
canonical covers satisfies them on every chord.
\end{lemma}
\begin{proof}
We first observe that every path of one or two canonical covers
ending at a maximal element of $P$ lies in $Q$. Indeed, if its
starting point belonged to $I_0$, we could rearrange the steps of
a longer path having at least two steps of each type so that it
began with the prescribed types. All its covers are canonical by
\cref{cor:extremal-endpoints}. Since canonical successors of a given
type are unique, the longer path would continue beyond the maximal
element, a contradiction.

In particular, every turn survives, since its upper endpoint is
maximal. A canonical cover of each type leaves the lower endpoint,
and a canonical cover of each type enters the upper endpoint.
Indeed, the endpoints are strictly comparable in both $P_{\wtc}$
and $P_{\stc}$, so we may apply \cref{thm:canonical-chains}. Either
lower cover at the center can be followed by the step to the upper
endpoint of the turn. By the preceding observation, both lower
covers remain, and both upper covers remain since we have a filter.
The one-step case of the same observation at the upper endpoint
and the filter property at the lower endpoint show that their
other canonical covers remain as well.

Now let $f:Q\to[4]$ satisfy the filling conditions on all canonical
covers for one of the four alphabets. Consider a strict chord
$u\ls v$ in $Q$. The paths ending at its upper endpoint with type
words $\mathrm{ss},\ws$ in \cref{prop:short-paths} survive by the
two-step case above. The paths starting at its lower endpoint
with type words $\mathrm{ss},\sw$ survive by the filter property.
Let $j$ be the position of the middle $\stc$-letter. We claim that
\begin{equation}\label{eq:squeeze}
 f(u)\le j\le f(v).
\end{equation}
The two outer letters have types $\tau,\bar\tau$. If $f(v)<j$,
then the path entering the upper endpoint with type word
$\bar\tau\stc$ is filled from the prefix preceding $j$. The
complement of the type word of this prefix is either $\bar\tau$
or $\bar\tau\stc$, and hence is a subsequence of the type word of
the path. Similarly, if $f(u)>j$, then the path leaving the lower
endpoint with type word $\stc\tau$ is filled from the suffix
following $j$, whose complementary type word is either $\tau$ or
$\stc\tau$. Both cases contradict \cref{lem:word}. If the two
entries in \eqref{eq:squeeze} are equal, the tie is allowed since
the letter in position $j$ has type $\stc$. Complementing the labels
and all letter types proves the assertion for weak chords. Since
we have used only the canonical covers, the argument applies to
all chords simultaneously.
\end{proof}

Write $\Qcan$ for the order on $Q$ generated by its canonical
covers. A chord joins a minimal element to a maximal element and
is the only path between them. Thus removing the chords preserves
every comparison along a longer path and every interval containing
a two-step path. The fillings in \eqref{eq:two-orders} are
also unchanged, by \cref{lem:survive}. For the rest of the comparison
we take all ideals, filters and squares in $\Qcan$.

\subsection{Fixing the two outer fibers}\label{sec:outer}
Fix $\tau$. Let $I$ be an ideal that can be filled with the first
letter, and let $J$ be a disjoint filter that can be filled with
the last. Put $S=\Qcan\setminus(I\cup J)$. Every center belongs
to $S$. If $S$ contains a square, neither order of the middle
letters is possible, since a square contains paths of both mixed
types and hence violates \cref{lem:word}. We call a choice of
$I,J$ satisfying these outer fiber conditions \emph{admissible}
if $S$ contains no square. For each such choice let
\begin{equation}\label{eq:base}
 T=x+y,\qquad
 w(I,J)=a^{|I|}b^{|J|}T^{|S|}
           (x/T)^{e_{\wtc}(S)}(y/T)^{e_{\stc}(S)},
\end{equation}
where $e_\sigma(S)$ counts covers of type $\sigma$ with both
ends in $S$. We view this weight as a rational function.

Recall that in the label orientation a weak edge points in the
direction of the poset order and a strict edge in the opposite
direction. For the middle order $\ws$, a weak edge in $S$ forces
its lower endpoint to receive $x^{\wtc}$, and a strict edge forces
its upper endpoint to receive $y^{\stc}$. Thus each arrow forces
its \emph{initial} vertex to receive the letter of the same type
as the arrow. This condition suffices for the edge, regardless of
the entry at the other endpoint. On any edge joining different
states $I,S,J$, the entries already increase strictly in the poset
order.

By the canonical chain property, two arrows leaving the same
vertex have different types and thus force conflicting choices.
In the poset order they form a two-step path which is either a
valley or part of a square. The latter is impossible by convexity
of $S$ and admissibility. Thus a conflict occurs exactly when
both endpoints of a valley belong to $S$. In the absence of a
conflict, each edge determines the entry at a different vertex,
and each free vertex contributes $T$. This gives \eqref{eq:base}.

For the middle order $\sw$, each arrow forces its \emph{terminal}
vertex to receive the letter of the same type as the arrow.
We obtain the same weight, with conflicts now arising from peaks
whose endpoints both lie in $S$. We retain the weight
\eqref{eq:base} even for choices giving rise to conflicts. We
will then exclude the conflicts separately for each order.

\subsection{Separating the two edges of a turn}\label{sec:split-edges}

\begin{figure}[!t]
		\centering
		\begin{tikzpicture}[x=1.21cm,y=1.01cm,covers]
			\newcommand{\keptbox}[1]{\node[draw=linkink,circle,fill=linkink!8,inner sep=2pt] (#1) at (1,0) {$u$};}
			\foreach \k in {0,6.6}{
				\begin{scope}[shift={(\k,0)}]
					\node (a) at (-.35,0) {$a$};
					\node (c) at (-.35,-1.2) {$c$};
					\node (d) at (1,-1.2) {$d$};
					\draw[strict,->] (c)--(a);
					\draw[weak,->] (c)--(d);
					\ifdim\k pt=0pt
					\node (u) at (1,0) {$u$};
					\node (p) at (1,1.28) {$p$};
					\node (q) at (2.38,0) {$q$};
					\draw[strict,->,redgraph] (u)--(p);
					\draw[weak,->,redgraph] (u)--(q);
					\else
					\keptbox{u}
					\node (p) at (1,1.75) {$p$};
					\node (q) at (3.02,0) {$q$};
					\node[circle,draw=redgraph,fill=redgraph!6,inner sep=1.4pt] (l) at (1,.77) {$u_1$};
					\node[circle,draw=redgraph,fill=redgraph!6,inner sep=1.4pt] (r) at (1.91,0) {$u_2$};
					\draw[strict,->,redgraph] (l)--(p);
					\draw[weak,->,redgraph] (r)--(q);
					\fi
					\draw[weak,->] (a)--(u);
					\draw[strict,->] (d)--(u);
				\end{scope}
			}
			\node at (4.45,0) {$\longrightarrow$};
		\end{tikzpicture}
		\caption{Splitting the valley $p\ls u\lw q$ at an unshared center.
			Arrows follow increasing labels. The retained sink $u$ stays in
			the square. The two degree-one sources $u_1,u_2$ lie on separate edges.
			Other incident edges at the outer vertices are omitted.}
		\label{fig:split}
	\end{figure}
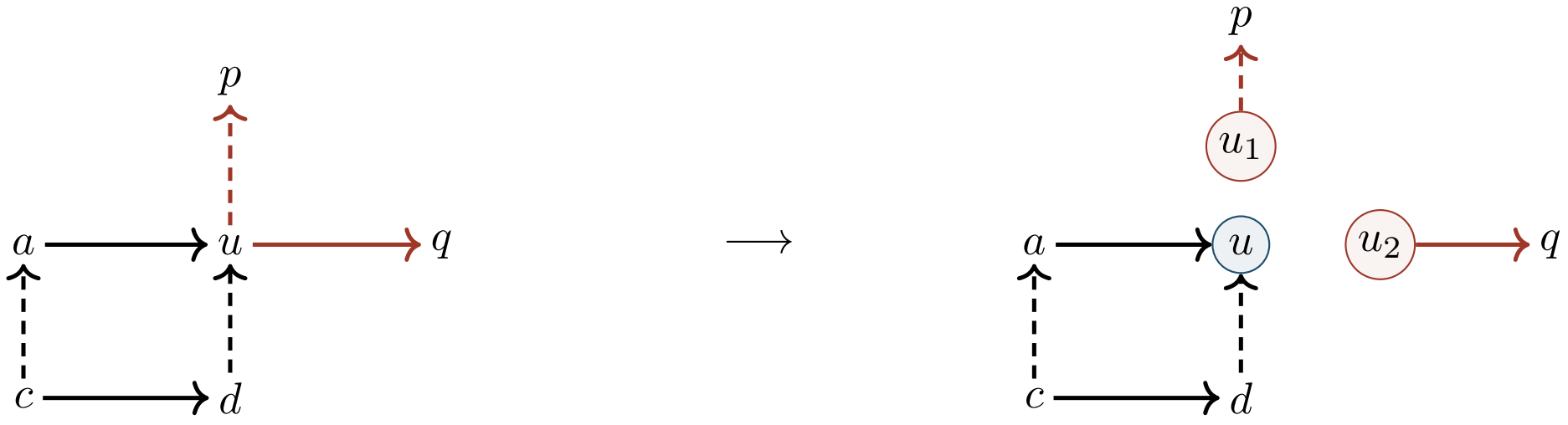

For each turn we detach its two edges at the center, giving each
edge its own copy of the center. We call each copy a \emph{mark}.
In the label orientation the two degree-one marks of a valley
form a \emph{source pair}, and those of a peak form a \emph{sink pair}.
A shared center gives rise to both pairs. At an unshared center
the other two edges still meet at a third mark, which we call
the \emph{retained} mark. These two edges belong to a square by
\cref{prop:rectangles}, as illustrated in \cref{fig:split}.
Since the endpoints of a turn are extremal, no edge is detached
at both ends. We assign every mark the state $S$. The purpose of
splitting the graph is to sum the weights in \eqref{eq:base}
before assigning the actual middle letters.

\begin{lemma}\label{lem:split}
In the label orientation each connected component of the split
graph has a unique source and a unique sink. Every mark is one
of these two vertices. With the states $I,S,J$ assigned as above,
the sum of the weights in \eqref{eq:base} factors over the
components, up to a fixed power of $T$.
\end{lemma}
\begin{proof}
By \cref{cor:no-square} and the extremality of the endpoints of
a turn, no such endpoint lies in a square. In particular, no edge
of a square is detached, so all squares remain intact. We claim
that any two arrows leaving a vertex of the split graph meet again
one step later in a square. Indeed, the arrows have different types
and project to a two-step path of mixed type in the poset order.
By \cref{prop:rectangles} this path spans a square, since we have
separated the two edges of each turn. The analogous assertion
holds for incoming arrows. At any mark the arrows are either all
outgoing or all incoming.

Give each copy the label of the original vertex. Since labels
increase strictly along arrows, we may proceed by induction in
decreasing order of the labels to show that every vertex reaches
a unique sink. If there are two choices for the first step, the
common vertex of the square gives the same sink for both choices.
Adjacent vertices therefore reach the same sink. Reversing the
arrows proves the corresponding assertion for sources and shows
that every vertex in a component is reachable from its source.
In particular, two copies of the same center cannot belong to
one component. Otherwise they would be its source and sink, with
a nonempty directed path joining two vertices with equal labels.

Within each component, orient the edges temporarily in the
original poset order and take the transitive closure. Every
nonempty directed path projects to a strictly increasing path
in $\Qcan$. Hence there are no directed cycles. Nor can a path
of length at least two have the same endpoints as an edge, since
its projection would contradict a cover in $\Qcan$. Thus the
edges are precisely the covers of the resulting poset. The
projection is injective on the component, so the inherited
labels are distinct. The two paths in a square project to
distinct paths of mixed type with the same endpoints, so their
image is a square by \cref{prop:rectangles}. We may therefore
apply the filling rules to each component separately.

The states must increase weakly in the poset order, with the states
ordered as $I,S,J$ and the tie rule for each outer letter checked
on every edge. Together with the requirement that no square lie
entirely in $S$, these are precisely the conditions on the states.
We can check them in each component separately, since all copies
of a center have the same prescribed state. Hence choosing the
states in each component is equivalent to giving an admissible
assignment on $\Qcan$. A vertex in state $I,S,J$ contributes
$a,T,b$, respectively, and each edge with both ends in $S$
contributes the corresponding ratio in \eqref{eq:base}. Thus, if
splitting adds $d$ vertices, the product of the component weights
is $T^d w(I,J)$.
\end{proof}

\subsection{A product over pairs of marks}\label{sec:pair-products}
From now on, let $e$ denote a degree-one mark. If $e$ is a source,
define $p_{\tau,e}(a,x,y,b)$ to be the fraction of the total weight
of its component for which the neighbor of $e$ lies in $S$. In
other words, we divide the sum restricted by this condition by
the sum over all allowed assignments of states in the component.
Both sums are taken before conflicts are excluded.

For a sink mark we use the same definition after complementing
the labels, which turns the mark into a source. Thus in the
original count the corresponding fraction is
$p_{\bar\tau,e}(a,y,x,b)$. Indeed, complementing the labels
interchanges the edge types and the outer letter types, and
interchanges the roles of $x$ and $y$ in the edge ratios. The
assignment of states remains unchanged.

Write $\vpairs,\ppairs$ for the families of source and sink
pairs, respectively. For each such pair set
\[
 R_{ef}(a,x,y,b)=\frac{1-p_{\wtc,e}(a,x,y,b)p_{\wtc,f}(a,x,y,b)}
                      {1-p_{\stc,e}(a,x,y,b)p_{\stc,f}(a,x,y,b)}.
\]

\Needspace{14\baselineskip}
\begin{proposition}\label{prop:pair-identity}
Suppose $K_P$ is symmetric, $P$ satisfies the four-deletion
condition and $P$ contains a convex turn. The fractions above
are defined in $\mathbb Q(a,x,y,b)$. For $\tau\in\{\wtc,\stc\}$,
\begin{multline}\label{eq:two-products}
 \prod_{\{e,f\}\in\vpairs}
 \bigl(1-p_{\tau,e}(a,x,y,b)p_{\tau,f}(a,x,y,b)\bigr)\\
 =\prod_{\{e,f\}\in\ppairs}
 \bigl(1-p_{\bar\tau,e}(a,y,x,b)p_{\bar\tau,f}(a,y,x,b)\bigr).
\end{multline}
Consequently,
\begin{equation}\label{eq:ratio}
 \prod_{\{e,f\}\in\vpairs} R_{ef}(a,x,y,b)
 \prod_{\{e,f\}\in\ppairs} R_{ef}(a,y,x,b)=1 .
\end{equation}
\end{proposition}
\begin{proof}
Put $W_\tau=\sum_{I,J}w(I,J)$, where the sum is over all admissible
choices. At positive weights, \cref{prop:four-words} gives a filling
for each order. Hence $W_\tau$ and, by \cref{lem:split}, every
component sum are positive. In particular, we may divide by these
sums in $\mathbb Q(a,x,y,b)$.

By \cref{lem:split}, any two distinct degree-one source marks lie
in different components. A conflict at the valley with
source pair $\{e,f\}$ occurs precisely when both neighbors of the
marks lie in $S$. The fraction of the total weight giving rise
to this conflict is therefore $p_{\tau,e}p_{\tau,f}$. Moreover,
different source pairs involve disjoint sets of components,
and the common power of $T$ cancels in each fraction. Hence
\[
 K_Q(\mathcal B_{\tau,\ws})
 =W_\tau\prod_{\{e,f\}\in\vpairs}
 \bigl(1-p_{\tau,e}(a,x,y,b)p_{\tau,f}(a,x,y,b)\bigr).
\]
For the other order we obtain an analogous product over the sink
pairs. A component may occur in both products, but it occurs at
most once in each. In particular, we need no independence between
the two ends of a single component.

At positive weights each of the two generating functions is
positive, so both products are nonzero in $\mathbb Q(a,x,y,b)$.
Cancelling $W_\tau$ in \eqref{eq:two-orders} gives
\eqref{eq:two-products}. Dividing
the identity for $\tau=\wtc$ by the identity for $\tau=\stc$ and
moving the sink factors to the left gives \eqref{eq:ratio}.
\end{proof}

The left-hand side of \eqref{eq:ratio} is the quotient of the
ratios for the two middle exchanges,
\[
 \frac{K_Q(\mathcal B_{\wtc,\ws})K_Q(\mathcal B_{\stc,\sw})}
      {K_Q(\mathcal B_{\wtc,\sw})K_Q(\mathcal B_{\stc,\ws})}.
\]
In particular, setting $a=b=t$ and $x=y=1$ would compare the
product for $\mathrm{wwss},\mathrm{ssww}$ with that for
$\mathrm{wsws},\mathrm{swsw}$ at weights $(t,1,1,t)$.
We will keep the two middle weights distinct in order to force
one of the factors to vanish.

\section{Cancellation on the paths from the marks}\label{sec:vanishing}

To evaluate a factor in \eqref{eq:ratio}, we follow the arrows
from the two corresponding marks, complementing the labels first
in the case of a sink pair. Throughout this section we read these
paths in the label orientation. The key observation is that, when the four weights sum to zero,
we may replace the entire part of a component beyond the first
branch by a single edge. On the resulting path we need only
three sums, one for each of the two outer entries and one for
the two middle entries together. We make the specialization
\begin{equation}\label{eq:special}
 a=t,\qquad x=1,\qquad y=-1+\delta,\qquad b=-t-\delta .
\end{equation}
Thus $T=\delta$ and $a+b=-T$. We work in the field
$\mathbb Q(t)((\delta))$. We say that a fraction is regular at
$\delta=0$ if its Laurent expansion contains no negative powers.
By the limit of a regular fraction we mean its constant term.

The total weight of a component may vanish under \eqref{eq:special}.
For this reason, we first cancel the factors contributed by the
part of the component beyond the first branch, treating the four
weights as independent indeterminates. We may then clear
denominators in \eqref{eq:ratio}. We shall check that all the
denominators by which we subsequently divide are nonzero in the
Laurent series field after specialization.

\topic{test:marked-fillings}{Counting a split component}
We use the middle order $\ws$ and require the entry at each mark
to be either $2$ or $3$. We claim that we can compute the two
sums defining $p_{\tau,e}$ directly from fillings of the split
component. To see this, fix the two outer fibers. If the remaining
set $S$ contains a square, there is no filling. Otherwise, no two
arrows in $S$ have the same initial vertex. Indeed, by the proof
of \cref{lem:split}, two such arrows would span a square whose
fourth vertex would also lie in $S$ by convexity. Thus each
internal arrow determines the middle entry at a distinct vertex,
and the remaining middle entries may be chosen independently.
The resulting sum is precisely the weight of the component in
\cref{lem:split}. Requiring the neighbor of $e$ to have a middle
entry gives the numerator by the same argument. Here we do not
require the entries at distinct copies of a center to agree.

\subsection{Stopping at the first square}\label{sec:first-square}

We start at a source mark $e$ of degree one, complementing the
labels if necessary. Follow the arrows until we reach a sink or
a vertex $v$ with two outgoing arrows, whichever comes first.
Denote this initial path by $v_0=e,v_1,\ldots$. We claim that
each vertex after the mark, up to and including the last vertex
of the path, has exactly one incoming arrow. Suppose, to the
contrary, that $v_i$ is the first vertex with two incoming
arrows. By the proof of \cref{lem:split}, these two arrows
complete a square with $v_{i-1}$ as one of its intermediate
vertices. If $i=1$, there would be an incoming arrow at the
source mark. If $i\ge2$, the unique incoming arrow at $v_{i-1}$
comes from $v_{i-2}$. The square would then begin at $v_{i-2}$,
and we would have stopped there.

Since every vertex of the component is reachable from the mark,
the rest of the component meets the initial path only at its
last vertex. If the path reaches a sink without branching, the
sink has degree one. It is either another mark or a vertex on
which we impose no condition. We call the latter a \emph{free end}.

The neighbor $v_1$ of the mark is an extremal endpoint of a turn.
By \cref{lem:survive}, exactly two edges, one of each type, are
incident with it after the chords are deleted. In the label
orientation one of these edges enters the vertex and the other
leaves it. Thus the initial path has at least two arrows. In
particular, the condition $v_1\in S$ defining the numerator of
$p_{\tau,e}$ concerns a vertex strictly before the first branch,
if there is one.

\begin{lemma}[Replacing the first square]\label{lem:free-edge}
Suppose that the path first branches at $v$. To restrict to the hyperplane
$a+b+x+y=0$, first cancel the common continuation factors in the
numerator and denominator of $p_{\tau,e}$.
On this hyperplane the resulting numerator and denominator are
the same, up to a common nonzero scalar, as those obtained by
retaining the path through $v$ and appending a single weak arrow
from $v$ to a free end. The scalar belongs to the function field
of the hyperplane.
\end{lemma}
\begin{proof}
Consider the square beginning at $v$, with northern and eastern
neighbors $N,E$ and opposite vertex $D$, as in \cref{fig:branch}.
These directions refer to the label orientation. Thus, in the
poset order, $N\ls v\lw E$ and $N\lw D\ls E$. Neither $N$ nor
$E$ has a second incoming arrow. Otherwise, the square ending
there would begin at the unique predecessor of $v$ in the label
orientation, contrary to the choice of $v$. Since each of $v,N,E$
has both an incoming and an outgoing arrow, none is marked.

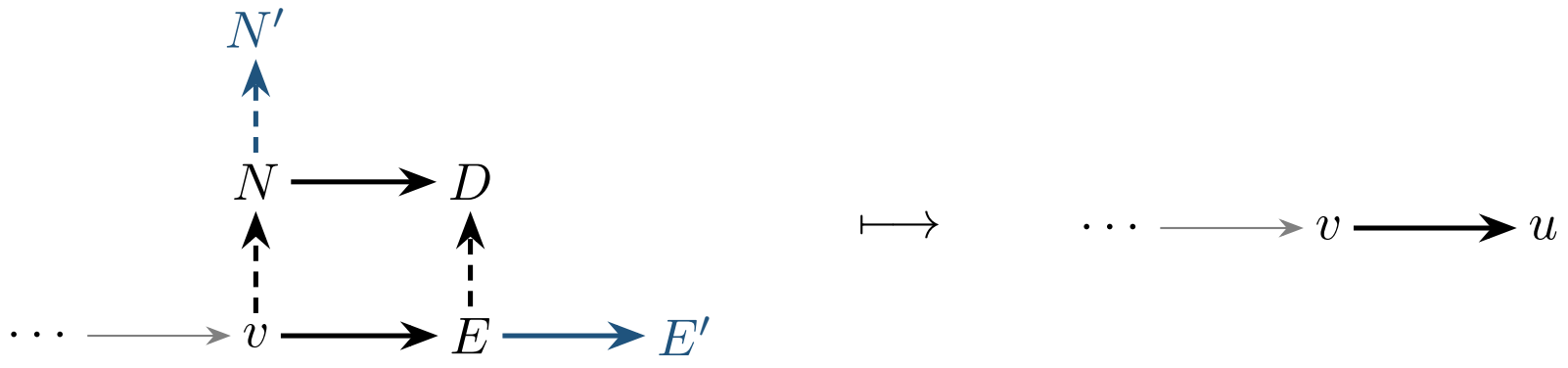
\begin{figure}[!t]
\centering
\begin{tikzpicture}[covers,x=1.45cm,y=1.04cm,>=Stealth]
 \node (r) at (-1,0) {$\cdots$};
 \node (v) at (0,0) {$v$};
 \node (n) at (0,1) {$N$};
 \node (e) at (1,0) {$E$};
 \node (d) at (1,1) {$D$};
 \node[bluegraph] (nn) at (0,2) {$N'$};
 \node[bluegraph] (ee) at (2,0) {$E'$};
 \draw[->,gray] (r)--(v);
 \draw[weak,->] (v)--(e);
 \draw[weak,->] (n)--(d);
 \draw[strict,->] (v)--(n);
 \draw[strict,->] (e)--(d);
 \draw[strict,->,bluegraph] (n)--(nn);
 \draw[weak,->,bluegraph] (e)--(ee);
 \node at (3.0,.7) {$\longmapsto$};
 \node (r2) at (4,.7) {$\cdots$};
 \node (v2) at (5,.7) {$v$};
 \node (u2) at (6,.7) {$u$};
 \draw[->,gray] (r2)--(v2);
 \draw[weak,->] (v2)--(u2);
\end{tikzpicture}
\caption{The first branch and its replacement. The arrows point
in the direction of increasing labels. The blue edges need not
be present. The last vertex $u$ of the new path is a free end.}
\label{fig:branch}
\end{figure}

Let $g_i$ be the sum of the weights of the fillings of the
continuation with entry $i$ at $v$, omitting the weight of $v$
itself. The incoming arrow at $v$ imposes the same condition on
entries $2$ and $3$. If the arrow is weak, either entry is allowed
when the preceding entry is one of $1,2$. If the arrow is strict,
either is allowed when the preceding entry is one of $3,4$.
Consequently, both path sums are linear functions of
\[
 (g_1,\ xg_2+yg_3,\ g_4).
\]
The path supplies the weights of the outer entries at $v$.
Since $v_1$ precedes $v$, the additional condition in the
numerator does not affect this argument.

Suppose first that $\tau=\wtc$. An entry of $1$ at $v$ violates
the condition on the northern edge, and an entry of $4$ violates
the condition on the eastern edge. Thus the triple reduces to
$(0,1,0)$ upon cancellation of $xg_2+yg_3$. For a single weak
arrow to a free end the four conditional sums are
$(a+T+b,T+b,b,0)$. When $a+b=-T$, the corresponding triple is
$T(x+b)(0,1,0)$.

Now suppose that $\tau=\stc$, so that the word is $\mathrm{swsw}$.
Put $d(i)=\ind_{\{i\ge3\}}$. An arrow from an entry $i$ to an
entry $j$ requires $j\ge2+2d(i)$ if it is weak and $j\le1+2d(i)$
if it is strict. Writing $n,h,k$ for the entries at $N,E,D$,
respectively, we obtain
\[
 2+2d(n)\le k\le1+2d(h).
\]
It follows that $n\in\{1,2\}$ and $h\in\{3,4\}$. All arrows incident
with $N,E$, apart from those from $v$, are outgoing.
Hence the conditions they impose depend only on which of these
two sets contains each entry. Fix the rest of the continuation
subject to these conditions and to any restriction on $D$.
For $i=1,2$, the arrows from $v$ require $n=1$ and allow $h=3,4$.
For $i=3,4$, they allow $n=1,2$ and require $h=4$. Thus, for
a common sum $C$ over the rest of the continuation, independent
of $i$, we have
\begin{equation}\label{eq:branch-table}
 (g_1,g_2,g_3,g_4)=C\bigl(a(y+b),a(y+b),(a+x)b,(a+x)b\bigr).
\end{equation}
For a weak arrow to a free end the corresponding vector is
$(T+b,T+b,b,b)$. On the hyperplane we have $y+b=-(a+x)$ and
$T+b=-a$. Thus, after cancellation of $C$, the vector in
\eqref{eq:branch-table} is $a+x$ times the vector for a free end.

In both cases we cancel before restricting to the hyperplane.
The component sum in the denominator of $p_{\tau,e}$, taken
without the additional restriction $v_1\in S$, is positive for
positive weights by the proof of \cref{prop:pair-identity}.
Since the factor we cancel divides this sum, it is a nonzero
polynomial. On the
hyperplane the reduced numerator and denominator are obtained
from the two sums for a free end by multiplying both by
$1/(T(x+b))$ for $\tau=\wtc$ and by $a+x$ for $\tau=\stc$.
These multipliers are nonzero in the function field of the
hyperplane and remain so under \eqref{eq:special} in
$\mathbb Q(t)((\delta))$.
\end{proof}

\subsection{A recurrence for paths with a free or marked end}\label{sec:runs}

It remains to consider a path $v_0,\ldots,v_L$, where $v_0$ is
the source mark and $v_L$ is either free or marked. Recall that
every mark must belong to $S$. Set $\sigma_i=1$ or $\sigma_i=-1$
according as the arrow from $v_{i-1}$ to $v_i$ is weak or strict,
and put $\lambda_i=x$ or $y$, respectively. In particular,
$\lambda_i|_{\delta=0}=\sigma_i$. The replacement of the first
square leaves the first two arrows unchanged. It follows from
our description of the edges incident with $v_1$ that
\begin{equation}\label{eq:end-signs}
 L\ge2,\qquad \sigma_1=-\sigma_2,\qquad
 \sigma_{L-1}=-\sigma_L\quad\text{if }v_L\text{ is marked}.
\end{equation}
For the assertion at a marked end, we apply the same argument
after reversing the arrows and complementing their types.

\topic{test:path-recursion}{Three conditional sums}
For the part of the path beginning at $v_i$, let $g_j$ be the
sum of the weights of the fillings with entry $j$ at $v_i$,
omitting the weight of this vertex and observing any restriction
at $v_L$. We leave the entry at $v_0$ unrestricted until the
last step. Set
\[
 H_i=\prod_{k=i+1}^{L}\sigma_k,\qquad
 (I_i,S_i,J_i)=\frac{1}{H_i}
     \left(g_1,\frac{xg_2+yg_3}{T},g_4\right).
\]
Thus $(I_L,S_L,J_L)$ is $(1,1,1)$ at a free end and $(0,1,0)$
at a marked end. If all entries from $v_i$ to $v_L$ are middle
entries, each arrow determines the entry at its initial vertex,
while the two choices at $v_L$ have total weight $T$. Hence the
total weight of these fillings is $T\prod_{k=i+1}^L\lambda_k$.
Their contribution to $S_i$ is $H_i^{-1}\prod_{k=i+1}^L\lambda_k$,
which has constant term one under \eqref{eq:special}.
For edge $i$ we use the following notation.
\[
\begin{array}{c|ccc}
 &\beta_i& U_i &(V_{i-1},W_{i-1})\\ \hline
 \sigma_i=1  & b & J_i & (I_{i-1},J_{i-1})\\
 \sigma_i=-1 & a & I_i & (J_{i-1},I_{i-1})
\end{array}
\]
Here $\beta_i U_i$ is the contribution of the only possible
outer entry at $v_i$ when the entry at $v_{i-1}$ is a middle
entry. For $i=L,\ldots,1$ we have the recurrence
\begin{equation}\label{eq:forces}
\begin{aligned}
 \sigma_i S_{i-1}&=\lambda_i S_i+\beta_i U_i,\\
 \sigma_i(V_{i-1},W_{i-1})&=
 \begin{cases}
 (T S_i+aI_i+bJ_i,0),&\tau=\wtc,\\
 (T S_i+\beta_i U_i,\beta_i U_i),&\tau=\stc .
 \end{cases}
\end{aligned}
\end{equation}
To see this, suppose first that both entries on the arrow are
middle entries. The type of the arrow determines its initial
entry, of weight $\lambda_i$. If the terminal entry is the
permitted outer entry, either middle entry is possible at the
initial vertex. Now consider a weak arrow. When $\tau=\wtc$,
an initial entry of $1$ allows all four entries at the other end,
whereas $4$ allows none. When $\tau=\stc$, an initial entry of
$1$ allows $2,3,4$, whereas $4$ allows only $4$. To obtain the
rule for a strict arrow, replace each entry $j$ by $5-j$ and
complement the letter types. Reversing and complementing the
type word leaves it unchanged for either value of $\tau$, and
the weights $a,b$ and $x,y$ are interchanged in pairs.
The signs follow from $H_{i-1}=\sigma_i H_i$.
In particular, since the recurrence involves no division by $T$,
the three sums are polynomials and are well defined even at $T=0$.

Imposing the restriction at the mark $v_0$ gives a total weight
of $T H_0 S_0$. We therefore call $S_0$ the normalized total.
Requiring the entry at $v_1$ to be an outer entry gives
\begin{equation}\label{eq:path-complement}
 1-p_{\tau,e}=\frac{\beta_1 U_1}{\sigma_1 S_0}.
\end{equation}
This is an identity for the path with independent weights.
If we replaced a branch, it gives the original fraction only
after the cancellation and restriction of \cref{lem:free-edge}.
We can clear the denominator before applying \eqref{eq:special}.
The next two lemmas show that $S_0$ has nonzero constant term
in $\mathbb Q(t)$.
At $\delta=0$ we have $\beta_i=-t\sigma_i$ and $\lambda_i=\sigma_i$.

\begin{lemma}\label{lem:free-limit}
If $v_L$ is free, both fractions are regular and
\begin{equation}\label{eq:free-limit}
 p_{\wtc,e}\longrightarrow 1,\qquad
 p_{\stc,e}\longrightarrow
 \frac{\sum_{j=0}^{L-1}(-t)^j}{\sum_{j=0}^{L}(-t)^j}.
\end{equation}
\end{lemma}
\begin{proof}
Setting $\delta=0$ in the polynomial recurrence \eqref{eq:forces}
gives $S_{i-1}=S_i-tU_i$. When $\tau=\wtc$, both outer sums
vanish at the first step, since $T+a+b=0$, and remain zero
thereafter. Thus $S_0=1-t$ and $U_1=0$, since $L\ge2$.
When $\tau=\stc$, the two outer sums are equal at every step,
and each step multiplies them by $-t$. Hence $U_i=(-t)^{L-i}$
and $S_0=\sum_{j=0}^L(-t)^j$. Both normalized totals are nonzero
in $\mathbb Q(t)$. Substitution in \eqref{eq:path-complement}
now gives \eqref{eq:free-limit}.
\end{proof}

\begin{lemma}\label{lem:both-marks}
If $v_L$ is marked, then the normalized total has constant term
one for either choice of the type of the first letter, and
\begin{equation}\label{eq:both-linear}
 \begin{aligned}
 1-p_{\wtc,e}&=\delta\,\sigma_1\sum_{m=1}^{L-1}t^m+O(\delta^2),\\
 1-p_{\stc,e}&=\delta
 \sum_{\substack{1\le m<L\\\sigma_m\ne\sigma_{m+1}}}
               (-t)^m\sigma_{m+1}+O(\delta^2).
 \end{aligned}
\end{equation}
Here $O(\delta^k)$ denotes a series divisible by $\delta^k$.
\end{lemma}
\begin{proof}
At $\delta=0$ both outer sums vanish initially and $S_L=1$.
By \eqref{eq:forces}, these values persist at every step.
Thus it suffices to compute $[\delta]U_1$ in
\eqref{eq:path-complement}, since $\beta_1/\sigma_1$ has
constant term $-t$.

Suppose first that $\tau=\wtc$ and put $D_i=I_i-J_i$. The
second line of \eqref{eq:forces} gives
\[
 D_{i-1}=T S_i+aI_i+bJ_i,\qquad
 [\delta]D_{i-1}=1+t[\delta]D_i .
\]
Since $D_L=0$, we obtain $[\delta]D_1=\sum_{j=0}^{L-2}t^j$.
If the second arrow is weak, then $J_1=0$, and if it is strict,
then $I_1=0$. Thus $U_1=\sigma_2D_1=-\sigma_1D_1$, proving
the first formula.

Now suppose that $\tau=\stc$. The coordinate selected by edge
$i$ receives the additional term $T S_{i+1}$ from edge $i+1$
precisely when the two edges have different types. Thus, for
$1\le i<L$, we have
\[
 \sigma_{i+1}U_i=\beta_{i+1}U_{i+1}
       +\ind_{\{\sigma_i\ne\sigma_{i+1}\}}T S_{i+1}.
\]
Putting $u_i=[\delta]U_i$, we obtain
$u_i=-t u_{i+1}+\sigma_{i+1}\ind_{\{\sigma_i\ne\sigma_{i+1}\}}$.
Iterating from $u_L=0$ and multiplying $u_1$ by $-t$ gives the
second formula. This argument also applies when $L=2$.
\end{proof}

\subsection{A zero and no poles}\label{sec:zero}

We are now ready to compare the two paths associated with a
pair of marks. Recall that their first arrows have opposite
types. In the following lemma we regard both marks as sources
and take the weights in the order $(a,x,y,b)$.

\begin{lemma}\label{lem:regular-ratio}
Under the specialization \eqref{eq:special}, the denominator
$1-p_{\stc,e}p_{\stc,f}$ is nonzero in $\mathbb Q(t)((\delta))$.
The ratio $R_{ef}$ is regular at $\delta=0$ and has zero constant
term whenever at least one path has a free end. This includes
a free end obtained by applying \cref{lem:free-edge}.
\end{lemma}
\begin{proof}
The regularity of each $p_{\tau,e}$ follows from
\cref{lem:free-limit,lem:both-marks}. In the two
calculations below we specialize $t$ only in the coefficients
of the normalized path series, after the cancellations of
\cref{lem:free-edge}. In particular, we need never evaluate
the original component quotients at these values of $t$.

Suppose first that at least one end is free. Then the numerator
has zero constant term. To see that the denominator has nonzero
constant term, set $t=-1$ in the constant terms of $p_{\stc,e}$
and $p_{\stc,f}$ alone. By \eqref{eq:free-limit}, a free end
gives $L/(L+1)$, while a marked end gives $1$. Their product
is strictly less than one. Hence the constant term of the
denominator is nonzero in $\mathbb Q(t)$.

Now suppose that both ends are marked. Both the numerator and
the denominator vanish at $\delta=0$. We first show that the
denominator vanishes to order at most two. Since both normalized
totals have constant term one, \eqref{eq:forces} and
\eqref{eq:path-complement} give series with coefficients in
$\mathbb Q[t]$. We can therefore examine the coefficient of
$\delta^2$ in the denominator by setting $t=0$ in these
coefficients. For $\tau=\stc$, the path whose first arrow is
strict then has $\beta_1=0$. On the path whose first arrow is
weak we have $\beta_1=-\delta$ and $\beta_2=0$. The recurrence
for $U_i$ in the proof of \cref{lem:both-marks} now gives
$U_1=-\delta S_2$. Thus, at $t=0$, we obtain
\[
 1-p_{\stc,e}p_{\stc,f}
 =\delta^2 S_2/S_0=\delta^2+O(\delta^3),
\]
where the sums refer to the path whose first arrow is weak.
Thus the quadratic coefficient is nonzero over $\mathbb Q(t)$.

If the paths have different lengths, the denominator vanishes
to order one. Indeed, by the second formula in
\eqref{eq:both-linear}, the contribution of each path to the
linear coefficient of the denominator has degree exactly $L-1$
in $t$, since the last two arrows have opposite types by
\eqref{eq:end-signs}. Thus the two leading terms cannot
cancel. The numerator is already divisible by $\delta$.
If the paths have the same length, their opposite initial signs
cause the linear terms in the numerator to cancel by the first
formula in \eqref{eq:both-linear}. The numerator is then divisible
by $\delta^2$. In either case the bound on the order of the
denominator gives the desired regularity.
\end{proof}

\phantomsection\label{proof:exclusion}
\begin{proof}[Proof of \cref{thm:exclude-turns}]
For a peak pair the weights in \eqref{eq:ratio} occur in the
order $(a,y,x,b)$. Each $p_{\tau,e}$ is homogeneous of degree
zero, since each vertex contributes one weight and the edge
factors have degree zero. Dividing all four weights by
$y=-1+\delta$, we obtain
\[
 (a/y,1,x/y,b/y)
   =(t/y,1,-1+\delta/y,-t/y-\delta/y),
\]
which amounts to replacing $(t,\delta)$ in \eqref{eq:special}
by $(t/y,\delta/y)$. This substitution takes a series with
nonzero leading term $c(t)\delta^j$ to one with leading term
$(-1)^j c(-t)\delta^j$. In particular, it preserves the order
of the series. Thus \cref{lem:regular-ratio} applies to the
peak factors as well.

We next justify the specialization of \eqref{eq:ratio}.
Working in $\mathbb Q(a,x,y,b)$, we first cancel the common
continuation factors of \cref{lem:free-edge}. Each such factor
is homogeneous, since every term counts the same set of vertices,
each of degree one, and the edge factors have degree zero.
Thus the two remaining sums have the same degree. Multiplying
both by the same sufficiently large power of $T=x+y$, we can
write $p_{\tau,e}=A_{\tau,e}/B_{\tau,e}$, where $A_{\tau,e}$
and $B_{\tau,e}$ are homogeneous polynomials of the same degree.
For a single pair, clearing fractions gives the denominator
\[
 B_{\wtc,e}B_{\wtc,f}
 \bigl(B_{\stc,e}B_{\stc,f}-A_{\stc,e}A_{\stc,f}\bigr).
\]
We clear these denominators in \eqref{eq:ratio} before making
the specialization \eqref{eq:special}. In this way we obtain a
polynomial identity without having to evaluate any of the
cancelled factors. For a source mark, $B_{\tau,e}$ now equals
the path total $T H_0 S_0$ times the power of $T$ used to clear
fractions and, if we replaced a branch, the corresponding
multiplier in \cref{lem:free-edge}. Each factor is nonzero in
$\mathbb Q(t)((\delta))$ by \cref{lem:free-edge,lem:free-limit,lem:both-marks}
and $T=\delta$. Hence $B_{\tau,e}$ remains nonzero, and the
factor in parentheses is nonzero by \cref{lem:regular-ratio}.

For a peak pair, let $H$ be any of the three polynomial factors
in the displayed denominator. All three are homogeneous, since
the two products in the factor in parentheses have the same
degree. Writing $d=\deg H$, we have
\[
 H(a,y,x,b)=y^d H(a/y,1,x/y,b/y).
\]
The change of variables above preserves the order of the second
factor on the right, and $y$ is a unit at $\delta=0$. Thus every
denominator associated with a peak pair also remains nonzero.
We may now divide by these denominators to recover
\eqref{eq:ratio} in the Laurent series field.

Finally, by \cref{prop:extreme}, the center with the largest
label is a valley center. Since labels strictly increase along
arrows, neither of its two source marks can reach another copy
of a center. Thus each path either has a free end or encounters
a branch, which again gives a free end by \cref{lem:free-edge}.
The factor corresponding to this valley therefore has zero
constant term. Since all the factors are regular, the left-hand
side of \eqref{eq:ratio} has zero constant term, whereas the
right-hand side is one. This is the desired contradiction.
\end{proof}

\Needspace{12\baselineskip}
\subsection{Completion of the induction}\label{sec:induction}
We return to an arbitrary finite labeled poset $(P,\omega)$.

\Needspace{6\baselineskip}
\pdfbookmark[3]{Proof of Theorem \getrefnumber{thm:stanley}}{main-proof}
\phantomsection\label{proof:stanley}
\begin{proof}[Proof of \cref{thm:stanley}]
	Suppose that $K_{P,\omega}$ is symmetric. We proceed by induction
	on $|P|$, the empty poset corresponding to the empty diagram.
	If $P\ne\varnothing$, each $P_\tau$ has both a minimal and a
	maximal element. Thus each of the four deletions has fewer
	elements than $P$. By \cref{lem:end-layers}\textup{(ii)}, their
	generating functions are symmetric under the restrictions of
	the original labeling. Standardizing these restrictions preserves
	all cover types. The induction hypothesis therefore
	gives the four-deletion condition, even when a deletion is
	empty or disconnected.

	This is the only point at which we use the induction hypothesis.
	For this fixed $P$, \cref{thm:exclude-turns} rules out convex
	turns. By \cref{thm:reconstruction}, $(P,\omega)$ is therefore
	isomorphic to a Schur-labeled skew-shape poset.
\end{proof}

\Needspace{10\baselineskip}
\section{Three consequences of Stanley's conjecture}\label{sec:consequences}

Malvenuto conjectured that symmetry passes to every convex
subposet~\cite[p.~109, immediately before Theorem~6.15]{MalvenutoThesis}.
We may adopt her convention that each connected component receives
consecutive labels without changing any induced cover type. Indeed,
it suffices to preserve the relative order of the labels within
each component. McNamara~\cite[Remark~5.2.3, p.~65]{McNamara2003}
explained why Malvenuto's conjecture is equivalent to Stanley's.

\begin{corollary}\label{cor:convex-symmetry}
	Let $(P,\omega)$ be a finite labeled poset such that $K_{P,\omega}$
	is symmetric. For every convex subposet $Q$ of $P$, the function
	$K_{Q,\omega|_Q}$ is a skew Schur function and hence is symmetric.
\end{corollary}
\begin{proof}
	By \cref{thm:stanley}, we may identify $P$ with a skew diagram
	$D=\lambda/\mu$. Write $Q=J\setminus I$ for ideals $I\subseteq J$
	of $P$. As at the beginning of \cref{sec:bridges}, the sets
	$\alpha=\mu\cup I$ and $\beta=\mu\cup J$ are Young diagrams,
	and $Q=\beta/\alpha$. By convexity, $[x,y]_Q=[x,y]_P$ whenever
	$x\le_P y$ in $Q$. Thus the restricted labeling induces the
	same cover types, and $K_{Q,\omega|_Q}=s_{\beta/\alpha}$.
	This also holds when $I=J$, in which case both sides equal~$1$.
\end{proof}

Our next corollary resolves a problem posed by
McNamara~\cite{McNamara2004York}
concerning the Schur positivity of symmetric $P$-partition
generating functions.

\begin{corollary}\label{cor:schur-positive}
	For a finite labeled poset $(P,\omega)$, the following conditions
	are equivalent.
	\begin{enumerate}
		\item $K_{P,\omega}$ is symmetric.
		\item $K_{P,\omega}$ is a skew Schur function.
		\item $K_{P,\omega}$ is a nonnegative integral linear combination
		of Schur functions.
	\end{enumerate}
\end{corollary}
\begin{proof}
	By \cref{thm:stanley}, \textup{(i)} implies \textup{(ii)}.
	To see that \textup{(ii)} implies \textup{(iii)}, recall that
	the Littlewood--Richardson rule~\cite[Ch.~I, (9.2), p.~143]{Macdonald1995}
	gives $s_{\lambda/\mu}=\sum_\nu c_{\mu\nu}^{\lambda}s_\nu$ with
	$c_{\mu\nu}^{\lambda}\in\mathbb N$. Finally, since every $s_\nu$
	is symmetric, \textup{(iii)} implies \textup{(i)}.
\end{proof}

For connected $P$, Questions~7.1--7.3 of McNamara and
Ward~\cite{MW2014} concern the possibility of factoring
$K_{P,\omega}$ as a product of two $P$-partition generating
functions of positive degree and its irreducibility in two
different rings. We answer these questions in the case where
$K_{P,\omega}$ is symmetric. For natural labelings, Liu and
Weselcouch~\cite{LW2021} proved the irreducibility criterion
in $\QSym$ without the assumption of symmetry.

Let $R_{\mathbb Z}$ denote the ring of formal power series of
bounded total degree in $x_1,x_2,\ldots$ with integer coefficients.
Set $\QSym_{\mathbb Z}=R_{\mathbb Z}\cap\QSym$ and
$\Sym_{\mathbb Z}=R_{\mathbb Z}\cap\Sym$. Recall from
\cref{sec:preliminariesi} that we take $\QSym$ and $\Sym$ over
the rationals. By \cite[Ch.~I, (2.8)]{Macdonald1995}, we have
$\Sym_{\mathbb Z}=\mathbb Z[h_1,h_2,\ldots]$ and
$\Sym=\mathbb Q[h_1,h_2,\ldots]$, where the $h_i$ are
algebraically independent.

\begin{corollary}\label{cor:symmetric-irreducible}
	Let $(P,\omega)$ be a nonempty finite labeled poset such that
	$K_{P,\omega}$ is symmetric. In each of the rings $R_{\mathbb Z}$,
	$\QSym_{\mathbb Z}$ and $\QSym$, the function $K_{P,\omega}$ is
	irreducible if and only if $P$ is connected. More precisely,
	if $P_1,\ldots,P_r$ are the connected components of $P$, then
	\[
		K_{P,\omega}=\prod_{i=1}^r K_{P_i,\omega|_{P_i}}
	\]
	is the irreducible factorization in each ring, up to units and
	the order of the factors.
\end{corollary}
\begin{proof}
	We first observe that total degrees add under multiplication
	of nonzero series. Indeed, for any two such series, we can
	restrict to a finite set of variables on which both highest
	homogeneous parts remain nonzero. Thus the only units in each
	ring are the units of its coefficient ring. A filling with
	distinct entries shows that $K_{P,\omega}$ is nonzero and has
	positive degree. Write $K_{P,\omega}=s_D$ by \cref{thm:stanley}.

	Suppose first that $P$ is connected. Since the covers in
	$P_{\lambda/\mu}$ correspond to pairs of boxes sharing a side
	(\cref{subsec:Schurlabeledskewshapeposets}), the diagram $D$
	is connected. By the corrected irreducibility theorem of
	Barekat, Reiner and van Willigenburg~\cite[Theorem~1, p.~1655]{BRvW2009},
	$s_D$ is irreducible in $\Sym_{\mathbb Z}$. If $s_D=fg$ in
	$R_{\mathbb Z}$, then $f,g$ are symmetric by a result of
	Gillespie, Pappe and Salois~\cite[Corollary~3.8, p.~1175]{GPS2025}.
	Hence $f,g\in\Sym_{\mathbb Z}$, and one of the factors is $\pm1$.
	This proves irreducibility in both $R_{\mathbb Z}$ and $\QSym_{\mathbb Z}$.

	Now suppose that $s_D=fg$ in $\QSym$. Choose positive integers
	$m_1,m_2$ such that $m_1f,m_2g\in\QSym_{\mathbb Z}$. Such integers
	exist since each factor is a finite rational linear combination
	of the $M_\alpha$. Applying the same result of Gillespie, Pappe
	and Salois to $m_1m_2\,s_D=(m_1f)(m_2g)$ gives $f,g\in\Sym$.
	Since $s_D$ has positive degree and is irreducible over $\mathbb Z$,
	it is primitive as a polynomial in the $h_i$. Gauss's lemma
	now gives irreducibility over $\mathbb Q$. Here it suffices
	to work with a finite set of $h_i$ containing all those that
	occur in $s_D,f,g$.

	For arbitrary $P$, the realization by $D$ identifies the
	components $P_i$ with the connected skew diagrams obtained
	by taking the components of $D$ under side adjacency. Each
	gives a symmetric function, irreducible by the connected case.
	The stated factorization now follows from \eqref{eq:union}.

	To prove uniqueness, consider any irreducible factorization.
	Apply the symmetry argument above to each factor and the
	product of the remaining factors. All factors then belong to
	$\Sym_{\mathbb Z}$ in the integral cases and to $\Sym$ in the
	rational case. They remain irreducible in these rings since
	the units are unchanged. The result follows from unique
	factorization in these polynomial rings.
\end{proof}

Thus, for connected nonempty $P$ with $K_{P,\omega}$ symmetric,
the answer to Question~7.1 is negative for factors of positive
degree. The answers to Questions~7.2 and~7.3 are affirmative in
$\QSym_{\mathbb Z}$ and $R_{\mathbb Z}$, respectively.

\section*{Statement on the use of AI}

We made use of ChatGPT in the course
of this research and in the preparation of the manuscript.
Parts of our proof of Stanley's P-partition conjecture emerged from
repeated discussions with ChatGPT. In particular, these
discussions helped us develop the arguments involving
virtual alphabets and explore alternative approaches to
ruling out convex turns.
We also used ChatGPT to search the literature, carry
out finite computational checks, and draft and revise the
manuscript.

We have verified the mathematical arguments presented
in this paper and take full responsibility for its contents.

\Needspace{12\baselineskip}

\linespread{.95}\selectfont

\end{document}